\documentclass[11pt,a4paper]{article}
\usepackage[T1]{fontenc}
\usepackage[utf8]{inputenc}
\usepackage{lmodern,microtype}
\usepackage[margin=2.5cm]{geometry}
\usepackage{amsmath,amssymb,amsthm}
\usepackage{tikz}
\PassOptionsToPackage{hyphens}{url}
\usepackage[hidelinks]{hyperref}
\hypersetup{pdftitle={The k-page crossing number of the complete graph},pdfauthor={Philipp Hungerländer}}
\newtheorem{theorem}{Theorem}
\newtheorem{lemma}[theorem]{Lemma}
\newtheorem{proposition}[theorem]{Proposition}
\theoremstyle{remark}
\newtheorem*{remark}{Remark}
\newcommand{\cre}{\operatorname{cr}}

\newcommand{\posn}[1]{(#1)^{+}}
\newcommand{\co}{\overline G}
\newcommand{\file}[1]{\texttt{#1}}
\title{The $k$-page crossing number of the complete graph}
\author{Philipp Hungerländer\\[6pt]
\normalsize Department of Mathematics, University of Klagenfurt, Austria\\
\normalsize \texttt{philipp.hungerlaender@aau.at}\\[4pt]
\normalsize Anexia Holding GmbH, Klagenfurt, Austria\\
\normalsize \texttt{phungerlaender@anexia.com}}
\date{29 December 2026}
\begin{document}
\maketitle

\begin{abstract}
\noindent In a $k$-page drawing of a graph, all vertices lie on a line and every edge lies in one of $k$ half-planes bounded by this line. We determine the minimum number $\nu_k(K_n)$ of crossings in such a drawing of the complete graph: for all $k$ and $n$,
\[
\nu_k(K_n)=\tfrac12\sum_{j=1}^{\lfloor n/k\rfloor}(j-1)(n-1-j)(n-kj).
\]
This value was conjectured by de Klerk, Pasechnik and Salazar, and implicitly already by Bla\v zek and Koman in 1964. Before, it was known only for $k\le2$, $n\le3k$ and some small $n$. The proof is short and elementary: we prove a sharp lower bound for the number of crossings on a single page in which the weight of an edge depends only on the number of vertices between its ends, and we add it over the $k$ pages.

For $n>2k$ we also describe all optimal drawings of $K_n$. If $k$ divides $n$, the optimal drawing is essentially unique. If not, there are several essentially different ones for $n\ge7$. We determine their number, exactly for two and three pages, and up to a constant factor for every fixed~$k$. If every edge of $K_n$ may be crossed at most $q=\frac12\ell(\ell+1)$ times, then the minimum number of pages is $(\frac1{\ell+2}+o(1))\,n$ for every fixed~$\ell$. This answers a question of Aichholzer et al.\ for these values of~$q$.

The inequality for one page also gives a crossing lemma for $k$-page drawings of arbitrary graphs. Its leading constant is best possible up to a factor of at most $1+\frac1{2k}$. We show that the best constant lies between $0.08$ and $0.093$ for two pages. For one page it lies between $0.24$ and $0.25$, below the conjectured value $1/3$, and for interval graphs it is $1/4$. We also improve the upper bounds for the number of edges of outer $q$-planar graphs for large $q$ and of two-layer $q$-planar graphs for $q\ge6$. The second bound is best possible up to an additive constant if $q=\frac12\ell(\ell+1)$. All theorems and propositions are proved formally in Lean~4. The author directed the work, and a large language model developed most of the arguments and wrote the formal proof; see the disclosure at the end of the paper.


\end{abstract}

\section{Introduction}
\subsection{The complete graph}\label{sec:complete}
In a \emph{$k$-page book drawing} of a graph, the vertices lie on a line (the \emph{spine}) and every edge lies in one of $k$ half-planes (the \emph{pages}) bounded by it. Two edges cross if and only if they lie on the same page and their four endpoints are distinct and alternate along the spine. So the number of crossings depends only on the order of the vertices and on the pages of the edges. The \emph{$k$-page crossing number} $\nu_k(G)$, also called book crossing number, is the minimum number of crossings over all $k$-page drawings of $G$. All graphs in this paper are finite and simple and have at least one vertex, and parameters like $k$, $n$, $m$, $d$, $s$ and $w$ are integers unless stated otherwise. Book crossing numbers are studied in graph drawing, and they have applications in the design of integrated circuits, see~\cite{AKFLS} for references.

In 1964, Bla\v zek and Koman~\cite{BK} described $k$-page drawings of $K_n$ with few crossings and asked for the value of $\nu_k(K_n)$. As explained in~\cite{AKFLS}, they implicitly conjectured that their drawings are optimal. Detailed descriptions for all $k$ are due to Damiani, D'Antona and Salemi~\cite{DDS} and to Shahrokhi, Sz\'ekely, S\'ykora and Vr\v to~\cite{SSSV}. The drawings in~\cite{SSSV} have the same number of crossings as those in~\cite{DDS} if $k$ divides~$n$, but in general slightly more \cite[Section~2.3 in the arXiv version]{KPS}. De Klerk, Pasechnik and Salazar~\cite{KPS} counted the crossings in the drawings of~\cite{DDS} and obtained $\nu_k(K_n)\le Z_k(n)$ with
\begin{equation}\label{Z}
\begin{aligned}
Z_k(n)&=(n\bmod k)\,F\bigl(\lfloor\tfrac nk\rfloor+1,n\bigr)+\bigl(k-(n\bmod k)\bigr)\,F\bigl(\lfloor\tfrac nk\rfloor,n\bigr),\\
F(r,n)&=\tfrac1{24}\,r(r-1)(r-2)(2n-3-r).
\end{aligned}
\end{equation}
They conjectured that this is best possible \cite[Conjecture~7 in the arXiv version]{KPS}. We prove this conjecture.

\begin{theorem}\label{main}
$\nu_k(K_n)=Z_k(n)$ for all positive integers $k$ and $n$.
\end{theorem}

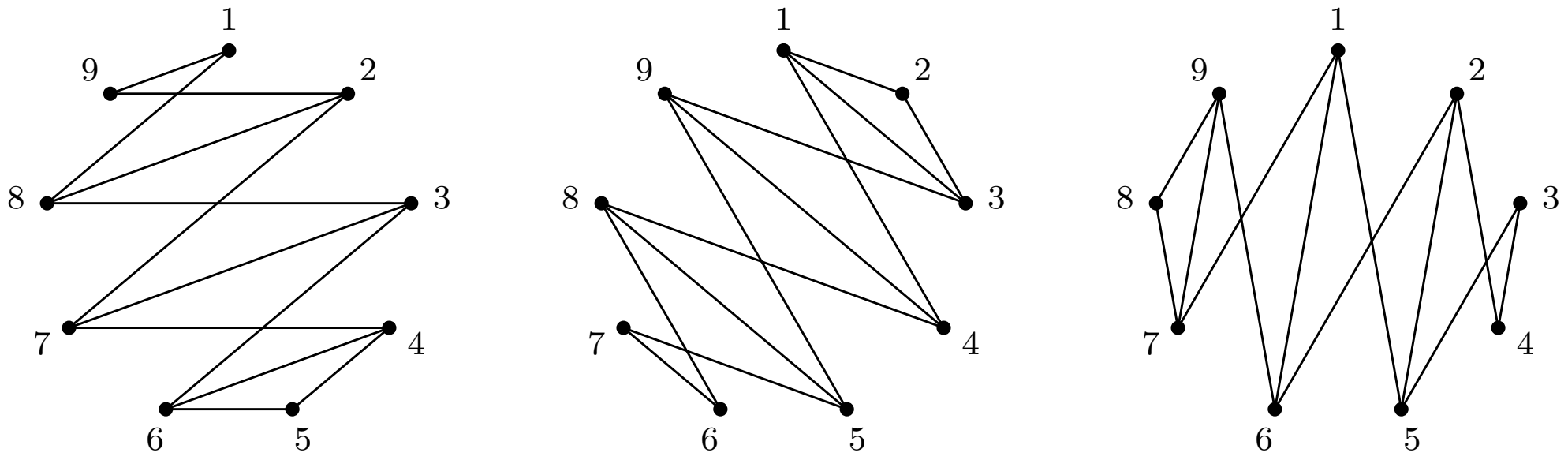
\begin{figure}[t]
\centering
\begin{tikzpicture}[scale=1.55]
\foreach \p/\s in {0/0,1/3,2/6}{
 \begin{scope}[xshift=\p*3cm]
  \foreach \v in {1,...,9}{\coordinate (v\v) at ({90-40*(\v-1)}:1);}
  \foreach \a in {1,...,8}{
   \pgfmathtruncatemacro{\aa}{\a+1}
   \foreach \b in {\aa,...,9}{
    \pgfmathtruncatemacro{\c}{mod(\a+\b,9)}
    \pgfmathtruncatemacro{\d}{\c-\s}
    \ifnum\d>-1\ifnum\d<3 \draw[line width=.55pt] (v\a)--(v\b);\fi\fi
   }}
  \foreach \v in {1,...,9}{\fill (v\v) circle (1.1pt); \node[font=\scriptsize] at ({90-40*(\v-1)}:1.17) {\v};}
 \end{scope}}
\end{tikzpicture}
\caption{The three pages of a drawing of $K_9$ with $Z_3(9)=9$ crossings. The vertices are placed on a circle. Each page consists of three consecutive classes of parallel segments and has $F(3,9)=3$ crossings.}\label{fig}
\end{figure}

The formula has a simple meaning. We place the vertices on a circle instead of a line, as the corners of a regular $n$-gon, and draw the edges as straight segments. This does not change which edges of a page cross. Now the edges fall into $n$ classes of parallel segments. We divide these classes into $k$ blocks of consecutive classes whose sizes differ by at most one, and draw every block on a page of its own, see Figure~\ref{fig}. This gives a drawing with $Z_k(n)$ crossings (Section~\ref{upper}). The number $F(r,n)$ counts the crossings on a page with $r$ consecutive classes, on average over the $n$ possible positions of the block (Lemma~\ref{strip}). For even $n$ and odd $r$ the number of crossings on such a page can depend on the position. For $n=6$ and $r=3$, for example, it is $1$ or $2$, and $F(3,6)=\frac32$. The number of crossings on all pages together, however, is always $Z_k(n)$. As a sum, the formula is shorter, see Section~\ref{lower}:
\[
Z_k(n)=\tfrac12\sum_{j=1}^{\lfloor n/k\rfloor}(j-1)(n-1-j)(n-kj).
\]
Table~\ref{tabvalues} shows some values. For $n\ge4$ we have $\nu_k(K_n)=0$ if and only if $n\le2k$. This is the theorem of Bernhart and Kainen~\cite{BeK} that $K_n$ has book thickness $\lceil\frac n2\rceil$.

\begin{table}[t]
\centering\small
\begin{tabular}{c|rrrrrrrrrrrrr}
$n$&8&9&10&11&12&13&14&15&16&17&18&19&20\\\hline
$k=2$&18&36&60&100&150&225&315&441&588&784&1008&1296&1620\\
$k=3$&5&9&20&34&51&83&121&165&\textbf{235}&\textbf{315}&\textbf{405}&\textbf{535}&\textbf{680}\\
$k=4$&0&3&7&12&18&34&\textbf{53}&\textbf{75}&\textbf{100}&\textbf{146}&\textbf{198}&\textbf{256}&\textbf{320}\\
$k=5$&0&0&0&4&9&15&22&30&\textbf{51}&\textbf{75}&\textbf{102}&\textbf{132}&\textbf{165}\\
$k=6$&0&0&0&0&0&5&11&18&26&35&45&\textbf{71}&\textbf{100}
\end{tabular}
\caption{The crossing numbers $\nu_k(K_n)=Z_k(n)$ for small $n$ and $k$. The values in bold were not known before.}\label{tabvalues}
\end{table}

Theorem~\ref{main} was known for $k=1$, where $Z_1(n)=\binom n4$, for $k=2$~\cite{AAFRS1} and for $n\le3k$~\cite{AKFLS}. It was also known for $k=3$, $n\le15$ and $k=4$, $n\le13$ by computation, together with a counting argument for $k=3$ and $n=15$~\cite{KPS}. The survey~\cite{Sch} (edition of July 2026) lists no further cases, and we are not aware of any. For fixed $k$ and $n\to\infty$, Theorem~\ref{main} gives $\nu_k(K_n)=\bigl(\frac2{k^2}-\frac1{k^3}+O(\frac1n)\bigr)\binom n4$.

Theorem~\ref{main} gives the number of crossings but not the drawings. In Section~\ref{sec:optimal} we show the following for $n>2k$. If $k$ divides $n$, then the drawing described above is the only optimal one, up to rotations and reflections of the circle, permutations of the pages, and the pages of the edges between neighbouring vertices of the circle, which cross no other edge (Theorem~\ref{optimal}). If $k$ does not divide $n$ and $n\ge7$, then there are several optimal drawings that are different in this sense. For $k=2$ both statements were known: for even $n$ the optimal drawing is unique, and for odd $n$ there are at least $2^{(n-5)/2}$ different ones \cite[Theorems~20 and~23 in the arXiv version]{AAFRS1}. For $k=2$ and odd $n$ we describe all optimal drawings and determine their number (Theorem~\ref{twopages}). It was known before for $n\le37$~\cite{AAFRS1}, and our formula confirms a recurrence that was conjectured in the On-Line Encyclopedia of Integer Sequences~\cite{OEIS}. For $k\ge3$ we describe all optimal drawings, too (Theorem~\ref{more} and Proposition~\ref{small}), and for $k=3$ we determine their number (Theorem~\ref{threepages}). For every fixed $k\ge3$ this number is $n\,2^{rn/2}$ up to a constant factor if we count the drawings for fixed vertices, where $r$ is the distance from $n$ to the nearest multiple of~$k$ (Theorem~\ref{growth}). Finally, we consider drawings of $K_n$ in which every edge is crossed at most $q$ times. Let $q=\frac12\ell(\ell+1)$ with an integer $\ell\ge1$. Aichholzer et al.~\cite{AOO} showed that $\lceil n/(\ell+2)\rceil$ pages are enough and asked whether this is best possible up to lower-order terms. For $\ell=1$ this was known, and for large $\ell$ a theorem of Pfister~\cite{Pf} shows that at least about half as many pages are necessary. In Theorem~\ref{local} we show that the answer is yes for every fixed~$\ell$. A similar result holds for nested edges instead of crossing edges. Table~\ref{tabresults} summarizes these results.

\begin{table}[t]
\centering\small\setlength{\tabcolsep}{3pt}\renewcommand{\arraystretch}{1.35}
\begin{tabular}{@{}llll@{}}
&known before&this paper&number\\\hline
$\nu_k(K_n)$&$k\le2$, $n\le3k$, some small $n$ \cite{AAFRS1,AKFLS,KPS}&all $k$ and $n$&\ref{main}\\
optimal drawings if $k\mid n$&unique for $k=2$ \cite{AAFRS1}&unique for $k\ge2$, $n>2k$&\ref{optimal}\\
optimal drawings if $k=2$&number for $n\le37$ \cite{AAFRS1}, conjecture \cite{OEIS}&all drawings, number&\ref{optimal}, \ref{twopages}\\
optimal drawings if $k\ge3$&some for $n\le3k$ and small $n$ \cite{AKFLS,DDS,KPS}&all drawings&\ref{more}, \ref{small}\\
their number if $k\ge3$&--&exact for $k=3$, growth&\ref{threepages}, \ref{growth}\\
$\le\binom{\ell+1}2$ crossings per edge&$\le\lceil\frac n{\ell+2}\rceil$ pages, sharp for $\ell\le1$ \cite{AOO,BeK}&about $\frac n{\ell+2}$ pages&\ref{local}
\end{tabular}
\caption{The results about $K_n$ and what was known before. The last column contains the numbers of the theorems and propositions. The last line is for fixed $\ell\ge0$ and $n\to\infty$; for $\ell\ge2$, weaker lower bounds were known, see Section~\ref{sec:local}.}\label{tabresults}
\end{table}

For $k=2$ the formula gives $Z_2(n)=\frac14\lfloor\frac n2\rfloor\lfloor\frac{n-1}2\rfloor\lfloor\frac{n-2}2\rfloor\lfloor\frac{n-3}2\rfloor$. This is the number in the Harary--Hill conjecture, which says that every drawing of $K_n$ in the plane has at least $Z_2(n)$ crossings. A proof of this conjecture was given in 2026 in a preprint by OpenAI~\cite{OAI2}, and the repository cited there also contains a formal proof in Lean; see~\cite{Ba,Sa} for expositions. The two pages of a $2$-page drawing form a plane, so the case $k=2$ of Theorem~\ref{main} also follows from this result. For $k\ge3$ there is no such implication, because a drawing on three or more pages is not a drawing in the plane.

Theorem~\ref{main} can also be stated for colourings: $Z_k(n)$ is the minimum number of monochromatic crossings if $K_n$ is drawn with straight edges and with its vertices in convex position, and the edges are coloured with $k$ colours. Other point sets allow fewer monochromatic crossings, at least for $2\le k\le10$ and large $n$~\cite{HKV}. Drawings of $K_n$ on two pages with a prescribed number of edges on each page were studied in~\cite{AFLR}.

\subsection{One page at a time}
The proof of Theorem~\ref{main} has two parts. The upper bound comes from the drawing described above. For the lower bound we give every pair of vertices a weight that depends only on the number of vertices between them. We prove that the number of crossings on a single page is at least the total weight of the edges on this page minus a number that is the same for all pages. In a drawing of $K_n$, every pair of vertices is joined by an edge on exactly one page. So if we add this inequality over the $k$ pages, we get the same lower bound for every drawing, and with the right weights this bound is $Z_k(n)$.

To make this precise, let $G$ be a graph with the vertices $1,\dots,n$ in this order on the spine. We draw all its edges on one page and write $\cre(G)$ for the number of crossings. For $a<b$, the edge $f=ab$ has $\ell(f)=b-a-1$ vertices between its endpoints and $o(f)=n-2-\ell(f)$ vertices outside. For an integer $m\ge1$ let
\[
w_m(f)=\sum_{i=0}^{m-1}\min\{\ell(f),o(f),i\}.
\]
Long edges have a larger weight than short ones, up to a maximum of~$\binom m2$. More precisely, let $\lambda=\min\{\ell(f),o(f)\}$. If the vertices are placed on a circle, this is the number of vertices on the shorter side of $f$, and
\[
w_m(f)=\binom m2-\binom{m-\lambda}2\ \text{ for }\lambda<m,\qquad w_m(f)=\binom m2\ \text{ for }\lambda\ge m .
\]
For $m=3$ and $\lambda=0,1,2,3,\dots$, for example, the weights are $0,2,3,3,\dots$

These weights come from a simple count. An edge can cross $f$ only if it joins one of the $\ell(f)$ vertices between the ends of $f$ with one of the $o(f)$ vertices outside. The number of these pairs is a sum over levels, $\ell(f)\,o(f)=\sum_{i=0}^{n-2}\min\{\ell(f),o(f),i,n-2-i\}$, and for $m\le\frac{n-1}2$ the $m$ lowest and the $m$ highest levels together contribute $2w_m(f)$. In the bound of the following theorem, only these levels appear.

\begin{theorem}[One page]\label{one}
Let $1\le m\le\frac{n-1}2$. Every graph $G$ with the vertices $1,\dots,n$ satisfies
\[
\cre(G)\ \ge\ \sum_{f\in G}w_m(f)\;-\;n\binom{m+1}3+3\binom{m+2}4 .
\]
\end{theorem}

For $m=2$ this is a well-known fact: if the vertices are placed on a circle and $G$ contains $d$ diagonals of the resulting $n$-gon, then $\cre(G)\ge d-(n-3)$, since at most $n-3$ diagonals are pairwise non-crossing. Equality holds in Theorem~\ref{one} if $G$ consists of all edges of $m$ or $m+1$ consecutive classes of parallel segments, see Section~\ref{upper}. For the lower bound in Theorem~\ref{main} with $k\ge2$ we use $m=\lfloor\frac{n-1}k\rfloor$, see Section~\ref{lower}. For example, let $n=10$ and $k=3$, so $m=3$. The weights of the edges of $K_{10}$ add up to $10\cdot0+10\cdot2+25\cdot3=95$, and Theorem~\ref{one} subtracts $10\cdot4-3\cdot5=25$ on every page. So $\nu_3(K_{10})\ge95-3\cdot25=20=Z_3(10)$.

For $k=2$ we get a short proof of the theorem $\nu_2(K_n)=Z_2(n)$ of \'Abrego et al.~\cite{AAFRS1}. We use their way of counting crossings, see Section~\ref{sec:one}.

\subsection{A crossing lemma for books}\label{sec:books}
The same argument works for other graphs. Table~\ref{tabother} gives an overview of our main results and of what was known before.

\begin{table}[!b]
\centering\small\setlength{\tabcolsep}{2pt}\renewcommand{\arraystretch}{1.35}
\begin{tabular}{@{}llll@{}}
&known before&this paper&number\\\hline
crossing lemma, $k$ pages&$\frac1{6k^2}\le c_k\le\frac{2k-1}{3k^3}$ (from~\cite{Pf,KPS})&$\frac2{3(k+1)^2}\le c_k\le\frac{2k+1}{3k(k+1)^2}$&\ref{lemma}, \ref{ladder}\\
crossing lemma, two pages&$\frac1{24}\le c_2\le\frac18$ (from~\cite{Pf,KPS})&$0.08\le c_2\le0.093$&\ref{lemma}, \ref{ladder}\\
crossing lemma, one page&$\frac16\le c_1\le\frac13$ (from~\cite{Pf,AF})&$0.24\le c_1\le0.25$&\ref{allgraphs}, \ref{ladder}\\
interval graphs&as for all graphs (one page)&constant $\frac14$, best possible&\ref{degree}\\
$d$-connected chordal graphs&as for all graphs (one page)&smallest value of $\nu_1$&\ref{degree}\\
outer $q$-planar graphs&$\sqrt q\,n$ edges \cite{AKFLS}, at most $\sqrt2\,\sqrt q\,n$ \cite{Pf}&$\frac2{\sqrt3}\sqrt q\,n$, at most $\frac75\sqrt q\,n$&\ref{outer}\\
two-layer $q$-planar graphs&$\sqrt{q/2}\,n$ to $0.87\sqrt q\,n$ (from~\cite{ADFS,LS})&$\sqrt{q/2}\,n$; $\frac{\ell+2}2n$ if $q=\binom{\ell+1}2$&\ref{layer}\\
$\nu_k(K_{a,b})$ for large $k$&up to a factor $\approx4$ (from~\cite{BP,KPS2,U})&up to a factor of $\frac32$&\ref{bipartite}
\end{tabular}
\caption{The main results about other graphs and what was known before. The number $c_k$ is the best constant in the crossing lemma for $k$ pages. The last three lines contain only the leading terms: for $q\to\infty$ and $n/\sqrt q\to\infty$, for fixed $\ell\ge0$ and $n\to\infty$ in the formula with~$\ell$, and for $a,b\to\infty$ in the last line. For two-layer $q$-planar graphs with $q\le5$ the leading term was known before, see~\cite{ADFS}. In the last line, $\frac32$ is the limit of the factor $\frac{6k}{4k-1}$ for $k\to\infty$. The terms are explained in Sections~\ref{sec:books} to~\ref{sec:bip}, and the last column is as in Table~\ref{tabresults}. The column ``known before'' does not contain the results of our preprints \cite{H,HC}.}\label{tabother}
\end{table}

\begin{theorem}[Crossing lemma for books]\label{lemma}
Let $G$ be a graph with $n$ vertices and $e$ edges.
\begin{enumerate}
\item[\textup{(a)}] If $e\ge(k+1)n$, then
\[
\nu_k(G)\ \ge\ \frac{e\,\bigl(e-(k+1)n\bigr)\bigl(2e-(k+1)n\bigr)}{3\,(k+1)^2\,n^2}.
\]
\item[\textup{(b)}] For two pages we have
\[
\nu_2(G)\ \ge\ 0.08\cdot\frac{e^3}{n^2}-\frac12\cdot\frac{e^2}n .
\]
\end{enumerate}
\end{theorem}

Part~(a) is a version for books of the crossing lemma of Ajtai, Chv\'atal, Newborn and Szemer\'edi~\cite{ACNS} and Leighton~\cite{Lei}. In the form in which crossing lemmas are usually stated, it says that $\nu_k(G)\ge\frac{e^3}{4(k+1)^2n^2}$ for $e\ge2(k+1)n$. Without a condition on~$e$, it gives $\nu_k(G)\ge\frac2{3(k+1)^2}\cdot\frac{e^3}{n^2}-\frac1{k+1}\cdot\frac{e^2}n$ for every graph, because the right-hand side is not positive for $e<(k+1)n$. If $e/(kn)$ is large, the bound is close to $\frac2{3(k+1)^2}\cdot\frac{e^3}{n^2}$.

Shahrokhi, Sz\'ekely, S\'ykora and Vr\v to~\cite{SSSV} proved that $\nu_k(G)\ge\frac{e^3}{37k^2n^2}-\frac{27kn}{37}$. For one page and large $e/n$, the constant $\frac16$ follows from a theorem of Pfister~\cite{Pf}, see Question~3 in Section~\ref{sec:questions}. Since $\sum_pe_p^3\ge e^3/k^2$ for the numbers $e_p$ of edges on the pages, this gives $(\frac16-o(1))\,e^3/(k^2n^2)$ for $k$ pages and $e/(kn)\to\infty$. The constant in~(a) is larger by the factor $4k^2/(k+1)^2$, which lies between $\frac{16}9$ and $4$ for $k\ge2$. For $k=1$ the two constants agree.

How good is this constant? For drawings in the plane, the best constant for graphs that are neither very sparse nor very dense is known as the \emph{midrange crossing constant}~\cite{PST}. In the same way, let $c_k$ be the supremum of all numbers $c$ with the following property: for every $\varepsilon>0$ there is a number $B>0$ such that $\nu_k(G)\ge(c-\varepsilon)\,e^3/n^2$ for all graphs with $Bn\le e\le n^2/B$. By Theorem~\ref{lemma}(a) we have $c_k\ge\frac2{3(k+1)^2}$. For $k=2$ this is $\frac2{27}$, and by our preprint \cite[Corollary~2]{HC} the bound in Theorem~\ref{lemma}(a) for $k=2$ even holds for arbitrary drawings in the plane. The following drawings show that $c_k$ is not much larger. We also write $n\ll e\ll n^2$ if $e/n$ and $n^2/e$ tend to infinity.

\begin{proposition}\label{ladder}
For all $k\ge1$ and all $B>0$ there is a graph $G$ with $n$ vertices and $e$ edges such that $Bn\le e\le n^2/B$ and
\[
\nu_k(G)\ \le\ \frac{2k+1}{3k\,(k+1)^2}\cdot\frac{e^3}{n^2}.
\]
\end{proposition}

Together we obtain
\[
\frac2{3(k+1)^2}\ \le\ c_k\ \le\ \Bigl(1+\frac1{2k}\Bigr)\frac2{3(k+1)^2} .
\]
In particular, the constant in Theorem~\ref{lemma}(a) is asymptotically best possible for $k\to\infty$. Disjoint copies of a complete graph, drawn as in Section~\ref{sec:complete}, only show that $c_k\le\frac{2k-1}{3k^3}$, for example $c_2\le\frac18$.

For two pages, Theorem~\ref{lemma}(b) and Proposition~\ref{ladder} give $0.08\le c_2\le\frac5{54}\approx0.0926$. The bound in~(b) is better than the bound in~(a) for $e>30n$. The proof uses another inequality for a single page, in which the weights of short edges increase faster with the distance of the two ends than in Theorem~\ref{one}. For every $k\ge3$ it also gives a slightly larger constant than~(a), see the remark in Section~\ref{sec:steep}.

At the other end of the range there are the graphs that are almost complete. If $G$ has $\binom n2-t$ edges and $k\ge2$, then $\nu_k(G)\ge Z_k(n)-t\binom m2$ with $m=\lfloor\frac{n-1}k\rfloor$. For small $t$ this is best possible, see Proposition~\ref{dense}.

\subsection{The best constant for one page}
Theorem~\ref{lemma}(a) gives $c_1\ge\frac16$. As mentioned above, this also follows from the theorem of Pfister, but Theorem~\ref{lemma}(a) is explicit. Explicit bounds of the form $\nu_1(G)\ge c\,e^3/n^2$ were known before with smaller constants~\cite{SSSV2,AOO,Pf,BFKP}. The largest one is $c=\frac1{10.41}\approx0.096$, for $e\ge\frac{73}{16}n$ \cite[Theorem~3]{BFKP}. Theorem~\ref{lemma}(a) is better than all of them for $e>6.34n$. For $2n\le e\le6.33n$, better bounds follow from \cite[Theorem~3]{BFKP}, from \cite[Lemma~5]{Pf} and, for very sparse graphs, directly from the known maximum numbers of edges of outer $q$-planar graphs with $q\le4$ \cite[Theorem~4 in version~3 on arXiv]{AKFLS}.

\'Abrego and Fern\'andez-Merchant~\cite{AF} gave drawings with about $e^3/(3n^2)$ crossings and conjectured that $c_1=\frac13$. By Proposition~\ref{ladder} we have $c_1\le\frac14$, so $c_1$ is smaller than conjectured. In the same extended abstract they also announced a lower bound with the constant $\frac{512}{2025}\approx0.2528$ for $e\ge\frac{61}{16}n$. Since this constant is slightly larger than $\frac14$, the bound does not hold as stated, see the remark in Section~\ref{sec:few}. We prove the following lower bound.

\begin{theorem}\label{allgraphs}
Every graph $G$ with $n$ vertices and $e$ edges satisfies
\[
\nu_1(G)\ \ge\ 0.24\cdot\frac{e^3}{n^2}-2\cdot\frac{e^2}n .
\]
\end{theorem}

So we know that $0.24\le c_1\le0.25$. The bound in Theorem~\ref{allgraphs} is positive for $e\ge8.4n$, and it is better than Theorem~\ref{lemma}(a) for $e\ge21n$. The proof is short, apart from a table with five rows that is computed by a program, see Section~\ref{sec:all}.

On one page, the \emph{ladders} in Section~\ref{sec:few} have $(\frac14+o(1))\,e^3/n^2$ crossings if $e/n\to\infty$ and $e/n^2\to0$. Figure~\ref{figladder} shows a small ladder. These graphs are almost regular, that is, their maximum degree is $(2+o(1))\,e/n$, and they are interval graphs. A graph is an \emph{interval graph} if every vertex has a closed interval of real numbers such that two different vertices are adjacent if and only if their intervals have a common point. A graph is \emph{chordal} if every cycle with at least four vertices has a chord, that is, an edge between two vertices that do not follow each other on the cycle. Interval graphs are chordal. A graph is \emph{$d$-connected} if it has more than $d$ vertices and stays connected whenever we delete fewer than $d$ of them. By the following theorem, $\frac14$ is the right constant for almost regular graphs, for interval graphs and for some other chordal graphs, for example the $d$-trees defined below. Part~(d) is about all graphs, but it also counts pairs of nested edges.

\begin{theorem}\label{degree}
\begin{enumerate}
\item[\textup{(a)}] Let $w\ge1$, and let $G$ be a graph with $n\ge w$ vertices, $e$ edges and maximum degree at most $4w+1$. Then
\[
\nu_1(G)\ \ge\ 4w^2e-\tfrac12\,w(12w^2+6w+1)\,n+\tfrac14\,w(w+1)(2w+1)^2 .
\]
\item[\textup{(b)}] Every interval graph $G$ with $n$ vertices and $e$ edges satisfies
\[
\nu_1(G)\ \ge\ \frac14\cdot\frac{e^3}{n^2}-3\cdot\frac{e^2}n .
\]
\item[\textup{(c)}] Let $n>d\ge1$, and let $P$ be the graph with the vertices $1,\dots,n$ in which two vertices are adjacent if and only if they differ by at most~$d$. This graph is chordal and $d$-connected, and every $d$-connected chordal graph $G$ with $n$ vertices satisfies $\nu_1(G)\ge\nu_1(P)$. Moreover,
\[
\gamma\,(n-2d)\ \le\ \nu_1(P)\ \le\ \gamma\,n\qquad\text{for}\quad\gamma=\Bigl\lceil\frac{d(d-2)(2d-1)}8\Bigr\rceil .
\]
\item[\textup{(d)}] Let $G$ be any graph with $n$ vertices and $e$ edges, drawn on one page. We call two edges without a common end \emph{nested} if both ends of one of them lie between the ends of the other. Then the number of crossings and the number of nested pairs of edges add up to at least
\[
\frac12\cdot\frac{e^3}{n^2}-6\cdot\frac{e^2}n .
\]
\end{enumerate}
\end{theorem}

For every $w$ and infinitely many $n$ there are graphs for which the two sides in~(a) differ by less than $8w^3(w+1)$, see Section~\ref{sec:regular}. If $n\ll e\ll n^2$ and the maximum degree is $(2+o(1))\,e/n$, then we can choose $w=(1+o(1))\,e/(2n)$, and (a) gives $\nu_1(G)\ge(\frac14-o(1))\,e^3/n^2$. In~(b) the degrees can be very different. In a ladder, two vertices are adjacent if and only if their rungs differ by at most a fixed number~$w$, see Section~\ref{sec:few}. So we can give the interval $[r,r+w]$ to both vertices of rung~$r$, and this shows that the constant $\frac14$ in~(b) is best possible. The graph $P$ in~(c) is the $d$-th power of a path. For $d=3$, Kainen~\cite{Kai} drew it in the same way as we do and proved $n-3\le\nu_1(P)\le2n-7$. Our proof shows that $\nu_1(P)=2n-7$ in this case. By~(c), $P$ has the smallest one-page crossing number among all $d$-connected chordal graphs with $n$ vertices. Examples of such graphs are the $d$-trees with $n>d$ vertices. A \emph{$d$-tree} is constructed from a complete graph with $d$ vertices by adding vertices one after the other, where every new vertex is joined to $d$ vertices that are pairwise adjacent. (In the literature the letter $k$ is used instead of~$d$.) It has fewer than $dn$ edges, and so we get the constant $\frac14$ again for $d$-trees with $d\to\infty$ and $n/d\to\infty$. Upper bounds for the one-page crossing numbers of interval graphs and chordal graphs were proved in~\cite[Section~5]{DKMW}.

Part~(d) holds for every graph and every order of the vertices on the spine. (Pairs of edges that cross or are nested are called \emph{non-separated} in~\cite{BFT}, where the largest number of edges without $k$ pairwise non-separated edges is determined.) It says that the constant $\frac14$ is right on average, in the following sense. Take the vertices of a graph in any order, and put them on a circle one after the other, each of them at one of the two ends of the arc of the vertices that are already there. This gives $2^{n-1}$ drawings on one page (some of them equal). Consider two edges without a common end, and let $a<b<c<d$ be the four ends in the given order. The edges $ab$ and $cd$ do not cross in any of these drawings. If $b$ and $c$ are put at the same end of the arc, then $ac$ crosses $bd$, and otherwise $ad$ crosses~$bc$. So every pair of edges that is counted in~(d) crosses in exactly half of the $2^{n-1}$ drawings, and the mean value of the number of crossings is at least $\frac14\cdot\frac{e^3}{n^2}-3\cdot\frac{e^2}n$, for every graph and every order. The ladders, with their vertices ordered by the rungs, show that the constants $\frac12$ in~(d) and $\frac14$ in this mean value are best possible. In general, the mean value can be much larger than the one-page crossing number, and so (d) does not show that $\frac14$ is the best constant for all graphs.

\subsection{Outer \texorpdfstring{$q$}{q}-planar and two-layer drawings}
For $k=1$, the graphs of Proposition~\ref{ladder} also have many edges compared with the largest number of crossings on a single edge. A graph is \emph{outer $q$-planar} if it has a drawing on one page in which every edge is crossed at most $q$ times. Such graphs were studied systematically in~\cite{CKLLW}. (In the literature the letter $k$ is used instead of $q$. Here $k$ is the number of pages.)

\begin{proposition}\label{outer}
\begin{enumerate}
\item[\textup{(a)}] Let $w\ge1$ and $M\ge w$. There is an outer $w(3w-2)$-planar graph with $n=2M$ vertices and $\frac12(4w+1)\,n-2w(w+1)$ edges.
\item[\textup{(b)}] Let $s\ge1$ and $q\le(20s)^2$. Every outer $q$-planar graph with $n$ vertices has at most $(28s+3)\,n$ edges.
\end{enumerate}
\end{proposition}

So for $q\to\infty$ and $n/\sqrt q\to\infty$ there are outer $q$-planar graphs with $n$ vertices and $(\frac2{\sqrt3}-o(1))\sqrt q\,n$ edges, where $\frac2{\sqrt3}\approx1.155$. The best graphs known before had about $\sqrt q\,n$ edges~\cite{AKFLS}. In the other direction, (b) with $s=\lceil\sqrt q/20\rceil$ shows for $q\ge1$ that there are at most $\frac75\sqrt q\,n+31\,n$ edges. For $q\to\infty$, the constant $\frac75$ is slightly smaller than the constant $\sqrt2$ in the bound of Pfister \cite[Corollary~11]{Pf}. But his additive term is smaller: the proof in~\cite{Pf} gives the bound $(\sqrt2\,\sqrt q+\frac72+o(1))\,n$. So our bound is better for all $q\ge4\cdot10^6$, and for smaller $q$ only in some intervals that end at numbers of the form~$(20s)^2$. For $q=8$ the graphs in~(a) have more edges than conjectured in an earlier version of~\cite{AKFLS}; for $q=5$ such graphs were already found in~\cite{BFKP}, see Section~\ref{sec:outer}.

In a \emph{two-layer drawing} of a bipartite graph the two colour classes lie on two parallel lines, and all edges are straight. If we put the vertices of the first line on the spine from left to right, and then those of the second line from right to left, we get a drawing on one page with the same crossings, in which no vertex has neighbours on both sides. For two-layer drawings the best constant in the crossing lemma is $\frac23$. This was proved by Lepsveridze and Solé-Pi~\cite{LS}; the upper bound follows from the graphs of Angelini, Da~Lozzo, F\"orster and Schneck \cite[Theorem~12 in the arXiv version]{ADFS}. Our method gives a short proof of the lower bound, part~(a) of the following proposition. In terms of $n$ and $e$ alone, its error term is smaller than the one in~\cite{LS}, see Section~\ref{sec:regular}. Part~(b) is about two-layer drawings with few crossings on every edge. We use it for Theorem~\ref{local} and Proposition~\ref{others}.

\begin{proposition}\label{layer}
\begin{enumerate}
\item[\textup{(a)}] Let $G$ be a graph with $n$ vertices and $e$ edges, drawn on one page such that no vertex has neighbours on both sides of it. Then for every integer $d\ge0$
\[
\cre(G)\ \ge\ \tfrac12\,d^2e-\tfrac1{12}\,d(d+1)(2d+1)\,n .
\]
\item[\textup{(b)}] Let $G$ be a bipartite graph whose colour classes have $a\ge1$ and $b\ge1$ vertices. If $G$ has a two-layer drawing in which every edge is crossed at most $q$ times, then for every integer $t\ge1$ the graph $G$ has at most
\[
a+(a-1)\,\frac qt+(b-1)\,\frac{t+1}2
\]
edges. By symmetry, this also holds with $a$ and $b$ exchanged.
\end{enumerate}
\end{proposition}

For $e\ge n$ and $d=\lfloor2e/n\rfloor$ the right-hand side in~(a) is $\frac23\,e^3/n^2-O(e^2/n)$. The graphs in~(b) are also called \emph{two-layer $q$-planar}. Let $n=a+b$, and let $\ell$ be the largest integer with $\ell(\ell+1)\le2q$. For $t=\ell+1$, the mean value of the two bounds in~(b) is
\[
\tfrac12c\,n-c+1\qquad\text{with}\qquad c=\frac{t+3}2+\frac qt=\ell+2+\frac{q-\frac12\ell(\ell+1)}{\ell+1}<\ell+3 .
\]
So if $q=\frac12\ell(\ell+1)$, then $G$ has at most $\frac12(\ell+2)\,n-\ell-1$ edges. This is best possible up to a number that depends only on~$\ell$: let $a=b>\ell$, and join the $x$-th vertex of the first class with the $y$-th vertex of the second class if $y-x$ is one of the $\ell+2$ integers from $-\lfloor\frac{\ell+1}2\rfloor$ to $\lceil\frac{\ell+1}2\rceil$. Then every edge is crossed at most $\frac12\ell(\ell+1)$ times, and there are $\frac12(\ell+2)\,n-\lfloor\frac14(\ell+2)^2\rfloor$ edges.

For arbitrary~$q$ we have $c\le\frac32+\sqrt{2q+\frac14}$: both sides are equal if $q=\frac12\ell(\ell+1)$, and between these numbers $c$ is a linear function of~$q$, while the square root is concave. So there are at most $(\sqrt{q/2}+1)\,n$ edges. The constant $\sqrt{1/2}\approx0.707$ is best possible, and this also follows from the graphs with $\lfloor\sqrt{q/2}\rfloor\,n-O_q(1)$ edges that Angelini, Da~Lozzo, F\"orster and Schneck constructed \cite[Theorem~12 in the arXiv version]{ADFS}. For $q=1$ the bound $\frac32n-2$ was known before, see~\cite{ADFS} and the references there, and for $2\le q\le5$ they proved bounds that are attained for infinitely many~$n$. For $q=3$ and $n\ge3$ this bound is $2n-4$, one less than ours, and the graph above is the one in \cite[Theorem~3 in the arXiv version]{ADFS}. For $q=2$, $4$ and~$5$ already the leading term is smaller than ours, see Section~\ref{sec:local}. For $q=6$ they found graphs with $\frac52n-6$ edges, as many as in the graph above, and left a gap of about $0.69\,n$ to their upper bound \cite[Theorem~11 in the arXiv version]{ADFS}. Our bound $\frac52n-4$ almost closes this gap. For $q>5$ their upper bound has the constant $\frac{125}{96}\approx1.302$ \cite[Corollary~2 in the arXiv version]{ADFS}. If $a$ and $b$ are very different, then other values of $t$ are better. For $q\ge1$ and $a,b\ge2$, for example, the smallest integer $t\ge\sqrt{2q(a-1)/(b-1)}$ shows that there are at most $\sqrt{2q(a-1)(b-1)}+a+b-1$ edges. The total number of crossings alone gives less than~(b): it is at most $\frac12qe$, and with the crossing lemma of~\cite{LS}, or with $d=\lceil\sqrt{3q}\,\rceil$ in~(a), we only get the constant $\frac{\sqrt3}2\approx0.866$.

\subsection{Triangle-free and complete bipartite graphs}\label{sec:bip}
By Mantel's theorem, only few edges of a triangle-free graph can be short. For these graphs the constant in the crossing lemma improves to $2/(3(k+\frac12)^2)$ (Theorem~\ref{triangle}). For complete bipartite graphs we get
\[
\nu_k(K_{a,b})\ \ge\ \frac{4k-1}{24k^3}\,a^2b^2-\frac14\,ab(a+b-1)\qquad\text{for all }k\ge2\text{ and }a,b\ge1
\]
(Theorem~\ref{bipartite}). De Klerk, Pasechnik and Salazar \cite[Theorem~6]{KPS2} found drawings with $\frac1{4k^2}(a-r)(a-k+r)(b-s)(b-k+s)$ crossings, where $r$ and $s$ are the remainders of $a$ and $b$ modulo~$k$. This is at most $\frac1{k^2}\binom a2\binom b2$. Hence for every fixed $k\ge2$ and $a,b\to\infty$, their drawings have at most $\frac{6k}{4k-1}+o(1)$ times the minimum number of crossings. For $k\ge4$ this factor is at most $\frac85$, and for large $k$ it is close to $\frac32$. The best factor for large $k$ that follows from earlier work of other authors is about~$4$. One gets it from bounds for drawings in several planes, because two pages of a book drawing can be drawn in one plane: a bound of B\"ungener and Pfister~\cite{BP}, who use the method of Shavali and Zarrabi-Zadeh~\cite{SZ} with a better bound for one plane, gives about~$4.1$. The constant for bipartite graphs in the recent preprint~\cite{U} holds only for denser graphs, but if one begins with a larger complete bipartite graph, the same method gives about~$3.9$. (With the constant $\frac4{27}$ for bipartite graphs in our preprint~\cite{HC} one gets $\frac{27}{16}\approx1.69$ in the same way, which is still larger than~$\frac32$.) For $k=2$ the drawings of de Klerk, Pasechnik and Salazar have $\lfloor\frac a2\rfloor\lfloor\frac{a-1}2\rfloor\lfloor\frac b2\rfloor\lfloor\frac{b-1}2\rfloor$ crossings, and so they are optimal by the proof of the Zarankiewicz conjecture in the preprint~\cite{OAI}, for which there is also a formal proof in Lean in the same repository. For $k=3$ they are asymptotically optimal, and our preprint \cite[Theorem~1]{H} shows for which large $a$ and $b$ they are optimal. For $4\le k\le8$ the same preprint contains better lower bounds than Theorem~\ref{bipartite}, see \cite[Theorem~7]{H}. They show that for $k=4,5,6,7,8$ the drawings are asymptotically optimal up to a factor of at most $1.03$, $1.08$, $1.14$, $1.21$ and~$1.28$, respectively. For all $k\ge2$, \cite[Theorem~8(c)]{H} gives the constant $\frac{8k+3}{48k^3}$ instead of our $\frac{8k-2}{48k^3}$. So the drawings of de Klerk, Pasechnik and Salazar are asymptotically optimal up to a factor of less than~$\frac32$ for every~$k$. The proof of \cite[Theorem~8(c)]{H} combines Theorem~\ref{one} with an inequality that takes the order of the vertices into account.

\subsection{How to read this paper}
Sections~\ref{sec:one} to~\ref{upper} contain the complete proof of Theorem~\ref{main} and also prove Theorems~\ref{one} and~\ref{lemma}(a). Section~\ref{sec:quarter} contains the proofs of Theorems~\ref{lemma}(b), \ref{allgraphs} and~\ref{degree} and of Propositions~\ref{ladder}, \ref{outer} and~\ref{layer}. It uses only the numbers $x(ab)$ and $y(ab)$ from~\eqref{L} and the notation $[S]$ and $\posn t$ introduced there, and it can be read on its own. Section~\ref{sec:triangle} applies Theorem~\ref{one} to triangle-free graphs and to complete bipartite graphs. Section~\ref{sec:optimal} is about the optimal drawings of $K_n$, about graphs with few missing edges, and about drawings of $K_n$ with few crossings on every edge. It uses only Sections~\ref{sec:one} to~\ref{upper} and, in Section~\ref{sec:local}, Proposition~\ref{layer}(b). Section~\ref{sec:formal} describes the formal proof, and Section~\ref{sec:questions} contains some questions.

\section{One page}\label{sec:one}
\paragraph{Idea of the proof.} Theorem~\ref{one} is about a single page $G$. We draw the missing edges, that is, the edges of the complement $\co$, below the spine. This gives a $2$-page drawing of $K_n$, and for such drawings there is a well-known tool: for every edge $f$, count the number $L(f)$ of vertices on its left side and the number $R(f)$ of vertices on its right side. This way of counting crossings goes back to~\cite{AF05,LVWW} for point sets in the plane, and \'Abrego et al.~\cite{AAFRS1} extended it to $2$-page drawings. The sum of all products $L(f)R(f)$ determines $\cre(G)+\cre(\co)$. The difference $\cre(G)-\cre(\co)$ is, up to a constant, a sum over the edges of $G$ alone. Together this gives a formula for $\cre(G)$ (Lemma~\ref{identity}), and it remains to bound $\sum_fL(f)R(f)$ from above. For this we cut the products into levels, as in the introduction: for integers $s,t\ge0$ with $s+t=n-2$ we have $st=\sum_{i=0}^{n-2}\min\{s,t,i,n-2-i\}$, and we call the summand with index $i$ the part of the product in level~$i$, see Figure~\ref{figlevels} on the left. Lemma~\ref{levels} tells us two things about the contribution of a level to $2\cre(G)$: it is never negative, and for $i\le\frac{n-2}2$ it is at least $\sum_{f\in G}\min\{\ell(f),o(f),i\}$ minus a number that depends only on $n$ and $i$. We use the second fact for the $m$ lowest and, by symmetry, the $m$ highest levels, and the first fact for all others. This gives Theorem~\ref{one}, and it explains the weights $w_m(f)$.

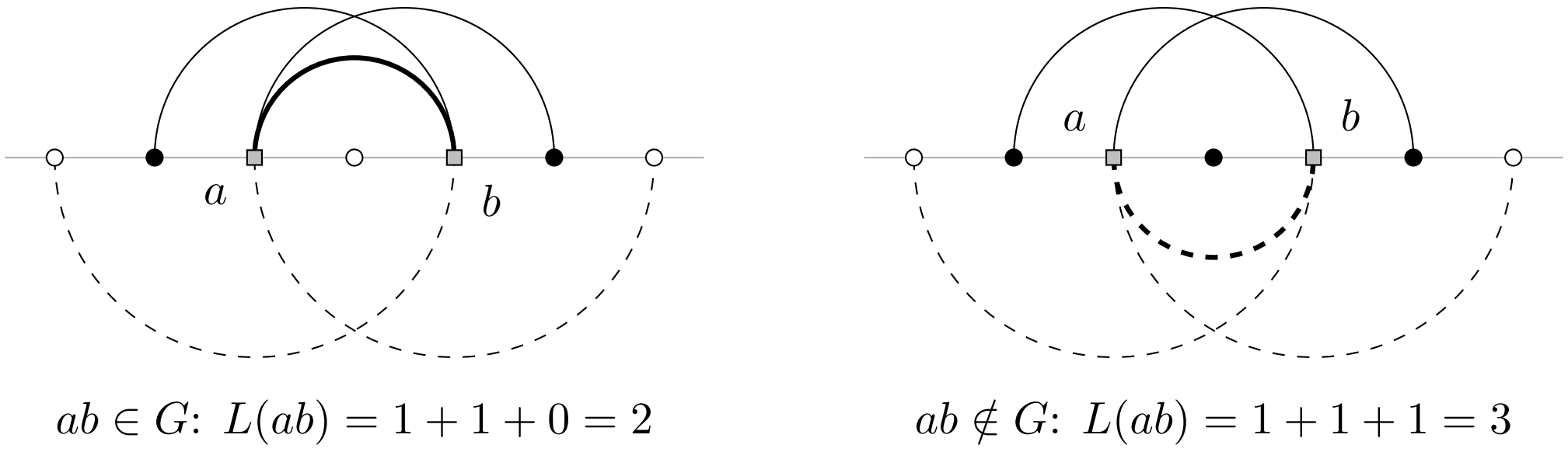
\begin{figure}[t]
\centering
\begin{tikzpicture}[scale=.85,
  v/.style={circle,draw,inner sep=1.4pt,fill=white},l/.style={circle,draw,inner sep=1.4pt,fill=black},e/.style={rectangle,draw,inner sep=1.8pt,fill=gray!50}]
\newcommand{\arc}[4][]{\draw[#1] (#2,0) arc[start angle=180,end angle=#4,radius={(#3-#2)/2}];}
\begin{scope}
 \draw[gray!60] (.5,0)--(7.5,0);
 \arc[very thick]{3}{5}{0}
 \arc{2}{5}{0}\arc{3}{6}{0}\arc[dashed]{1}{5}{360}\arc[dashed]{3}{7}{360}
 \foreach \i/\s in {1/v,2/l,4/v,6/l,7/v}{\node[\s] at (\i,0) {};}
 \node[e,label={[label distance=1pt]below left:$a$}] at (3,0) {};\node[e,label={[label distance=1pt]below right:$b$}] at (5,0) {};
 \node at (4,-2.65) {$ab\in G$: $L(ab)=1+1+0=2$};
\end{scope}
\begin{scope}[xshift=8.6cm]
 \draw[gray!60] (.5,0)--(7.5,0);
 \arc[very thick,dashed]{3}{5}{360}
 \arc{2}{5}{0}\arc{3}{6}{0}\arc[dashed]{1}{5}{360}\arc[dashed]{3}{7}{360}
 \foreach \i/\s in {1/v,2/l,4/l,6/l,7/v}{\node[\s] at (\i,0) {};}
 \node[e,label={[label distance=1pt]above left:$a$}] at (3,0) {};\node[e,label={[label distance=1pt]above right:$b$}] at (5,0) {};
 \node at (4,-2.65) {$ab\notin G$: $L(ab)=1+1+1=3$};
\end{scope}
\end{tikzpicture}
\caption{The left side of an edge $ab$. Edges of $G$ are drawn above the spine, the other edges below it (dashed). The black vertices lie on the left side of $ab$, the white ones on the right side. Only the edges that decide about the side of a vertex are shown.}\label{figleft}
\end{figure}

\paragraph{The left side of an edge.} Let $G$ be a graph with the vertices $1,\dots,n$. Draw the edges of $G$ above the spine and the edges of the complement $\co$ below it. For an edge $f=ab$ of $K_n$ with $a<b$ let $L(f)$ be the number of vertices $c$ on the left side of $f$, that is, such that the triangle $a\to b\to c$ is traversed counterclockwise, and let $R(f)=n-2-L(f)$. The orientation of a triangle is determined by its longest edge, the one between its first and its last vertex on the spine: if we visit the vertices from left to right, then we go around the triangle counterclockwise if this edge lies above the spine, and clockwise if it lies below. So a vertex $c$ outside the interval from $a$ to $b$ lies on the left side of $ab$ if and only if the longest edge of the triangle $abc$ belongs to $G$, and a vertex $c$ between $a$ and $b$ lies on the left side if and only if $ab\notin G$, see Figure~\ref{figleft}. For a statement $S$ let $[S]=1$ if $S$ is true and $[S]=0$ otherwise. Then
\begin{equation}\label{L}
L(ab)=\underbrace{\#\{c>b:ac\in G\}}_{x(ab)}+\underbrace{\#\{c<a:cb\in G\}}_{y(ab)}+\underbrace{[ab\notin G]\;\ell(ab)}_{z(ab)} .
\end{equation}
If we replace $G$ by $\co$, then $L$ and $R$ are interchanged. Sums over $f$ without further condition run over all edges of $K_n$, and $\posn t=\max\{t,0\}$.

\begin{lemma}\label{identity}
$\displaystyle 2\cre(G)=\sum_f\ell(f)\,o(f)+\sum_{f\in G}\ell(f)\,o(f)-\sum_fL(f)\,R(f)$.
\end{lemma}
\begin{proof}
The last sum counts the pairs of an edge $f$ and two further vertices on different sides of $f$. Consider four vertices $a<b<c<d$. The longest edges of the triangles $abc$, $abd$, $acd$, $bcd$ are $ac$, $ad$, $ad$, $bd$. So the pages of the edges $ac$, $bd$ and $ad$ determine which of the six edges separate the two other vertices. We write $e\sim f$ if the edges $e$ and $f$ lie on the same page, and $e\not\sim f$ otherwise.
\begin{center}
\begin{tabular}{l|cccccc}
edge&$ab$&$ac$&$bc$&$bd$&$cd$&$ad$\\\hline
the two other vertices&$c,d$&$b,d$&$a,d$&$a,c$&$a,b$&$b,c$\\
are separated if&$ac\not\sim ad$&$ac\sim ad$&$ac\not\sim bd$&$bd\sim ad$&$bd\not\sim ad$&never
\end{tabular}
\end{center}
Hence exactly one of $ab$ and $ac$ separates the two other vertices, and so does exactly one of $bd$ and $cd$. Together with $bc$ these are two edges if $ac$ and $bd$ lie on the same page, that is, if they cross, and three edges otherwise. Therefore
\[
\sum_fL(f)R(f)=3\tbinom n4-\cre(G)-\cre(\co).
\]
An edge $f$ belongs to $\ell(f)\,o(f)$ of the $\binom n4$ pairs $\{ac,bd\}$ with $a<b<c<d$. So $\sum_f\ell(f)o(f)=2\binom n4$, and $\sum_{f\in G}\ell(f)o(f)$ counts the pairs in $G$ twice, the mixed pairs once and the pairs in $\co$ not at all, that is, $\sum_{f\in G}\ell(f)o(f)=\binom n4+\cre(G)-\cre(\co)$. The claim follows.
\end{proof}

The next lemma compares the numbers $L(f)$ with $\ell(f)$ and $o(f)$, which do not depend on $G$. Fix a level $i$. Part~(b), applied to $G$ and to $\co$, will give the bound for the low levels. Parts~(a) and~(b) together will show that no level contributes a negative amount.

\begin{lemma}\label{levels}
For all integers $i\ge0$,
\begin{align*}
\textup{(a)}&\quad \sum_f\posn{i-\ell(f)}\ \le\ \sum_f\posn{i-L(f)}+\sum_{f\in G}\min\{\ell(f),i\},\\
\textup{(b)}&\quad \sum_f\posn{i-o(f)}+\sum_{f\notin G}\posn{i-o(f)}\ \le\ \sum_f\posn{i-L(f)}\qquad\text{if }i\le n-2.
\end{align*}
\end{lemma}
\begin{proof}
We use the numbers $x,y,z$ from~\eqref{L} and write them in triangular arrays with rows $a$ and columns $b$. For $n=5$ and $G=\{13,14,24,25\}$, for example, we get
\[
x+z:\quad\begin{array}{c|cccc}&2&3&4&5\\\hline 1&2&1&0&3\\2&&2&1&0\\3&&&0&1\\4&&&&0\end{array}
\qquad\qquad
y+z:\quad\begin{array}{c|cccc}&2&3&4&5\\\hline 1&0&0&0&3\\2&&1&1&0\\3&&&2&2\\4&&&&1\end{array}
\]
Every row on the left and every column on the right contains the numbers $0,1,2,\dots$ in some order. This is true for every $G$:
\begin{enumerate}
\item[(R)] \emph{Rows.} For fixed $a$, the numbers $x(ab)+z(ab)$ with $b=a+1,\dots,n$ are $0,1,\dots,n-a-1$ in some order.
\item[(C)] \emph{Columns.} For fixed $b$, the numbers $y(ab)+z(ab)$ with $a=1,\dots,b-1$ are $0,1,\dots,b-2$ in some order.
\end{enumerate}
To see (R), let $p$ be the number of neighbours of $a$ in $G$ after $a$. The $p$ edges $ab\in G$ give the values $0,\dots,p-1$. For $ab\notin G$ the value is $x(ab)+\ell(ab)$, and this is $p$ plus the number of $c$ between $a$ and $b$ with $ac\notin G$. So these edges give the values $p,\dots,n-a-1$. (C) is the mirror image of (R).

\emph{Proof of} (a). For $s\in\mathbb Z$ and every integer $t\ge0$ we have $\posn{s}=\posn{s-t}+\min\{t,\posn s\}$. We use this with $s=i-x(f)-z(f)$ and $t=y(f)$. For fixed~$a$, by~(R) the numbers $x(ab)+z(ab)$ are the numbers $\ell(ab)$ in some order. Because of $\posn{i-x(f)-z(f)}\le\posn{i-z(f)}$ we get
\[
\sum_f\posn{i-\ell(f)}=\sum_f\posn{i-x(f)-z(f)}\le\sum_f\posn{i-L(f)}+\sum_f\min\bigl\{y(f),\posn{i-z(f)}\bigr\}.
\]
So it suffices to show that for every $b$
\begin{equation}\label{col}
\sum_{a<b}\min\bigl\{y(ab),\posn{i-z(ab)}\bigr\}\ =\sum_{a<b,\ ab\in G}\min\{\ell(ab),i\}.
\end{equation}
(In the example above, both sides are $2$ for $b=5$ and $i=2$.) We build up the set $\{1,\dots,b-1\}$ from right to left, starting with the empty set. At every stage, $y(ab)$ counts only those neighbours of $b$ that are already present. Property~(C) holds at every stage, since it is~(C) for the graph without the vertices that are not yet present. When we add a new first vertex $a_0$, its own summand on the left-hand side is $0$, because $y(a_0b)=0$. If $a_0b\notin G$, then nothing else changes. If $a_0b\in G$, then $y(ab)$ increases by $1$ for all vertices $a$ present before. The summand of $ab$ increases, by $1$, if and only if $y(ab)+z(ab)<i$ held before. By~(C), the numbers $y(ab)+z(ab)$ of the $\ell(a_0b)$ vertices $a$ present before were $0,1,\dots,\ell(a_0b)-1$ in some order. So this happens $\min\{\ell(a_0b),i\}$ times. The right-hand side increases by the same number.

\emph{Proof of} (b). For $f=ab$ there are $a-1$ vertices before $a$ and $n-b$ vertices after $b$. So $x(f)\le n-b$, $y(f)\le a-1$ and $o(f)=(a-1)+(n-b)$. For fixed $a$, by (R) the numbers $x(ab)+z(ab)$ are a rearrangement of $0,\dots,n-a-1$, and so are the numbers $n-b$. For fixed $b$ the same holds for $y(ab)+z(ab)$ and $a-1$ by~(C). With
\[
u(f)=(a-1)+x(f)+z(f)\qquad\text{and}\qquad v(f)=(n-b)+y(f)+z(f)
\]
this gives $\sum_f\posn{i-u(f)}=\sum_f\posn{i-o(f)}=\sum_f\posn{i-v(f)}$. So (b) follows by summation if we show for every $f$ that
\begin{equation}\label{convex}
\posn{i-u(f)}+\posn{i-v(f)}\ \le\ \posn{i-L(f)}+[f\in G]\,\posn{i-o(f)} .
\end{equation}
The numbers $u(f)$ and $v(f)$ lie between $x(f)+y(f)+z(f)=L(f)$ and $o(f)+z(f)$, and both pairs have the same sum. Since $t\mapsto\posn{i-t}$ is convex, the left-hand side of~\eqref{convex} is at most $\posn{i-L(f)}+\posn{i-o(f)-z(f)}$. If $f\in G$, then $z(f)=0$, and this is the right-hand side of~\eqref{convex}. If $f\notin G$, then $o(f)+z(f)=n-2\ge i$, and the last term is $0$.
\end{proof}

\begin{proof}[Proof of Theorem~\ref{one}]
Let $N=n-2$. For integers $s,t\ge0$ with $s+t=N$ we have
\begin{equation}\label{layers}
st=\sum_{i=0}^N\min\{s,t,i,N-i\},\qquad \min\{s,t,i\}=i-\posn{i-s}-\posn{i-t}\quad\text{for }0\le i\le\tfrac N2 .
\end{equation}
Indeed, for $s\le t$ the sum counts the pairs $(i,j)$ with $1\le j\le s$ and $j\le i\le N-j$, and their number is $\sum_{j=1}^s(N+1-2j)=st$. The second equation holds since at most one of $s$ and $t$ is smaller than $i$. For $0\le i\le\frac N2$ let
\[
A_i=\sum_f\min\{L(f),R(f),i\},\quad B_i=\sum_f\min\{\ell(f),o(f),i\},\quad Y_i=\sum_{f\in G}\min\{\ell(f),o(f),i\},
\]
and $P_i=\sum_f\posn{i-\ell(f)}$, $Q_i=\sum_f\posn{i-o(f)}$. By Lemma~\ref{identity} and~\eqref{layers},
\begin{equation}\label{sum}
2\cre(G)=\sum_{i=0}^N\bigl(B_{i^*}+Y_{i^*}-A_{i^*}\bigr),\qquad i^*=\min\{i,N-i\}.
\end{equation}
We claim that for $0\le i\le\frac N2$
\begin{equation}\label{two}
A_i\le B_i+Y_i\qquad\text{and}\qquad A_i\le B_i+P_i-2Q_i .
\end{equation}
By~\eqref{layers}, $A_i=i\binom n2-\sum_f\posn{i-L(f)}-\sum_f\posn{i-R(f)}$ and $B_i=i\binom n2-P_i-Q_i$. For the first inequality add Lemma~\ref{levels}(a) for $G$ and Lemma~\ref{levels}(b) for $\co$. This gives
\[
P_i+Q_i+\sum_{f\in G}\posn{i-o(f)}\ \le\ \sum_f\posn{i-L(f)}+\sum_f\posn{i-R(f)}+\sum_{f\in G}\min\{\ell(f),i\},
\]
and $\min\{\ell(f),i\}-\posn{i-o(f)}=\min\{\ell(f),o(f),i\}$ since $\ell(f)+o(f)=N\ge2i$. For the second inequality add Lemma~\ref{levels}(b) for $G$ and for $\co$. This gives $3Q_i\le\sum_f\posn{i-L(f)}+\sum_f\posn{i-R(f)}$.

In words: level $i$ contributes $B_{i^*}+Y_{i^*}-A_{i^*}$ to $2\cre(G)$. By the first inequality in~\eqref{two} this is never negative. By the second one it is at least $Y_{i^*}-(P_{i^*}-2Q_{i^*})$, where $P_i-2Q_i$ depends only on $n$ and $i$. For the page in Figure~\ref{figlevels}, the second bound is better than the first one for $i^*=1$ and worse for $i^*=3$, and the two bounds agree for $i^*=0$ and $i^*=2$.

\begin{figure}[t]
\centering
\begin{tikzpicture}[scale=.55]
\foreach \i/\h in {1/1,2/2,3/2,4/2,5/2,6/1}{\foreach \j in {1,...,\h}{\draw[fill=gray!20] (\i,\j-1) rectangle ++(1,1);}}
\draw (0,0)--(8,0);
\foreach \i in {0,...,7}{\node[below] at (\i+.5,0) {\small$\i$};}
\node[left] at (0,-.5) {\small level $i$};
\end{tikzpicture}
\qquad
\raisebox{5pt}{\small\begin{tabular}{l|cccccccc}
level $i$&0&1&2&3&4&5&6&7\\\hline
contribution to $2\cre(G)$&0&3&0&0&0&0&3&0\\
first inequality: $\ge$&0&0&0&0&0&0&0&0\\
second inequality: $\ge$&0&3&0&$-6$&$-6$&0&3&0
\end{tabular}}
\caption{Levels for $n=9$. Left: the product $2\cdot5=10$ as a sum over the levels $0,\dots,7$. Right: the first page of Figure~\ref{fig}, which has $3$ crossings, and the two bounds from~\eqref{two}.}\label{figlevels}
\end{figure}

Since $2m\le N+1$, there are exactly $2m$ indices $i$ in~\eqref{sum} with $i^*<m$, two for each value $i^*\in\{0,\dots,m-1\}$. For these indices we use the second inequality in~\eqref{two}, for all others the first one. We obtain
\[
\cre(G)\ \ge\ \sum_{i=0}^{m-1}(Y_i-P_i+2Q_i).
\]
There are $j+1$ edges $f$ with $o(f)=j$ and $n-1-j$ edges with $\ell(f)=j$. So $Q_i=\sum_{j<i}(j+1)(i-j)=\binom{i+2}3$ and $P_i=\sum_{j<i}(n-1-j)(i-j)=n\binom{i+1}2-\binom{i+2}3$. Hence
\[
\cre(G)\ \ge\ \sum_{f\in G}w_m(f)+\sum_{i=0}^{m-1}\Bigl(3\tbinom{i+2}3-n\tbinom{i+1}2\Bigr)=\sum_{f\in G}w_m(f)+3\tbinom{m+2}4-n\tbinom{m+1}3 .\qedhere
\]
\end{proof}

\begin{remark}
An edge $f$ of a $2$-page drawing of $K_n$ is called a \emph{$j$-edge} if $\min\{L(f),R(f)\}=j$. For $1\le i\le\frac{n-2}2$, the left-hand side of
\[
\sum_f\posn{i-L(f)}+\sum_f\posn{i-R(f)}\ \ge\ 3\binom{i+2}3
\]
counts every $j$-edge with $j<i$ exactly $i-j$ times. This inequality is the main step in the proof of $\nu_2(K_n)=Z_2(n)$ in~\cite{AAFRS1,AAFRS2}, where the left-hand side is called the number of $(\le\le i-1)$-edges. Lemma~\ref{levels}(b), applied to $G$ and to $\co$, proves it in a few lines.
\end{remark}

\section{Lower bounds for \texorpdfstring{$k$}{k} pages}\label{lower}
Consider a $k$-page drawing $D$ of a graph $G$ with $n$ vertices, and let $1\le m\le\frac{n-1}2$. For every page, the edges on this page form a graph with the same $n$ vertices. We apply Theorem~\ref{one} to these $k$ graphs and add the inequalities. The number of crossings satisfies
\begin{equation}\label{pages}
\cre(D)\ \ge\ \sum_{f\in G}w_m(f)-kn\binom{m+1}3+3k\binom{m+2}4 .
\end{equation}
Since $B_i=i\binom n2-P_i-Q_i=i\binom n2-n\binom{i+1}2$ for $i<m$, the sum of the weights of all edges of $K_n$ is
\begin{equation}\label{all}
\sum_fw_m(f)=\sum_{i=0}^{m-1}B_i=\binom m2\binom n2-n\binom{m+1}3 .
\end{equation}

\begin{proof}[Proof of Theorem~\ref{main}, lower bound]
For $k=1$, every set of four vertices gives exactly one crossing, and $Z_1(n)=F(n,n)=\binom n4$. Let $k\ge2$ and $m=\lfloor\frac{n-1}k\rfloor$. If $m=0$, then $n\le k$ and $Z_k(n)=0$. Otherwise $1\le m\le\frac{n-1}2$, and \eqref{pages} and~\eqref{all} give
\[
\nu_k(K_n)\ \ge\ \binom m2\binom n2-(k+1)\,n\binom{m+1}3+3k\binom{m+2}4 .
\]
The right-hand side is a sum over the levels $i=0,\dots,m-1$. With $i=j-1$, its summands are
\[
(j-1)\binom n2-(k+1)\,n\binom j2+3k\binom{j+1}3=\tfrac12\,(j-1)(n-1-j)(n-kj)\qquad\text{for }j=1,\dots,m .
\]
They are positive for $1<j<\frac nk$ and not positive for $\frac nk\le j\le n-1$, and this is the reason for our choice of $m$. A summand with $kj=n$ would be $0$, so
\[
\nu_k(K_n)\ \ge\ \tfrac12\sum_{j=1}^{\lfloor n/k\rfloor}(j-1)(n-1-j)(n-kj) .
\]
It remains to show that this sum is $Z_k(n)$. For $0\le r\le n$ we have
\begin{equation*}
F(r,n)=\tfrac12\sum_{j=1}^r(r-j)(j-1)(n-1-j) ,
\end{equation*}
since both sides vanish for $r=0$, and for both sides the difference between the values for $r+1$ and for $r$ is $\frac12\sum_{j=1}^r(j-1)(n-1-j)=\frac1{12}\,r(r-1)(3n-5-2r)$. Let $r_1,\dots,r_k$ be $n\bmod k$ numbers $\lfloor\frac nk\rfloor+1$ and $k-(n\bmod k)$ numbers $\lfloor\frac nk\rfloor$. Then $Z_k(n)=\sum_pF(r_p,n)$ and $\sum_pr_p=n$. For every integer $j\ge1$, the sum $\sum_p\posn{r_p-j}$ is $n-kj$ if $j\le\frac nk$, and $0$ if $j>\frac nk$. Hence $Z_k(n)$ is the sum above.
\end{proof}

\begin{proof}[Proof of Theorem~\ref{lemma}\textup{(a)}]
The $\binom n2-e$ edges of $K_n$ that do not belong to~$G$ have weights of at most $\binom m2$. So \eqref{all} gives $\sum_{f\in G}w_m(f)\ge e\binom m2-n\binom{m+1}3$. By~\eqref{pages}, every $k$-page drawing $D$ of $G$ satisfies, for $1\le m\le\frac{n-1}2$,
\[
\cre(D)\ \ge\ e\binom m2-(k+1)\,n\binom{m+1}3=\tfrac1{12}\,m(m-1)\bigl(6e-2(m+1)(k+1)n\bigr).
\]
Let $x=\frac{2e}{(k+1)n}\ge2$ and $m=\lfloor x\rfloor$. Since $2e\le n(n-1)$, we have $1\le m\le\frac{n-1}{k+1}\le\frac{n-1}2$. The bound is $\frac{(k+1)n}{12}\,m(m-1)(3x-2m-2)$, and
\[
m(m-1)(3x-2m-2)-x(x-1)(x-2)=(x-m)(m+1-x)(x+2m-2)\ \ge\ 0 .
\]
Hence $\cre(D)\ge\frac{(k+1)n}{12}\,x(x-1)(x-2)$, and this is the claim.
\end{proof}

\begin{remark}
If we keep the last term of~\eqref{pages}, we get for two pages and $1\le m\le\frac{n-1}2$ the bound
\[
\nu_2(G)\ \ge\ \binom m2\Bigl(e-(m+1)\,n+\binom{m+2}2\Bigr).
\]
For $m=2$ this is $e-3n+6$, the bound that also follows from Euler's formula. For $G=K_n$ and $m=\lfloor\frac{n-1}2\rfloor$ it is~$Z_2(n)$. By our preprint \cite[Theorem~1]{HC}, this bound holds for arbitrary drawings in the plane, too.
\end{remark}

\section{Drawings}\label{upper}
The upper bound $\nu_k(K_n)\le Z_k(n)$ is known~\cite{DDS,KPS}. We include a short proof. For $n\le2$ both sides are~$0$, so let $n\ge3$. Say that the edge $ab$ belongs to class $(a+b)\bmod n$. If the vertices are placed on a circle as the corners of a regular $n$-gon, the $n$ classes are the classes of parallel segments. Divide the $n$ classes into $k$ intervals of consecutive classes, where $n\bmod k$ intervals have $\lfloor\frac nk\rfloor+1$ classes and the others have $\lfloor\frac nk\rfloor$ classes, and draw the edges with classes in the $p$-th interval on page~$p$, see Figure~\ref{fig}. Shifting all intervals by the same number of classes gives $n$ such drawings, which are not always different.

\begin{lemma}\label{strip}
Let $0\le r\le n$. On average over the $n$ positions of an interval of $r$ consecutive classes, the graph formed by the edges in these classes has $F(r,n)$ crossings.
\end{lemma}
\begin{proof}
Let $a<b<c<d$. The classes of $ac$ and $bd$ differ by $\delta=(b-a)+(d-c)\in\{2,\dots,n-2\}$. Both lie in the interval if and only if it begins $u$ classes before the class of $ac$ with $0\le u<r-\delta$, or $u$ classes before the class of $bd$ with $0\le u<r-n+\delta$. These positions are different: the position given by $u$ in the first case and the one given by $u'$ in the second case agree only if $u'-u\equiv\delta$ modulo~$n$, but $r\le n$ gives $\delta-n<u'-u<\delta$. So there are $\posn{r-\delta}+\posn{r-n+\delta}$ of them. There are $(\delta-1)\binom{n-\delta}2$ quadruples with a given value of $\delta$. To see this, let $i=b-a$ and $j=c-i$. Then the quadruple is $a<a+i<j+i<j+\delta$, and the only conditions are $1\le i\le\delta-1$ and $1\le a<j\le n-\delta$. By exchanging $\delta$ and $n-\delta$ in one part of the sum, we get
\[
\sum_{\delta=1}^{n-1}\Bigl(\posn{r-\delta}+\posn{r-n+\delta}\Bigr)(\delta-1)\tbinom{n-\delta}2=\sum_{\delta=1}^{r}(r-\delta)\Bigl((\delta-1)\tbinom{n-\delta}2+(n-\delta-1)\tbinom\delta2\Bigr)
\]
crossings in total. The last factor is $\frac n2(\delta-1)(n-\delta-1)$, and by the formula for $F(r,n)$ in Section~\ref{lower} we have $\sum_{\delta=1}^r(r-\delta)(\delta-1)(n-\delta-1)=2F(r,n)$.
\end{proof}

So the $n$ drawings have $Z_k(n)$ crossings on average, and $\nu_k(K_n)\le Z_k(n)$. This completes the proof of Theorem~\ref{main}. Since no drawing has fewer than $Z_k(n)$ crossings, every one of the $n$ drawings has exactly $Z_k(n)$ crossings. In Section~\ref{sec:optimal} we will see for which $n$ and $k$ there are other drawings with $Z_k(n)$ crossings.

In the same way we see that Theorem~\ref{one} is sharp. Let $G$ consist of all edges of $r\in\{m,m+1\}$ consecutive classes. By~\eqref{all}, the average over all positions of the right-hand side in Theorem~\ref{one} is
\[
\frac rn\Bigl(\binom m2\binom n2-n\binom{m+1}3\Bigr)-n\binom{m+1}3+3\binom{m+2}4 ,
\]
and this equals $F(r,n)$ for $r=m$ and for $r=m+1$. So there is equality for every position.

\section{The constants in the crossing lemma}\label{sec:quarter}
\subsection{Drawings with few crossings}\label{sec:few}
Let $G$ be a graph with the vertices $1,\dots,n$, drawn on one page. As in~\eqref{L}, for $a<b$ let $x(ab)$ be the number of neighbours of $a$ after $b$ and $y(ab)$ the number of neighbours of $b$ before $a$. Two edges $a'b$ and $ab'$ with $a'<a<b<b'$ cross, and every crossing has this form, so
\begin{equation}\label{xy}
\cre(G)=\sum_{a<b}x(ab)\,y(ab).
\end{equation}
For graphs with few edges, this formula is more convenient than Lemma~\ref{identity}.

The drawings for Proposition~\ref{ladder} contain two kinds of edges. Every page gets a block of consecutive classes of parallel segments, as in Section~\ref{upper}, but now most of the classes do not belong to any block. In addition, all pairs of vertices with a small distance on the spine are joined, and the page of such a short edge depends only on this distance. The precise definition is as follows. Let $k,S\ge1$ and $\sigma=2S+1$, and let $t$ be an integer. We define a drawing $D$ on the pages $0,\dots,k-1$ with the vertices $1,\dots,n$ in this order on the spine. Two vertices $a<b$ with $b-a\le S$ are joined by a \emph{short} edge on the page $(b-a)\bmod k$. Two vertices $a<b$ with $b-a>S$ are joined by a \emph{long} edge on page $i$ if $t+i\sigma<a+b\le t+(i+1)\sigma$ with $0\le i<k$. There are no other edges. So the long edges of page $i$ belong to $\sigma$ consecutive classes, and $t$ describes the position of the blocks.

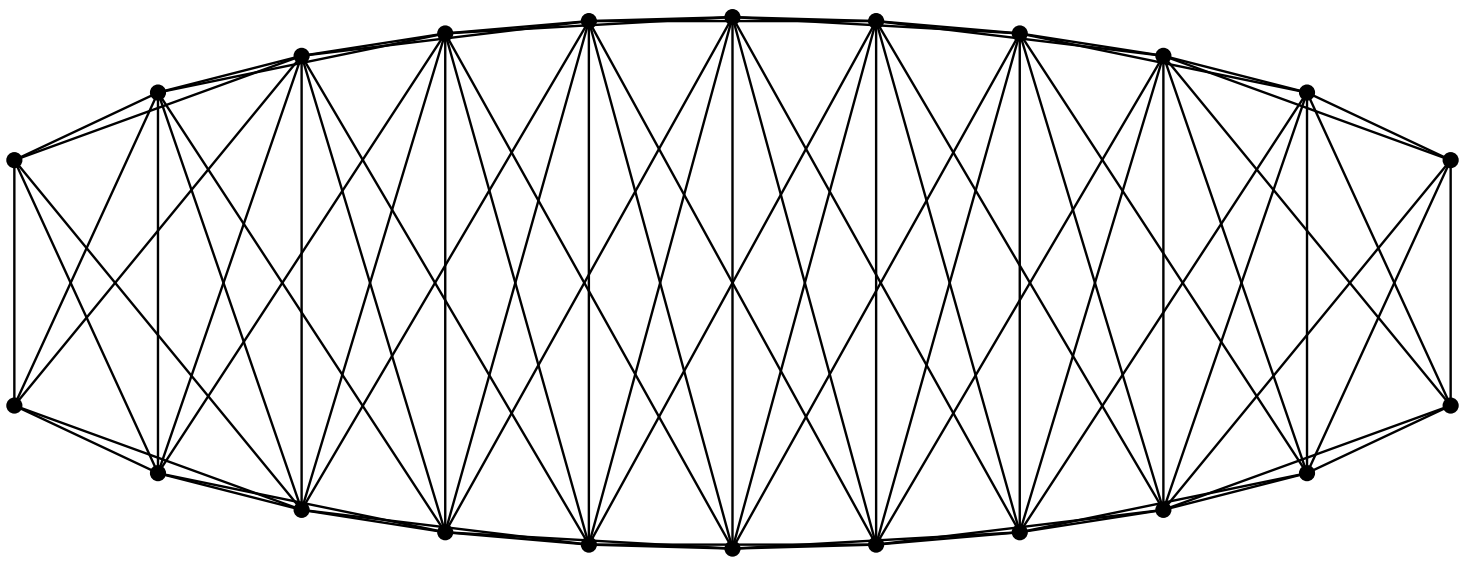
\begin{figure}[t]
\centering
\begin{tikzpicture}[scale=.95]
\foreach \a in {1,...,11}{
  \pgfmathsetmacro{\x}{-1.0*(6-\a)}
  \pgfmathsetmacro{\y}{0.25+1.6*sqrt(1-(\x/5.4)^2)}
  \coordinate (o\a) at (\x,\y); \coordinate (u\a) at (\x,-\y);}
\foreach \a in {1,...,11}{\foreach \b in {1,...,11}{
  \pgfmathtruncatemacro{\d}{abs(\a-\b)}
  \ifnum\d<3 \draw[line width=.45pt] (o\a)--(u\b);
    \ifnum\a<\b \draw[line width=.45pt] (o\a)--(o\b); \draw[line width=.45pt] (u\a)--(u\b);\fi\fi}}
\foreach \a in {1,...,11}{\fill (o\a) circle (1.6pt); \fill (u\a) circle (1.6pt);}
\end{tikzpicture}
\caption{The ladder with $M=11$ rungs and $w=2$. The vertices are placed on a closed curve.}\label{figladder}
\end{figure}

For $k=1$, $n=2M$, $S=w$ and $t=2M-w$ this is a \emph{ladder} with $M$ rungs: the vertices $a$ and $2M+1-a$ are the ends of rung $a$, for $1\le a\le M$, and two vertices are adjacent if and only if their rungs differ by at most $w$, see Figure~\ref{figladder}.

\begin{lemma}\label{few}
For every $t$, the drawing $D$ has at most
\begin{equation}\label{count}
n\Bigl(\frac{S(S-1)(2S-1)}{6k}+\frac{(k-1)S(S-1)}{2k}+\frac{S(S-1)(2S+1)}2+\frac{kS(4S^2-1)}6\Bigr)
\end{equation}
crossings, and this is at most $\frac{(2k+1)(k+1)}{3k}\,nS^3$.
\end{lemma}
\begin{proof}
Consider two vertices $a<b$ with $b-a=j$ and a page $i$. Let $m_i$ be the number of $u\in\{j+1,\dots,S\}$ with $u\equiv i\pmod k$. On page $i$, at most $m_i$ short edges connect $a$ with vertices after $b$, and at most $m_i$ short edges connect $b$ with vertices before $a$. Write $a+b=t+i\sigma+r$. If $1\le r\le\sigma$, then at most $\sigma-r$ long edges of page $i$ connect $a$ with vertices after $b$, and at most $r-1$ connect $b$ with vertices before $a$. Otherwise one of these two numbers is $0$, and the other one is at most $\sigma$. So the pair $a,b$ contributes at most $m_i^2+\sigma m_i$ to the sum~\eqref{xy} for page $i$, plus $(r-1)(\sigma-r)$ if $1\le r\le\sigma$.

We have $\sum_im_i=\posn{S-j}$ and $m_i\le\frac1k(S-j+k-1)$ for $j\le S$. Hence for $j\le S$ the sum of the terms $m_i^2+\sigma m_i$ over all pages is at most $\frac1k(S-j)^2+\frac{k-1}k(S-j)+\sigma(S-j)$, and for $j\ge S$ it is $0$. There are at most $n$ pairs $a<b$ with a given distance, and at most $\frac n2$ pairs with a given sum. Since $\sum_{r=1}^\sigma(r-1)(\sigma-r)=\frac16\sigma(\sigma-1)(\sigma-2)=\frac13S(4S^2-1)$, summation gives the bound~\eqref{count}. The coefficients of $S^3$, $S^2$ and $S$ in the bracket are $\frac{(2k+1)(k+1)}{3k}$, $-\frac1k$ and $-\frac{k^2+6k-4}{6k}$. This proves the second claim.
\end{proof}

\begin{proof}[Proof of Proposition~\ref{ladder}]
Let $D$ be the drawing with an integer $S\ge\max\{B,1\}$ and $t=n$. It has $\sum_{j=1}^S(n-j)\ge Sn-S^2$ short edges. For every $s\in\{n+1,\dots,n+k\sigma\}$ the pairs $a$, $s-a$ with $s-n\le a<\frac12(s-S)$ are long edges. These are at least $n-\frac12(s+S)\ge\frac12(n-k\sigma-S)$ edges. Since $\frac12k\sigma=kS+\frac k2$,
\[
e\ \ge\ Sn-S^2+\tfrac12k\sigma(n-k\sigma-S)\ =\ (k+1)Sn+\tfrac12kn-S^2-\tfrac12k\sigma(k\sigma+S) .
\]
So $e\ge(k+1)Sn\ge Bn$ if $n$ is large enough. By Lemma~\ref{few},
\[
\cre(D)\ \le\ \frac{(2k+1)(k+1)}{3k}\,nS^3=\frac{2k+1}{3k(k+1)^2}\cdot\frac{\bigl((k+1)Sn\bigr)^3}{n^2}\ \le\ \frac{2k+1}{3k(k+1)^2}\cdot\frac{e^3}{n^2} .
\]
Every vertex is adjacent to at most $S+k\sigma$ vertices before it. So $e\le(S+k\sigma)n$, and this is at most $n^2/B$ if $n$ is large enough.
\end{proof}

\begin{remark}[on the extended abstract~\cite{AF}]
The ladders show that two conjectures and a lower bound in~\cite{AF} do not hold as stated. The conjectures are about drawings on one page in which consecutive vertices of the circle are not adjacent. They state that
\[
\cre(D)\ \ge\ \tfrac1{12}\,r(3r-5)(e+1)-\tfrac1{12}\,r(r-1)^2(n-2)
\]
for all integers $r\ge3$ \cite[Conjecture~5]{AF}, and in particular for $r=\lceil2(e+1)/(n-2)\rceil$ \cite[Conjecture~6]{AF}. For $r\in\{3,4,5\}$ this is \cite[Theorem~3]{AF}. For $r=7$ it does not always hold: if we delete the $16$ edges between consecutive vertices from the ladder with $M=8$ and $w=2$, we get a drawing with $n=16$, $e=44$, $\lceil2(e+1)/(n-2)\rceil=7$ and $125$ crossings, but the right-hand side for $r=7$ is $126$.

The lower bound in \cite[Theorem~1]{AF} is $\frac{512}{2025}(e-n)^3/n^2$ for $e\ge\frac{61}{16}n$. The ladder with $M=5000$ and $w=40$ has $n=10\,000$ vertices, $e=801\,720$ edges and $1\,254\,375\,740$ crossings, which is less than $\frac{512}{2025}(e-n)^3/n^2\approx1\,254\,757\,446$. The calculation sketched in~\cite{AF} ends with an additional error term $o(e^3/n^2)$. With such an error term the bound does not hold either, since $\frac{512}{2025}>\frac14\ge c_1$. The argument applies \cite[Theorem~3]{AF} to a random induced subgraph. This theorem assumes that consecutive vertices are not adjacent, and a random induced subgraph need not have this property: two adjacent vertices become consecutive if all vertices between them are removed. The inequalities of \cite[Theorem~3]{AF} themselves are not affected by our examples.
\end{remark}

\subsection{Outer \texorpdfstring{$q$}{q}-planar graphs}\label{sec:outer}
We first compare Proposition~\ref{outer}(a) with earlier results. The best graphs known before are obtained by gluing together complete graphs along edges, after deleting some of their diagonals~\cite{AKFLS}. For $q\le4$ this is optimal up to an additive constant \cite[Theorem~4 in version~3 on arXiv]{AKFLS}. In version~2 of~\cite{AKFLS} on arXiv, \'Abrego et al.\ conjectured the same for all~$q$ (Conjecture~14). In version~3 they no longer state this conjecture, and they write that they do not believe that these constructions are optimal for $q\ge7$. For $q=5$ the conjecture would mean that the maximum number of edges is $\frac{18}5n+O(1)$, but B\"ungener, Franz, Kaufmann and Pfister found outer $5$-planar graphs with $3.7n-6.4$ edges for infinitely many $n$ \cite[Theorem~2]{BFKP}. For $q=8$, Proposition~\ref{outer}(a) with $w=2$ gives $\frac92n-12$ edges instead of $\frac{13}3n+O(1)$.

\begin{proof}[Proof of Proposition~\ref{outer}\textup{(a)}]
We take the ladder with $M$ rungs. It has $M+4\sum_{j=1}^w(M-j)=(4w+1)M-2w(w+1)$ edges. We count the edges that cross an edge $f$. First let $f$ connect two vertices on the same side whose rungs differ by $j\le w$. Every edge that crosses $f$ has an end $v$ between the ends of $f$. If $v$ is $i$ rungs away from one end of $f$ and $j-i$ rungs from the other one, then on this side it has at most $w-i$ and $w-j+i$ neighbours beyond the ends of $f$, and it has at most $2w+1$ neighbours on the other side. So $f$ is crossed at most $(j-1)(4w+1-j)\le(w-1)(3w+1)$ times. Now let $f$ connect the two sides, and let its ends be on the rungs $r$ and $r+t$ with $|t|\le w$. For each end of $f$ there are at most $\binom w2$ edges on its side that pass over it, and at most $\binom{w+t}2+\binom{w-t}2$ of the edges between the two sides cross $f$. So $f$ is crossed at most $w(w-1)+w^2+t^2-w\le w(3w-2)$ times.
\end{proof}

For part~(b) we take a smallest counterexample. Then every set of vertices has many edges, see~\eqref{touch}. We look at a shortest interval of a certain minimum length that is left by at most $q$ edges. By~\eqref{touch} only few pairs of vertices of this interval are not adjacent. On the other hand, the choice of the interval and the vertices in its middle give us many such pairs, and together these are too many.

\begin{proof}[Proof of Proposition~\ref{outer}\textup{(b)}]
In this proof the letters $m$, $N$, $T$ and $h$ have a local meaning; in particular, $m$ is the number of vertices of an interval. We may assume that $q=(20s)^2$. Let $c=28s+3$ and $\ell=35s$. Suppose that the claim does not hold, and let $G$ be an outer $q$-planar graph with more than $cn$ edges and with the smallest possible number $n$ of vertices, drawn on one page such that every edge is crossed at most $q$ times. If we delete $j\ge1$ vertices, then at most $c(n-j)$ edges are left. So
\begin{equation}\label{touch}
\text{for any $j\ge1$ vertices, more than $cj$ edges of $G$ have an end among them.}
\end{equation}

\paragraph{Step 1: a short interval.} An \emph{interval} is a set $J$ of consecutive vertices on the spine. We call the vertex directly before $J$ and the vertex directly after $J$, if they exist, the \emph{border vertices} of~$J$. Let $\lambda(J)$ be the number of edges that connect a vertex of $J$ with a vertex that is neither in $J$ nor a border vertex of~$J$. If $J$ consists of the vertices between the ends of an edge~$f$, then these are the edges that cross~$f$, and so $\lambda(J)\le q$.

For the set of all vertices we have $\lambda=0$, and $n>2c>\ell$, because $G$ has at most $\frac12n(n-1)$ edges. So there is an interval $J$ with at least $\ell$ vertices and $\lambda(J)\le q$. We take a shortest one. Let $m$ be the number of its vertices. We claim:
\begin{enumerate}
\item[(i)] All neighbours in $J$ of the border vertex before $J$ are among the first $\ell$ vertices of~$J$, and all neighbours in $J$ of the border vertex after $J$ are among the last $\ell$ vertices of~$J$.
\item[(ii)] If $xy$ is an edge with both ends in $J$ and $x$ is before~$y$, then $y$ is one of the first $\ell$ vertices of~$J$, or $x$ is one of the last $\ell$ vertices of~$J$.
\end{enumerate}
If the border vertex before $J$ has a neighbour in $J$ that is not among the first $\ell$ vertices, then the vertices between these two form an interval with at least $\ell$ vertices and $\lambda\le q$ that is shorter than~$J$. This is impossible, and (i) follows by symmetry. Now suppose that (ii) does not hold for some edges, and let $xy$ be one of them with the largest distance between its ends. Let $J_1$ be the set of the vertices of $J$ after~$x$, $J_2$ the set of the vertices of $J$ before~$y$, and $J_0$ the set of the vertices between $x$ and~$y$. Both $J_1$ and $J_2$ have at least $\ell$ vertices and are shorter than~$J$, so
\[
\lambda(J_1)+\lambda(J_2)\ >\ 2q\ \ge\ \lambda(J)+\lambda(J_0) .
\]
On the other hand, let $X$ consist of the border vertex before $J$ and the vertices of $J$ up to~$x$, and $Y$ of the vertices of $J$ from $y$ on and the border vertex after~$J$. By (i) and by the choice of~$xy$, the only possible edges between $X$ and $Y$ are $xy$ and the edge between the two border vertices of~$J$, and they are not counted at all. We claim that every other edge is counted in $\lambda(J_1)+\lambda(J_2)$ as often as in $\lambda(J)+\lambda(J_0)$, which is a contradiction. To see this, let $O$ be the set of all vertices outside $X\cup J_0\cup Y$. An edge with both ends in the same one of the four sets $X$, $J_0$, $Y$, $O$ is not counted in any of the four numbers, and an edge between $J_0$ and $O$ is counted in all of them. An edge between $X$ and $O$ is counted in $\lambda(J_2)$ and in $\lambda(J)$, or not at all if its end in $X$ is the border vertex. An edge between $X$ and $J_0$ is counted in $\lambda(J_1)$ and in $\lambda(J_0)$, or not at all if its end in $X$ is~$x$. For $Y$ the same holds, with $J_1$ and $J_2$ exchanged.

\paragraph{Step 2: gaps.} By~(i) at most $2\ell$ edges connect $J$ with its border vertices, and at most $q$ edges connect $J$ with other vertices outside~$J$. So by~\eqref{touch} more than $cm-q-2\ell$ edges have both ends in~$J$. If $m>2\ell$, then by~(ii) each of them connects two of the first $\ell$ or two of the last $\ell$ vertices of~$J$, and so $cm-q-2\ell<\ell(\ell-1)$. But for $m\ge70s$ the left-hand side is at least $1560s^2+140s$, and the right-hand side is $1225s^2-35s$. Hence $\ell\le m\le2\ell$.

A \emph{gap} is a pair of vertices of $J$ that are not adjacent. There are at most $N$ gaps, where
\[
2N=m(m-1)-2\bigl(cm-q-2\ell+1\bigr) .
\]
By~(ii) none of the first $m-\ell$ vertices of $J$ is adjacent to one of the last $m-\ell$ vertices. These are $(m-\ell)^2$ gaps.

\paragraph{Step 3: a vertex in the middle.} Let $m=T+1+2h$ with integers $T,h\ge1$. We call the first $h$ and the last $h$ vertices of $J$ the \emph{outer} vertices. Let $y_0,\dots,y_T$ be the other ones, from left to right, and let $w_i$ be the number of gaps that consist of $y_i$ and an outer vertex. We claim that
\begin{equation}\label{middle}
(2c-3+2T)\,w_i\ \ge\ 4i(T-i)\qquad\text{for }0\le i\le T
\end{equation}
if
\begin{equation}\label{conditions}
T^2\le(2c-3)(m-3)-4q-2N\qquad\text{and}\qquad T^2\le(2c-3+2T)\,h .
\end{equation}
Since $4i(T-i)\le T^2$, this is clear for $w_i\ge h$. Let $w=w_i<h$. Then $y=y_i$ has neighbours among the first $h$ and among the last $h$ vertices of~$J$. Let $x$ be the first and $z$ the last neighbour of $y$ in~$J$, and let $P$ and $R$ be the sets of the vertices between $x$ and~$y$ and between $y$ and~$z$, with $p$ and $r$ elements. The vertices of $J$ before $x$ and after $z$ form gaps with~$y$, so there are at most $w$ of them. Hence $p+r\ge m-3-w$ and $|p-r|\le|T-2i|+w$. Now we count the edges with an end in $P\cup R$. At most $\frac12p(p-1)+\frac12r(r-1)$ of them lie inside $P$ or inside~$R$, at most $2p+2r$ connect $P$ with $x$ or $y$ or $R$ with $y$ or~$z$, and all others cross $xy$ or~$yz$. The $g$ edges between $P$ and $R$ cross both, so there are at most $2q-g$ others. By~\eqref{touch}
\[
c(p+r)\ <\ \tfrac12p(p+3)+\tfrac12r(r+3)+2q-g ,
\]
and since there are $pr-g\le N$ gaps between $P$ and~$R$,
\[
2N\ \ge\ 2pr-2g\ >\ (2c-3)(p+r)-(p-r)^2-4q\ \ge\ (2c-3)(m-3-w)-\bigl(|T-2i|+w\bigr)^2-4q .
\]
With the first condition in~\eqref{conditions} we get $T^2<(2c-3)w+(|T-2i|+w)^2$, that is,
\[
4i(T-i)\ =\ T^2-(T-2i)^2\ <\ (2c-3)w+\bigl(2|T-2i|+w\bigr)w .
\]
If $w\le T-|T-2i|$, then the last bracket is at most $T+|T-2i|\le2T$, and \eqref{middle} follows. Otherwise $w>T-|T-2i|=2\min\{i,T-i\}$, and $4i(T-i)\le2T\cdot2\min\{i,T-i\}\le2Tw$.

\paragraph{Step 4: conclusion.} The numbers in our estimates are $2c-3=56s+3$ and
\begin{align*}
(2c-3)(m-3)-4q-2N\ &=\ -m^2+(112s+10)m-2400s^2-308s-7 ,\\
D\ :=\ 2N-2(m-\ell)^2\ &=\ -m^2+(84s-7)m-1650s^2+140s-2 .
\end{align*}
By Step~2 we have $D\ge0$. For $m\ge53s$ this is impossible, since $D$ is decreasing in $m$ for $m\ge42s$, and $D=-7s^2-231s-2$ for $m=53s$. For $35s\le m<53s$ we choose $T$ and $h=\frac12(m-1-T)$ as follows, where $T$ is that one of the two given numbers for which $h$ is an integer.
\begin{center}\small\renewcommand{\arraystretch}{1.15}
\begin{tabular}{@{}lll@{}}
\hline
$35s\le m<39s$&$T=m-1-18s$&$h=9s$\\
$39s\le m<49s$&$T\in\{21s-1,21s\}$&$h\ge9s$\\
$49s\le m<53s$&$T\in\{17s-1,17s\}$&$h\ge16s$\\
\hline
\end{tabular}
\end{center}
In all three cases $T\le21s$, and $h\ge9s$ because $h$ is an integer. So $T(T-2h)\le63s^2\le(56s+3)h$, and this is the second condition in~\eqref{conditions}. In the first condition, we may replace $T$ by the upper bounds $m-1-18s$, $21s$ and $17s$, respectively. Then the right-hand side minus $T^2$ is a concave function of~$m$ in each of the three ranges, and we only have to look at the ends of the ranges. The values there are $6s^2+76s-8$ and $6s^2+124s-8$ in the first range, $6s^2+82s-7$ and $246s^2+182s-7$ in the second, and $398s^2+182s-7$ and $438s^2+222s-7$ in the third. So \eqref{conditions} and \eqref{middle} hold. Moreover, $m+1+T\le70s=2\ell$, that is, $m-\ell\le h$. Hence the $(m-\ell)^2$ gaps in Step~2 consist of two outer vertices, and they are different from the gaps counted in~\eqref{middle}. So $2\sum_iw_i\le D$. Since $\sum_{i=0}^Ti(T-i)=\frac16(T^3-T)$, \eqref{middle} gives
\begin{equation}\label{last-step}
4(T^3-T)\ \le\ 3\,(56s+3+2T)\,D .
\end{equation}
But this is not true. We have seen that $D\ge0$. In the second range $D\le114s^2-154s+11$, because the maximum over all real $m$ is attained for $m=42s-\frac72$. So for $T\le21s$ the right-hand side of~\eqref{last-step} is at most $33\,516s^3-44\,250s^2+1848s+99$, and for $T\ge21s-1$ the left-hand side is at least $37\,044s^3-5292s^2+168s$. In the third range $D\le65s^2-203s$, the right-hand side is at most $17\,550s^3-54\,225s^2$, and the left-hand side is at least $19\,652s^3-3468s^2$. In the first range let $D_0=-T^2+48sT-462s^2$. Then $D=D_0-9T+62s-10\le D_0-91s$, because $T\ge17s-1$. Since $D_0\le114s^2$, we have $-9D_0+273s\,(56s+3+2T)-4T\ge23\,000s^2$, and hence
\begin{align*}
4(T^3-T)-3\,(56s+3+2T)\,D\ &\ge\ 4T^3-3\,(56s+2T)\,D_0-9D_0+273s\,(56s+3+2T)-4T\\
&\ge\ 10\,(T-18s)^2(T+24s)+108s^2T-144s^3+23\,000s^2\ >\ 0 .
\end{align*}
So \eqref{last-step} is false in every case, and the proof is complete.
\end{proof}

\subsection{Two-layer drawings and almost regular graphs}\label{sec:regular}
Lepsveridze and Solé-Pi~\cite{LS} proved that a two-layer drawing with classes of sizes $a$ and $b$ has at least $\frac{e^3}{6ab}-\frac14\sum_v\deg(v)^2+\frac e4$ crossings \cite[Theorem~6.3 in version~2]{LS}. By splitting the vertices of large degree, they get $\frac23\,e^3/n^2-O(e^{5/2}/n^{3/2})$ in terms of $n$ and $e\ge n$ alone \cite[Section~6.2 in version~2]{LS}, while the error term in Proposition~\ref{layer}(a) is $O(e^2/n)$. If the classes have very different sizes, however, their method gives a much better bound: in the same way one gets $(1-o(1))\,\frac{e^3}{6ab}$ for $a\le b$ and $e/b\to\infty$. They also point out that the constant for convex drawings, that is, for one page, was not known.

For the lower bounds in this and the next section we use~\eqref{xy}, so we need lower bounds for products $xy$. We look for bounds of the form $\varphi(x)+\varphi(y)$, because such sums can be computed vertex by vertex: for a fixed vertex $a$, the numbers $x(ab)$ with $ab\in G$ are $0,1,2,\dots$ in some order. The simplest bound of this form is $2xy\ge d^2-(\posn{d-x})^2-(\posn{d-y})^2$, and it gives Proposition~\ref{layer}(a). For large $x+y$ it is weak, and the function $T$ below is a lower bound for the loss. Since $2xy\ge T(x,y)$ for all $x$ and $y$, we can use $T$ also for pairs $ab$ that are not edges, and this gives Theorem~\ref{degree}(a).

We fix an integer $d\ge0$. For integers $x,y\ge0$ let
\[
T(x,y)=\bigl(\posn{x+y-d}\bigr)^2-\bigl(\posn{x-d}\bigr)^2-\bigl(\posn{y-d}\bigr)^2 .
\]
Since $t\mapsto(\posn{t-d})^2$ is convex and vanishes for $t\le d$, the function $T$ is non-negative and non-decreasing in both variables. We claim that
\begin{equation}\label{point}
2xy\ge T(x,y)\qquad\text{and}\qquad 2xy\ge d^2-\bigl(\posn{d-x}\bigr)^2-\bigl(\posn{d-y}\bigr)^2+T(x,y).
\end{equation}
The second inequality holds since $2xy=d^2-(d-x)^2-(d-y)^2+(x+y-d)^2$. The first one is clear if $T(x,y)=0$. If $x,y\le d\le x+y$, then $T(x,y)=(x+y-d)^2\le\min\{x,y\}^2\le xy$. If $x\ge d\ge y$, then $T(x,y)=2(x-d)y+y^2\le2xy$, and similarly for $y\ge d\ge x$. If $x,y\ge d$, then $T(x,y)=2xy-d^2$.

Let $p_v$ and $q_v$ be the numbers of neighbours of $v$ after and before $v$. For fixed $a$, the numbers $x(ab)$ with $ab\in G$ are $0,1,\dots,p_a-1$, and for fixed $b$, the numbers $y(ab)$ with $ab\in G$ are $0,1,\dots,q_b-1$.

\begin{proof}[Proof of Proposition~\ref{layer}\textup{(a)}]
We add the second inequality in~\eqref{point} with $T(x,y)\ge0$ over the edges of $G$ and use~\eqref{xy}. The squares belonging to a vertex $v$ add up to at most $\sum_{i=0}^{d}(d-i)^2=\frac16d(d+1)(2d+1)$, since $p_v=0$ or $q_v=0$. So $2\cre(G)\ge d^2e-\frac n6d(d+1)(2d+1)$.
\end{proof}

\begin{proof}[Proof of Proposition~\ref{layer}\textup{(b)}]
Let $A$ and $B$ be the classes with $a$ and $b$ vertices. If a vertex $u\in A$ has neighbours, then we call the edge from $u$ to its leftmost neighbour the \emph{first edge} at~$u$. For $v\in B$ let $r_v$ be the number of edges $uv$ that are not the first edge at~$u$. There are at most $a$ first edges, so $G$ has at most $a+\sum_{v\in B}r_v$ edges.

Let $u'v$ and $uv$ be two of the edges that are counted in~$r_v$, where $u'$ lies to the left of~$u$. The first edge at $u$ ends to the left of~$v$, so it is crossed by~$u'v$. For a fixed vertex $u$ we get different edges $u'v$ in this way, hence at most $q$ of them, and there are none if $u$ is the leftmost vertex of~$A$. Therefore
\[
\sum_{v\in B}\tfrac12\,r_v(r_v-1)\ \le\ (a-1)\,q .
\]
If $v$ is the leftmost vertex of~$B$, then $r_v=0$, because all edges at $v$ are first edges. For the other $b-1$ vertices of $B$ we use that $\frac12(r-t)(r-t-1)\ge0$ for all integers $r$ and~$t$, in other words, $\frac12r(r-1)\ge t\,r-\frac12t(t+1)$. So $t\sum_{v\in B}r_v\le(a-1)\,q+\frac12(b-1)\,t(t+1)$, and we divide this by~$t$.
\end{proof}

\begin{proof}[Proof of Theorem~\ref{degree}\textup{(a)}]
Let $d=2w$. Consider $a$ and $b=a+j$ with $j\ge1$. At most $j$ neighbours of $a$ lie in $\{a+1,\dots,b\}$, so $x(ab)\ge p_a-j$, and similarly $y(ab)\ge q_b-j$. Since $T$ is non-decreasing, this gives
\begin{equation}\label{near}
T\bigl(x(ab),y(ab)\bigr)\ \ge\ \bigl(\posn{p_a+q_b-2j-d}\bigr)^2-\bigl(\posn{p_a-j-d}\bigr)^2-\bigl(\posn{q_b-j-d}\bigr)^2 .
\end{equation}
For $p_a\ge j$ and $q_b\ge j$ this is clear, and otherwise the right-hand side is at most $0$.

Now we add the inequalities~\eqref{point}, the second one for the edges $ab\in G$ and the first one for all other pairs. We use~\eqref{near} for the pairs with $j\le w$ and $T\ge0$ for the others. For fixed $a$ we get
\[
\sum_{b:\,ab\in G}\bigl(\posn{d-x(ab)}\bigr)^2+\sum_{j=1}^w\bigl(\posn{p_a-j-d}\bigr)^2\ \le\ \sum_{i=0}^{p_a-1}\bigl(\posn{d-i}\bigr)^2+\sum_{i=0}^{p_a-1}\bigl(\posn{i-d}\bigr)^2=\sum_{i=0}^{p_a-1}(d-i)^2 .
\]
In the same way, the terms for a fixed $b$ add up to at most $\sum_{i=0}^{q_b-1}(d-i)^2$. For every vertex $v$ we have $p_v+q_v\le2d+1$, and $(d-i)^2=(d-(2d-i))^2$. So the two sums for $v$ are together at most $\sum_{i=0}^{2d}(d-i)^2=\frac13d(d+1)(2d+1)$. Hence
\begin{equation}\label{almost}
2\cre(G)\ \ge\ d^2e-\tfrac n3\,d(d+1)(2d+1)+\sum_{j=1}^w\sum_{a=1}^{n-j}\bigl(\posn{p_a+q_{a+j}-2j-d}\bigr)^2 .
\end{equation}
Let $\tau_j=2w+1-2j$. We estimate the squares by $(\posn t)^2\ge2\tau_jt-\tau_j^2$. Since $j\le w\le n$, the last $j$ vertices have together at most $\binom j2$ neighbours after them, and so $\sum_{a\le n-j}p_a\ge e-\binom j2$, and similarly $\sum_{b>j}q_b\ge e-\binom j2$. So the inner sum in~\eqref{almost} is at least
\[
2\tau_j\bigl(2e-j(j-1)\bigr)-(n-j)\,\tau_j\bigl(4j+2d+\tau_j\bigr)=4\tau_je-n\,\tau_j(6w+1+2j)+(6w+3)\,j\,\tau_j .
\]
With $\sum_{j=1}^w\tau_j=w^2$ and $\sum_{j=1}^wj\,\tau_j=\frac16w(w+1)(2w+1)$, summation over $j$ in~\eqref{almost} gives
\[
2\cre(G)\ \ge\ 8w^2e-w(12w^2+6w+1)\,n+\tfrac12\,w(w+1)(2w+1)^2.\qedhere
\]
\end{proof}

The maximum degree of a ladder is at most $4w+1$, and by~\eqref{count} it has at most $Mw(4w^2-2w-1)$ crossings. So its number of crossings exceeds the bound in Theorem~\ref{degree}(a) by at most $8w^3(w+1)-\frac14w(w+1)(2w+1)^2$. This number does not depend on $M$.

\subsection{All graphs}\label{sec:all}
In the last proof, the products $x(ab)\,y(ab)$ were bounded by sums of functions of one variable, and we chose these functions by hand. For graphs with very different degrees we now find such functions in a systematic way. For integers $x,y\ge0$ the product $xy$ is the number of pairs $(i,k)$ of integers with $0\le i<x$ and $0\le k<y$. (In this section, $k$ is an index and not the number of pages.) We count only some of these pairs, and for each of them we use the inequality
\begin{equation}\label{onepair}
[i<x]\,[k<y]\ \ge\ [i<x]+[k<y]-1 .
\end{equation}
For a finite set $S$ of pairs of non-negative integers and an integer $x$ let $S(x)$ be the number of pairs $(i,k)\in S$ with $i<x$. If $S$ is symmetric, that is, if $(i,k)\in S$ implies $(k,i)\in S$, then~\eqref{onepair} gives
\begin{equation}\label{set}
\#\{(i,k)\in S:\ i<x,\ k<y\}\ \ge\ S(x)+S(y)-|S| .
\end{equation}

We use one set $R$ for the edges and one set $E_j$ for all pairs of vertices at distance $j$: for an edge $ab$ with $b=a+j$ we count the pairs in $R\cup E_j$, and for two vertices that are not adjacent only the pairs in $E_j$. All these sets consist of blocks of $t\times t$ pairs. In this section the letters $B$, $D$, $L$, $M$, $N$, $s$ and $\mu$ have a local meaning. Let $M\ge1$ be an integer, let $B$ be a finite symmetric set of pairs of non-negative integers, and for $J\ge1$ let
\[
B_J=\{(I,K):\ I,K\ge0,\ (I,K)\notin B,\ (I+J)(K+J)\le M\} .
\]
These sets are finite and symmetric. For an integer $t\ge1$ let $R$ be the set of all pairs $(i,k)$ with $(\lfloor i/t\rfloor,\lfloor k/t\rfloor)\in B$, and for $j\ge1$ let $E_j$ be the set of all pairs $(i,k)$ with $(\lfloor i/t\rfloor,\lfloor k/t\rfloor)\in B_{\lceil j/t\rceil}$. For $c\ge0$ let $a_c$ be the number of pairs $(I,K)\in B$ with $I<c$, plus the number of triples $(I,K,J)$ with $J\ge1$, $(I,K)\in B_J$ and $I+J=c$.

\begin{lemma}\label{tab}
Let $L=|B|$ and $D=\sum_{J\ge1}|B_J|$, and let $s$ be an integer with $\sum_{i<c}(L-a_i)\le s$ for all $c\ge0$. Then every graph $G$ with $n$ vertices and $e$ edges that is drawn on one page satisfies
\[
\cre(G)\ \ge\ L\,t^2(e-n)-\mu\,t^3n\qquad\text{with }\mu=D+2s-L,\text{ for every integer }t\ge1 .
\]
\end{lemma}
\begin{proof}
Consider two vertices $a$ and $b=a+j$ with $j\ge1$, and let $x=x(ab)$ and $y=y(ab)$. As before, $x\ge p_a-j$ and $y\ge q_b-j$. Since $R$ and $E_j$ are disjoint and $E_j(x)$ is non-decreasing in $x$, \eqref{set} gives
\[
xy\ \ge\ [ab\in G]\,\bigl(R(x)+R(y)-|R|\bigr)+E_j(p_a-j)+E_j(q_b-j)-|E_j| .
\]
We add these inequalities over all pairs $a<b$ and use~\eqref{xy}. For fixed $a$, the numbers $x(ab)$ with $ab\in G$ are $0,1,\dots,p_a-1$. If $a+j>n$, then $p_a<j$ and $E_j(p_a-j)=0$. So for every $a$ we can add $E_j(p_a-j)$ over all $j\ge1$, and similarly for every $b$. Moreover, there are at most $n$ pairs at distance $j$. With
\[
\Psi(p)=\sum_{x=0}^{p-1}R(x)-\tfrac12|R|\,p+\sum_{j\ge1}\bigl(E_j(p-j)-\tfrac12|E_j|\bigr)
\]
we obtain $\cre(G)\ge\sum_v(\Psi(p_v)+\Psi(q_v))$. Since $\sum_vp_v=\sum_vq_v=e$, it is enough to show that
\begin{equation}\label{psi}
\Psi(p)\ \ge\ \tfrac L2\,t^2(p-1)-\tfrac\mu2\,t^3\qquad\text{for all integers }p\ge0 .
\end{equation}

Let $p=ct+r$ with $0\le r<t$. By the definition of $\Psi$, the difference $\Psi(p+1)-\Psi(p)+\frac12|R|$ is the number of pairs $(i,k)\in R$ with $i<p$, plus the number of triples $(i,k,j)$ with $j\ge1$, $(i,k)\in E_j$ and $i+j=p$. We sort them by the values $I=\lfloor i/t\rfloor$, $K=\lfloor k/t\rfloor$ and $J=\lceil j/t\rceil$. For given $I$ and $K$ there are $t^2$ pairs $(i,k)$ with $i<p$ if $I<c$, there are $rt$ of them if $I=c$, and none if $I>c$. For given $I$, $K$ and $J$ there are $(t-r)t$ triples with $i+j=p$ if $I+J=c$, there are $rt$ of them if $I+J=c+1$, and none otherwise. Therefore
\begin{equation}\label{step}
\Psi(p+1)-\Psi(p)\ =\ t\bigl((t-r)\,a_c+r\,a_{c+1}\bigr)-\tfrac12|R| .
\end{equation}
Moreover, $|R|=Lt^2$, and the sets $E_j$ have together $Dt^3$ elements.

Let $s_c=s+\sum_{i<c}(a_i-L)$. By assumption, $s_c\ge0$ for all $c$. Now
\[
\Psi(p)\ =\ \tfrac L2\,t^2(p-1)-\tfrac\mu2\,t^3+\tfrac t2\Bigl((t-r)(t-r+1)\,s_c+\bigl(t(t-1)+2r(t-r+1)\bigr)s_{c+1}+r(r-1)\,s_{c+2}\Bigr)
\]
for $p=ct+r$ with $0\le r\le t$. For $p=0$ both sides are $-\frac D2t^3$, because $a_0=0$. For $r=t$ the right-hand side is the same as for $c+1$ and $r=0$, and the step from $r$ to $r+1$ follows from~\eqref{step} and $a_c-L=s_{c+1}-s_c$. The bracket is not negative, and this proves~\eqref{psi}.
\end{proof}

We use the following sets $B$, which are discrete versions of the best choice in the limit (see the end of this section). For given numbers $M$ and $N$, let $B$ contain the pairs $(I,0)$ and $(0,I)$ with $0\le I<N$ and all pairs $(I,K)$ with $1\le I,K<N$ and
\begin{equation}\label{stairs}
(2I+1)(2K+1)\bigl(4M+(I-K)^2\bigr)\ \le\ 4M^2 .
\end{equation}
Table~\ref{tabstairs} contains five choices of $M$ and $N$ with the numbers of Lemma~\ref{tab}. For example, for $M=20$ and $N=9$ the set $B$ consists of $9,3,2,1,1,1,1,1,1$ pairs with $I=0,1,\dots,8$, the numbers $a_0,a_1,\dots$ are $0,20,19,20,21,21,20,19,20,21,22,\dots$, and we get $L=20$, $D=53$ and $s=21$. For the other rows we use a computer. In all five cases, for every $I\ge0$ the pairs $(I,K)\in B$ are those with $0\le K<r_I$ for some number~$r_I$. Then
\[
a_c\ =\ \sum_{I<c}r_I+\sum_{J=1}^{c}\max\bigl\{0,\ \lfloor M/c\rfloor-J+1-r_{c-J}\bigr\} ,
\]
and $a_c=L$ for $c>M$. A short program (\file{checks/staircases.py}) computes the table in a second. In the formal proof, the kernel of Lean computes it.

\begin{table}[t]
\centering\small\renewcommand{\arraystretch}{1.2}
\begin{tabular}{@{}rrrrrrcl@{}}
$M$&$N$&$L$&$D$&$s$&$\mu$&$4L^3/(27\mu^2)$&used for\\\hline
$20$&$9$&$20$&$53$&$21$&$75$&$0.2106\dots$&$8\le e/n\le40$\\
$148$&$37$&$148$&$1259$&$160$&$1431$&$0.2345\dots$&$40\le e/n\le200$\\
$767$&$118$&$766$&$15\,817$&$826$&$16\,703$&$0.2386\dots$&$200\le e/n\le750$\\
$2939$&$296$&$2935$&$121\,696$&$3122$&$125\,005$&$0.2396\dots$&$750\le e/n\le3200$\\
$15\,000$&$895$&$15\,003$&$1\,426\,241$&$16\,234$&$1\,443\,706$&$0.2400\dots$&$e/n\ge3200$
\end{tabular}
\caption{Five sets $B$ and the numbers in Lemma~\ref{tab}. In every row, $s$ is the smallest possible number.}\label{tabstairs}
\end{table}

\begin{proof}[Proof of Theorem~\ref{allgraphs}]
For $e\le8n$ the right-hand side of the theorem is not positive. Now let $e\ge8n$ and $z=\frac en-1$, and consider the row of Table~\ref{tabstairs} for $e/n$. Let $\sigma=\frac{2L}{3\mu}\,z$. Then $\sigma>1$, and there is an integer $t\ge1$ with $|\sigma-t|\le\frac12$. With $\delta=\sigma-t$ we have $t^2(3\sigma-2t)=\sigma^3-3\sigma\delta^2+2\delta^3\ge\sigma^3-\frac34\sigma-\frac14$. So Lemma~\ref{tab} gives
\[
\frac{\cre(G)}n\ \ge\ L\,t^2z-\mu\,t^3\ =\ \tfrac\mu2\,t^2(3\sigma-2t)\ \ge\ \tfrac\mu2\bigl(\sigma^3-\tfrac34\sigma-\tfrac14\bigr)\ =\ \frac{4L^3}{27\mu^2}\,z^3-\frac L4\,z-\frac\mu8 .
\]
The right-hand side of the theorem, divided by $n$, is $0.24\,(z+1)^3-2(z+1)^2$. The difference is
\[
f(z)\ =\ \Bigl(\frac{4L^3}{27\mu^2}-0.24\Bigr)z^3+1.28\,z^2-\Bigl(\frac L4-3.28\Bigr)z-\Bigl(\frac\mu8-1.76\Bigr) .
\]
In the last row of the table, the first coefficient is positive. Then $f$ has exactly one positive zero by Descartes' rule of signs, and $f(3199)=2\,048\,340.4\ldots>0$, so $f(z)>0$ for all $z\ge3199$. In the other rows, the first coefficient is negative. Then $f$ has at most two positive zeros, $f(0)<0$, and $f(z)<0$ for large~$z$. A calculation gives $f(7)=33.0\dots$ and $f(39)=134.1\dots$ in the first row, $f(39)=130.3\dots$ and $f(199)=710.7\dots$ in the second, $f(199)=647.7\dots$ and $f(749)=15\,182.4\dots$ in the third, and $f(749)=28\,754.5\dots$ and $f(3199)=884\,608.0\dots$ in the fourth. So $f$ is positive in the whole range of each of these rows.
\end{proof}

\paragraph{The limit of the method.} We state the following without proof. We take the smallest possible number $s$ and suitable numbers~$N$, for example $N=\lfloor M^{2/3}\rfloor$. If we measure $I$, $K$ and $J$ in units of $\sqrt M$, then for $M\to\infty$ the sets $B$ converge to the region of all $x,y\ge0$ with $xy\,(4+(x-y)^2)\le1$. Its area is $1$, the numbers $a_c/M$ with $c\ge1$ converge to~$1$, and $\mu/M^{3/2}$ converges to~$\pi/4$. So the constant converges to $64/(27\pi^2)=0.24016\dots$. In the proof of Lemma~\ref{tab} we could replace $R(x)-\frac12|R|$ and $E_j(p-j)-\frac12|E_j|$ by any functions $H(x)$ and $V_j(p)$, with $V_j=0$ for all but finitely many~$j$, such that $V_j(p)+V_j(q)$ and $H(x)+H(y)+V_j(p)+V_j(q)$ are at most $xy$ for all $p,q\ge0$, $j\ge1$, $x\ge\posn{p-j}$ and $y\ge\posn{q-j}$. But in the limit, where $x$, $p$ and $j$ are real numbers, no such functions give a larger constant. This follows from a solution of the dual linear program with the same value, in which the numbers $p_v$ have, up to scaling, the density $12p^3/(1+p^2)^4$.

\subsection{Interval graphs and chordal graphs}\label{sec:interval}
In this section we number the vertices of $G$ by $1,\dots,n$. These numbers have nothing to do with the order of the vertices on the spine. Let $Q_i$ be the set of all neighbours $h<i$ of~$i$, and let $d_i=|Q_i|$. So we have $\sum_id_i=e$. We use numberings with the property that for every~$i$ any two vertices of $Q_i$ are adjacent.

\paragraph{Crossings with the largest end $i$.} Let $G$ be drawn on one page, with such a numbering, and let $Q\subseteq Q_i$. For $j\ge1$ let $N_j$ be the number of all vertices $v<i$ that do not belong to~$Q$ and have at least $j$ neighbours in~$Q$. We claim that there are at least
\begin{equation}\label{largest}
\binom{|Q|}3+\sum_{j=1}^{|Q|}\Bigl\lfloor\frac{j-1}2\Bigr\rfloor N_j
\end{equation}
crossings of two edges for which $i$ is the largest of the four ends. Any three vertices of $Q$ form a complete graph together with~$i$, and this graph has exactly one crossing. So we get $\binom{|Q|}3$ crossings. Now let $v<i$ be a vertex outside~$Q$, and let $\mu$ be the number of its neighbours in~$Q$. We place the vertices on a circle. If two of these neighbours $y$, $y'$ lie on the same side of the segment~$iv$, then $iy$ crosses $vy'$ or $iy'$ crosses~$vy$. (All four segments are edges of~$G$, whether $v$ and $i$ are adjacent or not.) If there are $\mu'$ of them on one side and $\mu''$ on the other side, then this gives $\binom{\mu'}2+\binom{\mu''}2\ge\lfloor\frac14(\mu-1)^2\rfloor=\sum_{j=1}^\mu\lfloor\frac{j-1}2\rfloor$ crossings. They are all different, because $v$ is the only one of the four ends that does not belong to $Q\cup\{i\}$. Summation over all these vertices $v$ gives~\eqref{largest}.

\begin{proof}[Proof of Theorem~\ref{degree}\textup{(b)}]
Let $G$ be an interval graph. We number its vertices such that the left ends of their intervals are in this order. Let $h<i<j$. If $h$ and $j$ are adjacent, then the interval of $h$ contains the left end of the interval of~$j$, and hence also the left end of the interval of~$i$. So
\begin{equation}\label{order}
h<i<j\ \text{ and }\ hj\in G\quad\Longrightarrow\quad hi\in G .
\end{equation}
Hence any two vertices of $Q_i$ are adjacent, and $Q_{i+1}\subseteq Q_i\cup\{i\}$. So $d_{i+1}\le d_i+1$. Step~1 gives a lower bound for the number of crossings that depends only on the numbers~$d_i$. In Step~2 we show that a similar integral is smallest for constant functions if the mean value is given, and in Step~3 we combine the two parts.

\paragraph{Step 1: a bound that depends only on the numbers $d_i$.} We claim that for every vertex $i$ there are at least
\begin{equation}\label{last}
\frac12\sum_{s=1}^{d_i}d_{i-s}\,\posn{d_i-1-s}
\end{equation}
crossings with the largest end~$i$. Let $d=d_i$, let $1\le s\le d$ and $t=i-s$, and let $W$ be the set of all $v<i$ with $v\ge t$ or $vt\in G$. It has $d_t+s$ elements, and by~\eqref{order} it contains~$Q_i$. So $W\setminus Q_i$ has $d_t-(d-s)$ elements. Let $v$ be one of them. Every $h\in Q_i$ with $h\le t$ is adjacent to~$v$, by~\eqref{order}: for $h<v$ because of $hi\in G$, and for $v<h$ because of $vt\in G$. At most $s-1$ vertices of $Q_i$ are larger than~$t$, and so $v$ has at least $d-(s-1)$ neighbours in~$Q_i$. This shows that $N_{d+1-s}\ge d_{i-s}-(d-s)$ in~\eqref{largest} for $Q=Q_i$. So the number of crossings with the largest end $i$ is at least
\[
\binom d3+\sum_{s=1}^d\Bigl\lfloor\frac{d-s}2\Bigr\rfloor\bigl(d_{i-s}-(d-s)\bigr) .
\]
Since $2\lfloor\frac z2\rfloor\ge\posn{z-1}$ and $\sum_{z=0}^{d-1}z\,\posn{z-1}=2\binom d3$, this is at least the number~\eqref{last}.

\paragraph{Step 2: an inequality for functions.} In this step, $n>0$ is any real number, and $s$ and $w$ are real numbers, too. Let $p$ be a bounded and piecewise continuous function on the real line with $p\ge0$ and with period~$n$, and let $p(t+u)\le p(t)+u$ for all $t$ and all $u\ge0$. We claim that
\begin{equation}\label{functions}
I(p)=\int_0^n\!\int_0^\infty p(t-s)\,\posn{p(t)-s}\,ds\,dt\ \ge\ \frac1{2n^2}\Bigl(\int_0^np(t)\,dt\Bigr)^3 .
\end{equation}
For constant functions the two sides are equal. It is enough to show that
\begin{equation}\label{tangent}
J(p)=I(p)-\frac32\int_0^np(t)\,dt+n\ \ge\ 0
\end{equation}
for all $n$ and~$p$. Then for every $w>0$ we can apply~\eqref{tangent} to the function $\frac1w\,p(wt)$ with the period~$\frac nw$, and we get $I(p)\ge\frac32w^2\int_0^np(t)\,dt-w^3n$. If $p$ is not~$0$, then $w=\frac1n\int_0^np(t)\,dt$ gives~\eqref{functions}.

We first replace the values of $p$ that are very large or very small. Let $b=\sqrt3$, $p'=\min\{p,b\}$ and $\delta=p-p'$. If $\delta(t)>0$ and $0\le s\le b$, then $\posn{p(t)-s}-\posn{p'(t)-s}=\delta(t)$ and $p'(t-s)\ge b-s$. Hence
\[
I(p)-I(p')\ \ge\ \int_0^n\delta(t)\int_0^b(b-s)\,ds\,dt\ =\ \frac32\int_0^n\delta(t)\,dt ,
\]
that is, $J(p')\le J(p)$. So we may assume that $p\le b$. Now let $a=2\sqrt3-3$, $p'=\max\{p,a\}$ and $\delta=p'-p$. We have $p'(t-s)\le b$, and $\posn{p'(t)-s}-\posn{p(t)-s}$ is at most $\delta(t)$ and vanishes for $s\ge a$. Moreover, if $\delta(r)>0$, then $p(r+s)-s\le\min\{p(r),b-s\}\le\min\{a,b-s\}$. Hence
\[
I(p')-I(p)\ \le\ \int_0^n\delta(t)\Bigl(ab+\int_0^b\min\{a,b-s\}\,ds\Bigr)dt\ =\ \frac{a(4b-a)}2\int_0^n\delta(t)\,dt\ =\ \frac32\int_0^n\delta(t)\,dt ,
\]
and again $J(p')\le J(p)$. So we may assume that $p\ge a$.

Let $p=1+\eta$ and $C(s)=\int_0^n\eta(t)\,\eta(t-s)\,dt$. In the integral over $s$ in~\eqref{functions}, we replace $\posn{p(t)-s}$ by $p(t)-s$ for $s\le1$ and by $0$ for $s>1$. This makes the integral smaller by the integral of $p(t-s)\,|p(t)-s|$ over all $s$ between $1$ and $p(t)$, which is at least $\frac a2\,\eta(t)^2$. So
\begin{align*}
I(p)\ &\ge\ \int_0^n\!\int_0^1\bigl(1+\eta(t-s)\bigr)\bigl(1-s+\eta(t)\bigr)\,ds\,dt+\frac a2\,C(0)\\
&=\ \frac n2+\frac32\int_0^n\eta(t)\,dt+\int_0^1C(s)\,ds+\frac a2\,C(0) ,
\end{align*}
and therefore $J(p)\ge\int_0^1C(s)\,ds+\frac a2\,C(0)$. Let $c_j$ be the Fourier coefficients of~$\eta$. By Parseval's identity, $C(s)=n\sum_j|c_j|^2\cos\frac{2\pi js}n$. The integral of $\cos ys$ over $0\le s\le1$ is $\frac{\sin y}y$, and $1$ for $y=0$. The minimum of $\frac{\sin y}y$ is $-0.2172\dots$, and $\frac a2=0.2320\dots$. So $J(p)\ge0$.

\paragraph{Step 3: conclusion.} For $e\le\frac52n$ the right-hand side in Theorem~\ref{degree}(b) is not positive. Let $e>\frac52n$. For $1\le i\le n$ and $i-1<t\le i$ let
\[
p(t)=\posn{t-(i-d_i+2)} .
\]
The numbers $i-d_i+2$ are non-decreasing, because $d_{i+1}\le d_i+1$, and $p(t)=0$ for $0<t\le1$. So we can continue $p$ with period~$n$, and the condition in Step~2 is satisfied. Let $i-1<t\le i$ and $j-1<t-s\le j$ with $s>0$. (We only have to look at $j\ge1$: if $t-s\le0$, then $\posn{p(t)-s}=0$, because $p(t)\le t$.) Then $p(t-s)\le\posn{d_j-2}$ and $\posn{p(t)-s}\le\posn{d_i-2-(i-j)}$. For $j=i$ these pairs $(t,s)$ form a triangle with area~$\frac12$, and for given $j<i$ a parallelogram with area~$1$. So
\[
I(p)\ \le\ \sum_{i=1}^n\Bigl(\tfrac12\bigl(\posn{d_i-2}\bigr)^2+\sum_{r=1}^{d_i}\posn{d_{i-r}-2}\,\posn{d_i-2-r}\Bigr) .
\]
For $1\le r\le d_i-2$ we have $d_{i-r}\ge d_i-r$ and hence $d_{i-r}(d_i-1-r)\ge\posn{d_{i-r}-2}(d_i-2-r)+d_i-r$, and the sum of the numbers $d_i-r$ is at least $\frac12\bigl(\posn{d_i-2}\bigr)^2$. So the $i$th summand is at most twice the number~\eqref{last}, and Step~1 gives $I(p)\le2\cre(G)$. The integral of $p$ over one period is at least $\sum_i(d_i-\frac52)=e-\frac52n$. By~\eqref{functions},
\[
\cre(G)\ \ge\ \frac{\bigl(e-\frac52n\bigr)^3}{4n^2}\ \ge\ \frac14\cdot\frac{e^3}{n^2}-\frac{15}8\cdot\frac{e^2}n ,
\]
and this is a bit more than we claimed. The constant $3$ in the theorem comes from the formal proof, which uses finite sums instead of integrals (see Section~\ref{sec:formal}).
\end{proof}

\begin{proof}[Proof of Theorem~\ref{degree}\textup{(d)}]
In this proof we number the vertices in the order on the spine, and we define $Q_i$ and $d_i$ as above. Here two vertices of $Q_i$ need not be adjacent. Let $g(x,y)=xy-\min\{x,y\}$. Let $i<j$, and consider the crossings and nested pairs in which $i$ and $j$ are the two largest ends. They consist of an edge from $i$ to a vertex of~$Q_i$ and an edge from $j$ to a different vertex of $Q_j$ that is smaller than~$i$. If $m$ is the number of vertices of $Q_j$ that are smaller than~$i$, then there are $d_im-|Q_i\cap Q_j|\ge g(d_i,m)$ such pairs. At most $j-i$ vertices of $Q_j$ are not smaller than~$i$, so $m\ge\posn{d_j-(j-i)}$. Since $g(x,y)$ does not decrease if $y$ becomes larger, the number of all crossings and nested pairs is at least
\[
S(d_1,\dots,d_n)=\sum_{i<j}g\bigl(d_i,\posn{d_j-(j-i)}\bigr) .
\]
Suppose that $d_{i+1}>d_i+1$ for some~$i$. We replace $d_i$ and $d_{i+1}$ by $d_{i+1}-1$ and $d_i+1$. The sum of all $d_i$ does not change, and we still have $d_i\le i-1$ for all~$i$. We claim that $S$ does not increase. The two sums over all $g$-terms with a vertex smaller than~$i$ and with $i$ or $i+1$ are exchanged, and the term for the pair $i,i+1$ does not change, because $g$ is symmetric. For $j>i+1$ let $y=\posn{d_j-(j-i)}$. If $d_j\ge j-i$, then the two terms for the pairs $i,j$ and $i+1,j$ change from $g(d_i,y)+g(d_{i+1},y+1)$ to $g(d_{i+1}-1,y)+g(d_i+1,y+1)$. Since $g(x+1,y+1)=g(x,y)+x+y$, they become smaller by $d_{i+1}-1-d_i>0$. Otherwise all four terms are~$0$. This proves the claim. In each such step, the sum of the numbers $i\,d_i$ becomes smaller. So after finitely many steps we have $d_{i+1}\le d_i+1$ for all~$i$. As $g(x,y)\ge x\,\posn{y-1}$, the number $S$ is at least twice the sum of the numbers~\eqref{last}. Now Step~3 in the proof of~(b) shows that $I(p)\le S$ and that the number of all crossings and nested pairs is at least
\[
\frac{\bigl(e-\frac52n\bigr)^3}{2n^2}\ \ge\ \frac12\cdot\frac{e^3}{n^2}-\frac{15}4\cdot\frac{e^2}n
\]
if $e>\frac52n$. As in~(b), the constant~$6$ in the theorem comes from the formal proof. For $e\le\frac52n$ the bound in~(d) is not positive.
\end{proof}

\begin{proof}[Proof of Theorem~\ref{degree}\textup{(c)}]
The graph $P$ is chordal, because on every cycle the two neighbours of the largest vertex are adjacent. It is $d$-connected, because if we delete fewer than $d$ vertices, then any two consecutive ones of the other vertices differ by at most~$d$.

Now let $G$ be any $d$-connected chordal graph with $n$ vertices. First we show that there is a numbering in which any two vertices of $Q_i$ are adjacent and $d_i\ge\min\{i-1,d\}$ for all~$i$. By a theorem of Dirac~\cite{Dir}, every chordal graph has a vertex whose neighbours are pairwise adjacent. Let $v$ be such a vertex of~$G$. It has at least $d$ neighbours, because otherwise we could disconnect $G$ by deleting them. We give the number $n$ to~$v$. If $n>d+1$, then $G-v$ is again chordal and $d$-connected: if we delete fewer than $d$ vertices, then $G$ stays connected, and so does $G-v$, because the neighbours of $v$ are pairwise adjacent. So we can continue with $G-v$ until $d+1$ vertices are left. They are pairwise adjacent, and we number them in any order.

For every $i$ let $Q$ consist of $\min\{i-1,d\}$ vertices of~$Q_i$. We claim that $N_j\ge\min\{d+1-j,\,i-1-d\}$ in~\eqref{largest} for $i>d$ and $1\le j\le d$. This follows from the following statement with $m=i-1$ and $s=\min\{d+1-j,\,i-1-d\}$: \emph{If $Q\subseteq\{1,\dots,m\}$ consists of $d$ pairwise adjacent vertices and $0\le s\le m-d$, then at least $s$ of the other vertices in $\{1,\dots,m\}$ have at least $d+1-s$ neighbours in~$Q$.}

We prove it by induction on~$m$. For $s=0$ there is nothing to show, so let $s\ge1$. First let $m\in Q$. Since $d_m\ge d$, the set $Q_m$ contains the other $d-1$ vertices of~$Q$ and at least one more vertex~$y$, and $y$ is adjacent to all vertices of~$Q$. By the statement for $m-1$, $(Q\setminus\{m\})\cup\{y\}$ and $s-1$, at least $s-1$ further vertices have at least $d+2-s$ neighbours in this set, and hence at least $d+1-s$ neighbours in~$Q$. Now let $m\notin Q$. If $s\le m-1-d$, then we use the statement for~$m-1$. If $s=m-d$, then all other vertices must have at least $d+1-s$ neighbours in~$Q$. For those before~$m$ this follows from the statement for $m-1$ and~$s-1$. The vertex~$m$ has at least $d$ neighbours before it, and at most $m-1-d=s-1$ of them do not belong to~$Q$.

So by~\eqref{largest}, for every~$i$ there are at least
\begin{equation}\label{power}
\binom{\min\{i-1,d\}}3+\sum_{j=1}^d\Bigl\lfloor\frac{j-1}2\Bigr\rfloor\min\bigl\{d+1-j,\,\posn{i-1-d}\bigr\}
\end{equation}
crossings with the largest end~$i$. For the graph~$P$ these numbers are exact if we put its vertices in the order $1,3,5,\dots,6,4,2$ on the spine. To see this, let $iy$ and $uz$ be two edges that cross, with $y<i$ and $u<z<i$. Then $y<z$, because the vertices smaller than~$y$ are consecutive on the circle, and so they lie on the same side of~$iy$. So the four ends are pairwise adjacent, or $u$ is not adjacent to~$i$, and $y$ and $z$ are common neighbours of $u$ and~$i$. These common neighbours are the numbers from $i-d$ to~$u+d$, and the odd and the even ones lie on different sides of~$iu$. So~\eqref{largest} is the exact number of crossings for $Q=Q_i$, and $N_j=\min\{d+1-j,\,\posn{i-1-d}\}$. Hence $\nu_1(P)$ is the sum of the numbers~\eqref{power}, and $\nu_1(G)\ge\nu_1(P)$.

For $i\ge2d$ the number~\eqref{power} is
\[
\binom d3+\sum_{j=1}^d\Bigl\lfloor\frac{j-1}2\Bigr\rfloor(d+1-j)=\binom d3+\frac12\binom{d+1}3-\frac12\Bigl\lfloor\frac{d^2}4\Bigr\rfloor ,
\]
and for $i<2d$ it is not larger. This is $\frac18d(d-2)(2d-1)$ for even~$d$ and larger by $\frac18$ for odd~$d$, so it is equal to~$\gamma$. Hence $\gamma\,(n-2d)\le\nu_1(P)\le\gamma\,n$.
\end{proof}

\subsection{The crossing lemma for two pages}\label{sec:steep}
In this section we prove Theorem~\ref{lemma}(b). As for~(a), we use an inequality for a single page and add it over the pages. The weight of an edge $ab$ in this inequality depends only on the distance $b-a$, and in general the weights of short edges increase faster than in Theorem~\ref{one}.

\paragraph{The weights.} Let $T(v)=\frac12v(v+1)$ for integers $v\ge0$ and $T(v)=0$ for $v<0$. Let $h\ge s\ge1$ be integers. We need numbers $r_1\ge r_2\ge\cdots$ that decrease in steps of~$3$ down to $r_s=h$, then in steps of~$1$ down to $r_{h+s}=0$, and are~$0$ from there on:
\[
r_j=h+3(s-j)\ \text{ for }1\le j\le s\qquad\text{and}\qquad r_j=\posn{h+s-j}\ \text{ for }j\ge s .
\]
An edge $ab$ with $b-a=j$ gets the weight
\[
w_j=(h+3s)(j-1)-T(j-1)\ \text{ for }j\le s\qquad\text{and}\qquad w_j=L-T(r_j)\ \text{ for }j\ge s ,
\]
where $L=w_s+T(h)$. Finally, let $g(x)=(s-x)(s-x-1)$ for integers $0\le x\le s$ and $g(x)=0$ for $x>s$. We claim that every graph $G$ with the vertices $1,\dots,n$ that is drawn on one page satisfies
\begin{equation}\label{steep}
\cre(G)\ \ge\sum_{ab\in G,\ a<b}\!w_{b-a}\ -\ n\Bigl(\,\sum_{j\ge1}T(r_j)+2\sum_{x\ge0}g(x)\Bigr).
\end{equation}
For an edge $f=ab$ with $\ell(f)\le o(f)$ and $j=b-a$ we have $w_j=w_m(f)+2s\min\{j-1,s-1\}$, where $w_m(f)$ is the weight in Theorem~\ref{one} with $m=h+s$. So for $s=1$ these edges have the same weights as in Theorem~\ref{one} with $m=h+1$, and for $s\ge2$ the weights of the edges with $b-a\le s$ increase faster.

\paragraph{The costs.} By~\eqref{xy}, the number of crossings is the sum of the products $x(ab)\,y(ab)$ over all pairs $a<b$, but many of these products can be~$0$. So we add costs to them. The sum of all costs is easy to compute, and for every single pair the product and the costs together are large enough.

Let $a<b$ be two vertices and $j=b-a$. For an integer $x\ge0$ let
\[
q_{ab}(x)=T(r_j-x)\ \text{ if }ab\notin G\qquad\text{and}\qquad q_{ab}(x)=T(r_j-x)+\sum_{i=1}^{j-1}\posn{r_i-x}+g(x)\ \text{ if }ab\in G .
\]
The pair $a,b$ gets the cost $q_{ab}(x(ab))$ from $a$ and the cost $q_{ab}(y(ab))$ from~$b$. We need two facts about these costs. The first one is that the sum of all costs from one vertex does not depend on the positions of its neighbours: if $a$ has $p$ neighbours after it, then
\begin{equation}\label{total}
\sum_{b=a+1}^nq_{ab}(x(ab))\ =\ \sum_{j=1}^{n-a}T(r_j)+\sum_{x=0}^{p-1}g(x) .
\end{equation}
To see this, let $x_j$ be the number of neighbours of $a$ after $a+j$, and let $\Phi_j=\sum_{i=1}^jT(r_i-x_j)-\sum_{x=0}^{x_j-1}g(x)$. If $a+j$ is not a neighbour of~$a$, then $x_{j-1}=x_j$ and $\Phi_j-\Phi_{j-1}=T(r_j-x_j)$. Otherwise $x_{j-1}=x_j+1$, and since $T(v)-T(v-1)=\posn v$, we have $\Phi_j-\Phi_{j-1}=T(r_j-x_j)+\sum_{i<j}\posn{r_i-x_j}+g(x_j)$. In both cases this is the cost from $a$ for the pair $a,a+j$. So the sum in~\eqref{total} is $\Phi_{n-a}-\Phi_0$, and this is the right-hand side, because $x_{n-a}=0$ and $x_0=p$. By symmetry, the same holds for the costs from a vertex $b$ for all pairs $a,b$ with $a<b$.

The second fact is that for all $a<b$ with $b-a=j$ and all integers $x,y\ge0$
\begin{equation}\label{costs}
xy+q_{ab}(x)+q_{ab}(y)\ \ge\ \begin{cases}T(r_j)&\text{if }ab\notin G,\\T(r_j)+w_j&\text{if }ab\in G.\end{cases}
\end{equation}
We add these inequalities for $x=x(ab)$ and $y=y(ab)$ over all pairs $a<b$ and use~\eqref{xy} and~\eqref{total}. The sum of the numbers $T(r_{b-a})$ over all pairs appears once on the right-hand side and twice on the left-hand side, and it is at most $n\sum_jT(r_j)$. Since $g\ge0$, this proves~\eqref{steep}.

\paragraph{Proof of \eqref{costs}.} Let $c=r_j$. There are $T(c)$ pairs $(i,l)$ of integers $i,l\ge0$ with $i+l<c$. Among them there are $T(c-x)$ pairs with $i\ge x$ and $T(c-y)$ pairs with $l\ge y$, and at most $xy$ of them have $i<x$ and $l<y$. So the first inequality holds. Now let $ab\in G$. If $j>s$, then $T(r_j-x)+\sum_{i=s}^{j-1}\posn{r_i-x}=T(r_s-x)$, since $T(v)-T(v-1)=\posn v$ and, for $i\ge s$, either $r_{i+1}=r_i-1$ or $r_{i+1}=r_i=0$. So the costs are the same as for $j=s$, and $T(r_j)+w_j=L$, too. Hence we may assume that $j\le s$. Let $d=j-1$ and $\sigma=r_1+\dots+r_d$. Then $c\ge h\ge s>d$. Since $r_i=c+3(j-i)$ for $i\le j$, we have $\sigma=dc+3T(d)$ and
\[
T(c)+w_j\ =\ T(c)+dc+5T(d)\ =\ 2\sigma+2T(c)-T(c+d) .
\]

First let $x,y\ge d$. Since $\posn{r_i-x}\ge r_i-x$, we have $q_{ab}(x)\ge T(c-x)+\sigma-dx$, and similarly for~$y$. So it is enough to show that $xy-d(x+y)+T(c-x)+T(c-y)$ is at least $2T(c)-T(c+d)$. If $x>c$, then this expression does not increase if we replace $x$ by~$c$, because $y\ge d$. So we may assume that $x,y\le c$. Then it is equal to $2T(c)-T(c+d)+\frac12z(z-1)$ with $z=x+y-c-d$, and $z(z-1)\ge0$ for every integer~$z$.

Now let $x<d$; the case $y<d$ is similar. We have $\posn{r_i-y}\ge r_i-y$ for $i\le x$, and hence $xy+q_{ab}(y)\ge r_1+\dots+r_x$. Moreover, $q_{ab}(x)\ge T(c-x)+\sigma-dx+g(x)$ as before. Let $u=d-x$. Then $r_1+\dots+r_x=\sigma-uc-3T(u)$, $T(c-x)=T(c)-cx+T(x-1)$ and $T(d)=T(u)+dx-T(x-1)$. So $xy+q_{ab}(x)+q_{ab}(y)$ is at least
\[
\bigl(\sigma-uc-3T(u)\bigr)+T(c-x)+\sigma-dx+g(x)\ =\ T(c)+w_j-2T(u)+g(x) .
\]
This is at least $T(c)+w_j$, because $2T(u)=(j-x)(j-x-1)\le(s-x)(s-x-1)=g(x)$.

\paragraph{Several pages.} For a drawing on $k$ pages we add~\eqref{steep} over all pages. Every $j$ is the distance of at most $n$ pairs $a<b$, every pair lies on at most one page, and $w_j\le L$, because the numbers $w_j$ do not decrease and $w_j=L$ for $j\ge h+s$. So the sum of the weights of all $e$ edges is at least $Le-n\sum_j(L-w_j)$, and we get
\begin{equation}\label{steepk}
\nu_k(G)\ \ge\ Le-n\Bigl(\,\sum_{j\ge1}(L-w_j)+k\sum_{j\ge1}T(r_j)+2k\sum_{x\ge0}g(x)\Bigr).
\end{equation}
For $h=2s$ we have $L=\frac12(13s^2-7s)$, and the three sums are $\frac12(11s^3-2s^2-s)$, $\frac16(47s^3-21s^2-2s)$ and $\frac13(s^3-s)$. So for two pages and every integer $s\ge1$
\begin{equation}\label{steeptwo}
\nu_2(G)\ \ge\ \tfrac12(13s^2-7s)\,e-\tfrac12(45s^3-16s^2-5s)\,n .
\end{equation}

\begin{proof}[Proof of Theorem~\ref{lemma}\textup{(b)}]
Let $z=\frac en$. For $z\le\frac{25}4$ the bound in the theorem is not positive. For $s\ge1$ let
\[
f_s(z)=\tfrac12(13s^2-7s)\,z-\tfrac12(45s^3-16s^2-5s)-0.08\,z^3+\tfrac12\,z^2 .
\]
By~\eqref{steeptwo} it is enough to find for every $z\ge\frac{25}4$ an integer $s$ with $f_s(z)\ge0$. In this range the functions $f_s$ are concave, so it is enough to look at the ends of an interval. For $s=1$ we take the interval from $\frac{25}4$ to $\frac{41}5$, and we have $f_1(\frac{25}4)=6.75$ and $f_1(\frac{41}5)>2$. For $s\ge2$ we take the interval from $\frac15(26s-11)$ to $\frac15(26s+15)$. At its ends, $f_s$ has the values
\[
\tfrac1{6250}(321s^3+20\,607s^2-45\,502s+20\,449)\qquad\text{and}\qquad\tfrac1{6250}(321s^3+20\,945s^2-22\,700s+14\,625) ,
\]
and these are positive. The intervals cover all $z\ge\frac{25}4$.
\end{proof}

\begin{remark}
For $k\ge2$ pages and $h=(k+1)s$, the terms of highest order in~\eqref{steepk} are $\frac12(k^2+4k+8)\,s^2e$ and $\frac16(k^4+7k^3+24k^2+38k+14)\,s^3n$. With the best choice of~$s$ we get
\[
c_k\ \ge\ \frac{2\,(k^2+4k+8)^3}{3\,(k^4+7k^3+24k^2+38k+14)^2} .
\]
This is larger than $\frac2{3(k+1)^2}$ for every $k$, but the difference is small for large~$k$. For $k=2,3,4,5$ the values, rounded down, are $0.0801$, $0.0431$, $0.0271$ and $0.0186$ instead of $0.0740$, $0.0416$, $0.0266$ and~$0.0185$. Other ratios $h/s$ and other steps can give a bit more. For two pages, $h=2s$ as in~\eqref{steeptwo} gives $\frac{4394}{54\,675}=0.0803\ldots$ If the numbers $r_j$ with $j\le s$ decrease in steps of an integer $\tau\ge1$ instead of~$3$, then the same proof works with $w_j=(h+\tau s)(j-1)-T(j-1)$ for $j\le s$ and $g(x)=\frac12(\tau-1)(s-x)(s-x-1)$ for $x\le s$. For two pages, $\tau=4$ and $h=3s$ give $\frac{176}{2187}=0.0804\ldots$
\end{remark}

\section{Triangle-free graphs}\label{sec:triangle}
\begin{theorem}\label{triangle}
Let $G$ be a triangle-free graph with $n$ vertices and $e$ edges, and let $1\le m\le\frac{n-1}2$. Then for all $k\ge1$
\[
\nu_k(G)\ \ge\ \binom m2e-\frac{m(m+1)(2m+1)}{24}\,n-kn\binom{m+1}3+3k\binom{m+2}4 .
\]
\end{theorem}
\begin{proof}
We take a $k$-page drawing of~$G$ and place the vertices on a circle in the order of the spine. Let $0\le i\le m-1$. For an edge $f$ of $K_n$, there are $\posn{i-\ell(f)}$ sets of $i+1$ consecutive vertices on the circle that contain the ends of $f$ and all vertices between them, and $\posn{i-o(f)}$ sets that contain the ends of $f$ and all vertices outside. Since $i+1<n$, no set is counted twice, and there are no other sets of $i+1$ consecutive vertices that contain both ends of $f$. By Mantel's theorem, each of the $n$ sets of $i+1$ consecutive vertices contains at most $\frac14(i+1)^2$ edges of $G$. So by~\eqref{layers}
\[
\sum_{f\in G}\min\{\ell(f),o(f),i\}\ =\ ie-\sum_{f\in G}\Bigl(\posn{i-\ell(f)}+\posn{i-o(f)}\Bigr)\ \ge\ ie-\tfrac14(i+1)^2n .
\]
Summation over $i$ gives $\sum_{f\in G}w_m(f)\ge\binom m2e-\frac1{24}m(m+1)(2m+1)\,n$, and the claim follows from~\eqref{pages}.
\end{proof}

If $e/(kn)$ is large and $e/n^2$ is small, then the best choice is $m\approx4e/((2k+1)n)$, and the bound is close to $c\,e^3/n^2$ with the constant $c=2/(3(k+\frac12)^2)$. For bipartite graphs and even $k\le8$, our preprint \cite[Corollary~13]{HC} gives the larger constant $\frac{16}{27k^2}$, because two pages together form a plane. For $k=2$ this is $\frac4{27}$ \cite[Corollary~4]{HC}. In the proof of Theorem~\ref{bipartite} we apply Theorem~\ref{triangle} to complete bipartite graphs with two classes of the same size. There the last term is of the same order as the others: with the number $m$ that we use, it improves the factor $4k-4$ to $4k-1$.

For one page this constant is $\frac8{27}\approx0.296$. The lower bound of Pfister \cite[Lemma~21]{Pf} for bipartite graphs on one page has the constant $\frac{64}{675}\approx0.095$. If every edge is crossed at most $q$ times, then there are at most $\frac12qe$ crossings. So triangle-free outer $q$-planar graphs have at most $(\frac{3\sqrt3}4+o(1))\sqrt q\,n\approx1.30\sqrt q\,n$ edges for $q\to\infty$. This is less than the bound in Proposition~\ref{outer}(b) for all outer $q$-planar graphs.

\begin{remark}
If we use Tur\'an's theorem instead of Mantel's theorem, we get in the same way the constant $2/(3(k+1-\frac1r)^2)$ for graphs without a complete subgraph on $r+1$ vertices. In the other direction, edges like the long ones in Section~\ref{sec:quarter} show that the constant for bipartite graphs is at most $2/(3k^2)$. To see this, take $n=2M$ and all pairs $a\le M<b$ with $n+i\sigma<a+b\le n+(i+1)\sigma$ on page $i$ for $0\le i<k$, where $\sigma\to\infty$ and $k\sigma/n\to0$. These are about $\frac12kn\sigma$ edges, and by the argument for Lemma~\ref{few} they have at most $k\cdot\frac n2\cdot\frac16\sigma^3$ crossings. So for bipartite graphs and for triangle-free graphs the constant $2/(3(k+\frac12)^2)$ is best possible up to a factor of at most $(1+\frac1{2k})^2$.
\end{remark}

\begin{theorem}\label{bipartite}
For all integers $k\ge2$ and $a,b\ge1$
\[
\nu_k(K_{a,b})\ \ge\ \frac{4k-1}{24k^3}\,a^2b^2-\frac14\,ab(a+b-1).
\]
\end{theorem}
\begin{proof}
Let $D$ be a $k$-page drawing of $K_{a,b}$, let $A$ and $B$ with $|A|=a$ and $|B|=b$ be the two classes, and let $\mu=ab$. We replace every vertex of $A$ by $bk$ copies and every vertex of $B$ by $ak$ copies. The copies of a vertex are consecutive on the spine, and the edges between the copies of $u$ and the copies of $v$ are drawn on the page of $uv$. This gives a drawing $D'$ of $K_{\mu k,\mu k}$. If two edges of $D'$ cross, then they are copies of two edges of $D$ that cross or have a common end, or they are copies of the same edge.
\begin{itemize}
\item Every crossing of $D$ gives $(ak)^2(bk)^2=\mu^2k^4$ crossings of $D'$.
\item Let $uv$ and $uw$ be two edges of $D$ on the same page. For two copies $u_1,u_2$ of $u$, a copy $v'$ of $v$ and a copy $w'$ of $w$, exactly one of the two pairs $\{u_1v',u_2w'\}$ and $\{u_2v',u_1w'\}$ crosses. So for $u\in A$ we get $\binom{bk}2(ak)^2$ crossings, and for $u\in B$ we get $\binom{ak}2(bk)^2$ crossings. There are at most $a\binom b2$ such pairs of edges with $u\in A$ and at most $b\binom a2$ with $u\in B$.
\item The copies of an edge of $D$ have $\binom{ak}2\binom{bk}2$ crossings with each other.
\end{itemize}
Altogether, $D'$ has at most
\begin{align*}
&\mu^2k^4\cre(D)+a\tbinom b2\tbinom{bk}2(ak)^2+b\tbinom a2\tbinom{ak}2(bk)^2+ab\tbinom{ak}2\tbinom{bk}2\\
&\qquad=\ \mu^2k^4\cre(D)+\tfrac14k^4\mu^3(a+b-1)-\tfrac12k^3\mu^3+\tfrac14k^2\mu^2
\end{align*}
crossings. On the other hand, $D'$ is a drawing of a triangle-free graph with $2\mu k$ vertices and $\mu^2k^2$ edges. Since $k\ge2$, we can apply Theorem~\ref{triangle} with $m=\mu$. This gives
\[
\cre(D')\ \ge\ \tfrac1{24}\bigl((4k-1)k\mu^4-12k^2\mu^3+(8k^2-5k)\mu^2-6k\mu\bigr).
\]
We compare the two bounds and obtain
\begin{align*}
\mu^2k^4\bigl(\cre(D)+\tfrac14\mu(a+b-1)\bigr)\ &\ge\ \tfrac1{24}\bigl((4k-1)k\mu^4+12k^2(k-1)\mu^3+(2k^2-5k)\mu^2-6k\mu\bigr)\\
&\ge\ \tfrac1{24}(4k-1)k\mu^4 ,
\end{align*}
where the last step uses $k\ge2$ and $\mu\ge1$. The claim follows.
\end{proof}

\section{Optimal drawings}\label{sec:optimal}
Which $k$-page drawings of $K_n$ have $Z_k(n)$ crossings? In this section we place the vertices on a circle, as the corners of a regular $n$-gon. The \emph{sides} of the $n$-gon do not cross any other edge, so they can lie on any page. The other edges are called \emph{diagonals}. A diagonal is \emph{short} if there is only one vertex on one of its sides, and \emph{long} otherwise. So the short diagonals are the diagonals $\{v-1,v+1\}$, with indices modulo~$n$. We say that two drawings are \emph{equivalent} if one of them is obtained from the other by rotations and reflections of the circle, by permuting the pages and by changing the pages of sides.

\paragraph{How to read this section.} The main statements are in Sections~\ref{sec:unique}, \ref{sec:two} and~\ref{sec:more}: the case that $k$ divides~$n$, the case $k=2$, and all optimal drawings for $n\ge3k$, which contains the first two cases. Section~\ref{sec:page} contains three lemmas about a single page. They are only needed for the proofs, so Section~\ref{sec:page} can be skipped at first reading. The proofs are at the end of Section~\ref{sec:more}, in the order in which they depend on each other: Theorem~\ref{more}(a); Theorem~\ref{more}(b), which uses the lemmas; Theorem~\ref{optimal}(a) for $k\ge3$, which follows from these two parts; Theorem~\ref{more}(c), which uses~(a); and Theorem~\ref{twopages}, which uses Theorem~\ref{more}(b) and a version of Theorem~\ref{more}(c) for two pages. Section~\ref{sec:dense} about graphs with few missing edges is independent of the rest, and so is Section~\ref{sec:small} about the much easier case $n\le3k$. In Sections~\ref{sec:three} and~\ref{sec:growth} we count the optimal drawings, exactly for $k=3$ and up to a constant factor for fixed~$k$. Section~\ref{sec:local} is about a different question and is independent of the rest.

\subsection{Is the optimal drawing unique?}\label{sec:unique}
\begin{theorem}\label{optimal}
Let $k\ge2$ and $n>2k$.
\begin{enumerate}
\item[\textup{(a)}] If $k$ divides $n$, then a $k$-page drawing of $K_n$ has $Z_k(n)$ crossings if and only if for every page, the diagonals on this page are the diagonals of $\frac nk$ consecutive classes of parallel segments.
\item[\textup{(b)}] If $k$ does not divide $n$, then there is a $k$-page drawing of $K_n$ with $Z_k(n)$ crossings in which parallel edges lie on the same page and which has the following property: the edges of one of the $n$ classes can be divided arbitrarily between two pages without changing the number of crossings.
\end{enumerate}
\end{theorem}

The drawings in (a) are all equivalent. To see this, let $q=\frac nk$. The rotation $v\mapsto v+1$ maps class $c$ to class $c+2$. If $q$ is odd, then we can move the blocks to all possible positions by such rotations. If $q$ is even, we also use the reflection $v\mapsto-v$. It maps the block of the classes $t,\dots,t+q-1$ to the block that starts with class $1-q-t$, and the parities of $t$ and $1-q-t$ are different.

In (b) we get several drawings that are not equivalent if the class contains at least two diagonals, because then we can put parallel diagonals on two different pages. For $n\ge7$ every class contains at least two diagonals. So for $n>2k$ and $n\ne5$, the optimal drawing is unique up to equivalence if and only if $k$ divides $n$. The only case with $n=5$ is $k=2$, and there the optimal drawing is unique, although $2$ does not divide $5$: each of the five diagonals $\{i,i+2\}$, with indices modulo~$5$, crosses exactly the diagonals $\{i-1,i+1\}$ and $\{i+1,i+3\}$. So the five crossing pairs of diagonals form a cycle. In a drawing on two pages with $Z_2(5)=1$ crossing, exactly one of these pairs lies on a common page. This pair determines the drawing up to the order of the pages, and the five pairs are rotations of each other.

For $k=2$ and even $n$ the uniqueness was proved by \'Abrego et al.\ \cite[Section~4]{AAFRS1}. The case $k=2$ and odd $n$ is the subject of Section~\ref{sec:two}. The drawings in~(b) are mentioned without proof in \cite[Section~2.1 in version~2 on arXiv]{AKFLS}.

\begin{proof}[Proof of Theorem~\ref{optimal}\textup{(b)}]
Let $r=\lfloor\frac nk\rfloor$. We order the blocks in Section~\ref{upper} such that a page $P$ with $r+1$ classes is followed by a page $P'$ with $r$ classes. Let $C$ be the last class of $P$. If we move all edges of $C$ to $P'$, we get another drawing as in Section~\ref{upper}, and it also has $Z_k(n)$ crossings. Edges of the same class do not cross. So if we move only the edges in a subset $X$ of $C$, the number of crossings changes by $\sum_{f\in X}\delta(f)$, where $\delta(f)$ is the change if we move only $f$. No drawing has fewer than $Z_k(n)$ crossings, so $\delta(f)\ge0$ for all $f\in C$. Since $\sum_{f\in C}\delta(f)=0$, we have $\delta(f)=0$ for all $f\in C$.
\end{proof}

\subsection{One page}\label{sec:page}
In this section, $G$ is a graph whose vertices are the $n$ corners of the polygon and whose edges are diagonals, and $M$ is an integer with $3\le M\le\frac{n-1}2$ such that there is equality in Theorem~\ref{one} for $G$ and~$M$. Later $G$ will be the graph formed by the diagonals on one page of a drawing of $K_n$ with $Z_k(n)$ crossings. We can leave out the sides, because they have weight $0$ and no crossings. In Section~\ref{lower} we used Theorem~\ref{one} with the number $m=\lfloor\frac{n-1}k\rfloor$. So for every page there is equality in Theorem~\ref{one} with the number~$m$, and we can take $M=m$ if $m\ge3$. If $k\ge3$ divides $n$, then $m+1=\frac nk\le\frac{n-1}2$, and since the summand for $j=\frac nk$ is~$0$, we get the same lower bound with $m+1$ instead of~$m$. So in this case we can also take $M=\frac nk$ if $n\ge3k$.

For two vertices $a$ and $b$ let $(a,b)$ be the set of vertices that we meet between $a$ and $b$ if we go clockwise from $a$ to $b$. We also write $[a,b)=\{a\}\cup(a,b)$, $(a,b]=(a,b)\cup\{b\}$ and $[a,b]=\{a\}\cup(a,b)\cup\{b\}$. We write $a\sim b$ if $ab\in G$.

\begin{lemma}\label{equal}
Let $a\ne b$ be two vertices, and let the set $(b,a)$ be divided into two sets $S$ and $T$ of consecutive vertices such that $S$ comes first if we go clockwise from $b$ to $a$. The sets may be empty. Let $x$ be the number of neighbours of $a$ in $S$ and $y$ the number of neighbours of $b$ in $T$, and let $z=0$ if $ab\in G$ and $z=|(a,b)|$ otherwise.
\begin{enumerate}
\item[\textup{(a)}] If $x>0$ and $y>0$, then $x+y+z\le M$.
\item[\textup{(b)}] If $x<|S|$ and $y<|T|$, then $x+y+z\ge M-1$.
\end{enumerate}
\end{lemma}

\begin{figure}[t]
\begin{minipage}[c]{.38\textwidth}
\centering
\begin{tikzpicture}[scale=1.55,
  p/.style={circle,draw,inner sep=1.3pt,fill=black},e/.style={rectangle,draw,inner sep=1.8pt,fill=gray!50}]
\foreach \i in {0,...,14}{\coordinate (u\i) at ({162-24*\i}:1);}
\draw[gray!60] (0,0) circle (1);
\draw[line width=.7pt] (u0)--(u8) (u0)--(u10);
\draw[line width=.7pt,densely dashed] (u6)--(u11) (u6)--(u13) (u6)--(u14);
\foreach \i in {1,...,5,7,8,9,10,11,12,13,14}{\node[p] at (u\i) {};}
\node[e,label={[label distance=0pt]left:$a$}] at (u0) {};\node[e,label={[label distance=0pt]right:$b$}] at (u6) {};
\draw[line width=.5pt] (144:1.16) arc[start angle=144,end angle=36,radius=1.16]; \node[font=\small] at (90:1.33) {$(a,b)$};
\draw[line width=.5pt] (0:1.16) arc[start angle=0,end angle=-84,radius=1.16]; \node[font=\small] at (-42:1.32) {$S$};
\draw[line width=.5pt] (180:1.16) arc[start angle=180,end angle=264,radius=1.16]; \node[font=\small] at (222:1.32) {$T$};
\draw[line width=1pt] (-90:.88)--(-90:1.3);
\end{tikzpicture}
\end{minipage}\hfill
\begin{minipage}[c]{.58\textwidth}
\caption{The sets in Lemma~\ref{equal}. The number $x=2$ counts the solid lines, the edges from $a$ to~$S$, and $y=3$ counts the dashed lines, the edges from $b$ to~$T$. If we cut the circle at the thick line, we get a spine with the order $T$, $a$, $(a,b)$, $b$, $S$.}\label{figsets}
\end{minipage}
\end{figure}
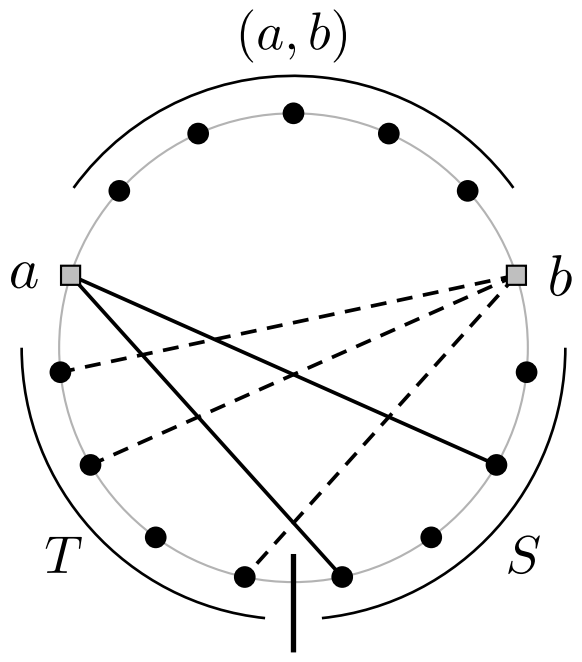

In other words: if we cut the circle between $S$ and~$T$, then the spine contains, in this order, $T$, $a$, the vertices of $(a,b)$, $b$ and~$S$, and $x,y,z$ are the numbers from~\eqref{L}, see Figure~\ref{figsets}. So $x+y+z=L(ab)$ is the number of vertices on the left side of~$ab$. The lemma says that this number is at most~$M$ if $G$ contains an edge from $a$ to~$S$ and an edge from $b$ to~$T$ (such edges cross each other), and that it is at least $M-1$ if $G$ contains neither all edges from $a$ to~$S$ nor all edges from $b$ to~$T$. A reflection of the circle exchanges $a$ with $b$, $S$ with $T$ and $x$ with $y$. So we can use the lemma also in the reflected form, and we refer to this when we write ``by symmetry''.

\begin{proof}
Let $h=\lfloor\frac{n-2}2\rfloor$. By the proof of Theorem~\ref{one}, the second inequality in~\eqref{two} is an equality for all $i<M$, and the first one is an equality for $M\le i\le h$. So Lemma~\ref{levels}(b) holds with equality for $G$ and all $i<M$, and for $\co$ and all $i\le h$, and Lemma~\ref{levels}(a) holds with equality for $G$ and $M\le i\le h$. The numbers $\cre(G)$ and $w_M(f)$ do not depend on the point where we cut the circle to get the spine. So we can cut it between $S$ and $T$. Then $a<b$, the numbers $x,y,z$ are those from~\eqref{L}, and there are $|T|$ vertices before $a$ and $|S|$ vertices after $b$.

(b) In the proof of Lemma~\ref{levels}(b), inequality~\eqref{convex} is an equality for all $i<M$. Under our assumptions, the numbers $u(ab)$ and $v(ab)$ are both larger than $L(ab)=x+y+z$. For $i=\min\{u(ab),v(ab),M-1\}$ the left-hand side of~\eqref{convex} is $0$. So the right-hand side is $0$, too, and we get $i\le L(ab)$ and hence $M-1\le L(ab)$.

(a) For $\co$, the three numbers are $|S|-x$, $|T|-y$ and $|(a,b)|-z$. Since $x,y>0$, we can argue as in~(b), now for all $i\le h$, and get $n-2-(x+y+z)\ge h$. If $n=2M+1$, then this is~(a). Otherwise $M\le h$, and we see that $z<h$, since $x+y\ge2$ and $n-2-h\le h+1$. In the proof of Lemma~\ref{levels}(a), the only inequality is $\min\{y,\posn{i-x-z}\}\le\min\{y,\posn{i-z}\}$. For $M\le i\le h$ it is an equality. If also $z<i$, then $\posn{i-x-z}<\posn{i-z}$, and so $y\le\posn{i-x-z}$. Since $y>0$, this means $y\le i-x-z$. For $z\ge M$ and $i=z+1$ this is impossible. So $z<M$, and $i=M$ gives~(a).
\end{proof}

In the following we apply Lemma~\ref{equal} to several pairs $a,b$. We only give the pair and one of the sets $S$ and $T$; note that $x$ is the number of neighbours of the \emph{first} vertex of the pair in~$S$. For the pair $v-1,v$ with $S=\{v+1\}$ we have $z=0$, and $y$ is the number $\deg(v)$ of neighbours of $v$ in~$G$. Since $0\le M-1<|T|$, we get
\begin{equation}\label{pole}
\deg(v)\le M-1\ \text{ if }v-1\sim v+1,\qquad\deg(v)\ge M-1\ \text{ if }v-1\not\sim v+1 .
\end{equation}

\begin{lemma}\label{gap}
Let $\beta$ and $\gamma$ be neighbours of $a$ such that $\beta$ comes first if we go clockwise from $a$. Suppose that $(\beta,\gamma)$ is not empty and contains no neighbour of $a$, and that $(a,\beta)$ and $(\gamma,a)$ contain at least two vertices each. Then $|(a,\beta)|+|(\gamma,a)|\le M-1$.
\end{lemma}
\begin{proof}
Let $x_0$ be the number of neighbours of $\gamma$ in $(a,\beta)$ and $y_0$ the number of neighbours of $\beta$ in $(\gamma,a)$. The pair $a,\beta$ with $S=(\beta,\gamma]$ has $x=1<|S|$. So $y_0\ge M-2$ or $y_0=|(\gamma,a)|$. For $S=(\beta,\gamma)$ we have $x=0<|S|$. So $\beta$ has at least $M-1$ neighbours in $[\gamma,a)$ or is adjacent to all these vertices. By symmetry, the same holds for $\gamma$ and $x_0$. If $\beta\not\sim\gamma$, then $x_0,y_0\ge M-1$, and the pair $\beta,\gamma$ with $S=(\gamma,a]$ contradicts Lemma~\ref{equal}, because $x=y_0+1$ and $y=x_0$. So $\beta\sim\gamma$, and since $x_0,y_0>0$, the same pair gives $x_0+y_0\le M-1$. If $M\ge4$, then $x_0,y_0\ge2$. So $x_0,y_0\le M-3$, and hence $x_0=|(a,\beta)|$ and $y_0=|(\gamma,a)|$. This proves the lemma for $M\ge4$.

Now let $M=3$. We show that then the situation of the lemma is impossible. We have seen that $\beta\sim\gamma$ and $x_0=y_0=1$. Let $u\in(\beta,\gamma)$. The pair $a,u$ with $S=(u,\gamma]$ has $x=1$ and $z=|(a,u)|\ge3$. So $y=0$, that is, $u$ has no neighbour in $(\gamma,a)$. By symmetry, $u$ has no neighbour in $(a,\beta)$ either. Now we take the pair $\beta-1,\beta+1$ with $S=(\beta+1,\gamma]$. Here $y=0$ and $z=1$, and so $x\ge1$. Only $\gamma$ can be a neighbour of $\beta-1$ in~$S$. So $\beta-1$ is the only neighbour of $\gamma$ in $(a,\beta)$. By symmetry, $\gamma+1$ is the only neighbour of $\beta$ in $(\gamma,a)$.

Hence $\gamma$ with its neighbours $a$ and $\beta-1$ also satisfies the assumptions of the lemma, and so does $\beta$ with its neighbours $\gamma+1$ and~$a$. So we can use everything that we have shown for $a,\beta,\gamma$ also for $\gamma,a,\beta-1$ and for $\beta,\gamma+1,a$. We get $a-1\sim\beta-1$ from the first triple (this corresponds to $\beta-1\sim\gamma$) and $\gamma+1\sim a$ from the second one (this corresponds to $\beta\sim\gamma$). Now the pair $a-1,a$ with $S=(a,\beta-1]$ contradicts Lemma~\ref{equal}, because $x\ge1$, and $a$ has the three neighbours $\beta$, $\gamma$ and $\gamma+1$ in~$T$.
\end{proof}

\begin{lemma}\label{next}
If $a\sim b$ and $ab$ is long, then $a-1\sim b$ or $a\sim b+1$.
\end{lemma}
\begin{proof}
Otherwise the pair $a,b$ with $T=\{a-1\}$ has $x<|S|$ and $y=z=0$. So $a$ has at least $M-1$ neighbours in $(b,a-1)$. Let $\gamma$ be the first of them. Then $(b,\gamma)$ is not empty, and $(\gamma,a)$ contains $a-1$ and at least $M-2$ neighbours of $a$. Hence $|(a,b)|+|(\gamma,a)|\ge M+1$, and this contradicts Lemma~\ref{gap} with $\beta=b$.
\end{proof}

For the pair $b,a$ the lemma says that $a+1\sim b$ or $a\sim b-1$. So if $ab$ is a long diagonal of~$G$, then $G$ contains $\{a-1,b\}$ or $\{a,b+1\}$, and it contains $\{a+1,b\}$ or $\{a,b-1\}$.

\subsection{Two pages}\label{sec:two}
For two pages we can describe all optimal drawings. If $n\ge6$ is even, then there is only one up to equivalence, by Theorem~\ref{optimal}(a). Now let $n=2m+1$. We number the vertices clockwise by $0,\dots,n-1$ and compute with them modulo~$n$. So the class of the diagonal $ab$ is $a+b$.

\begin{theorem}[Two pages]\label{twopages}
Let $n=2m+1\ge7$.
\begin{enumerate}
\item[\textup{(a)}] A $2$-page drawing of $K_n$ has $Z_2(n)$ crossings if and only if we can choose the vertex $0$ such that one of the two pages, $G$, has the following properties.
\begin{enumerate}
\item[\textup{(i)}] $G$ contains no diagonals of the classes $m+2,\dots,2m$.
\item[\textup{(ii)}] No two diagonals of the classes $0$ and $m+1$ in $G$ cross.
\item[\textup{(iii)}] $G$ contains all diagonals of the classes $1,\dots,m$, except that a diagonal $\{v-1,v+1\}$ of one of the classes $2,\dots,m-1$ may lie on the other page if both diagonals of the classes $0$ and $m+1$ at $v$ belong to $G$.
\end{enumerate}
\item[\textup{(b)}] There are exactly $n(3m-4)2^{m-3}$ drawings of $K_n$ with $Z_2(n)$ crossings if we fix the vertices and do not distinguish between drawings that differ only in the order of the pages and in the pages of sides. Up to equivalence there are exactly
\[
(3m-4)2^{m-4}+2^{(m-4)/2}\ \text{ if $m$ is even,}\qquad(3m-4)2^{m-4}+3\cdot2^{(m-5)/2}\ \text{ if $m$ is odd.}
\]
\end{enumerate}
\end{theorem}

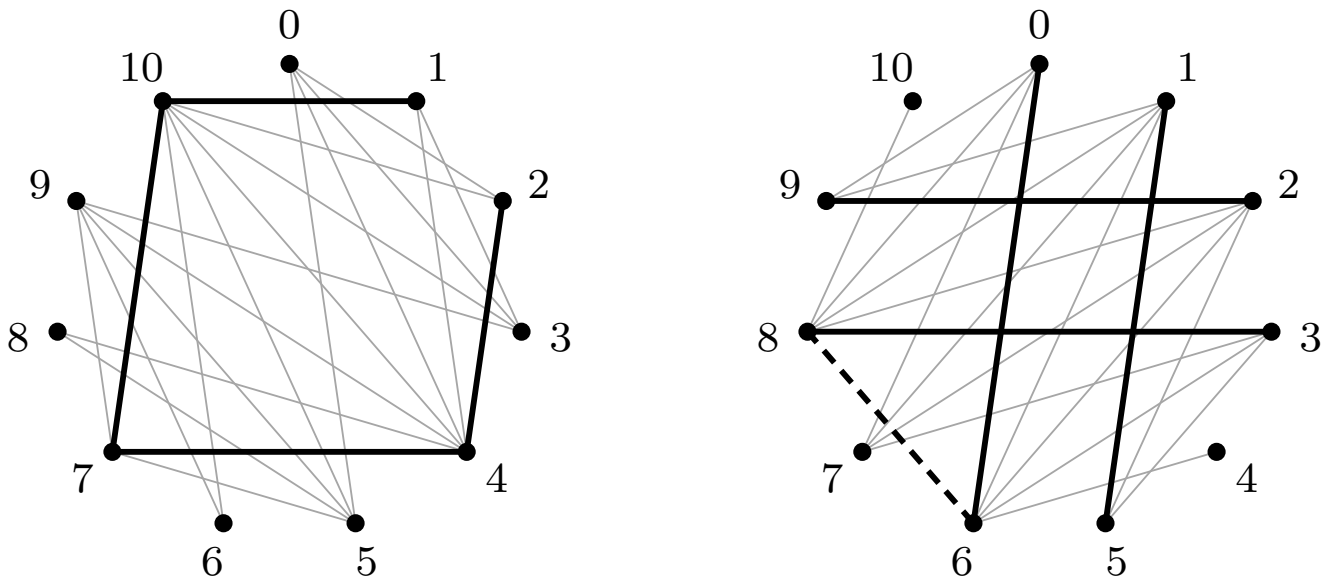
\begin{figure}[t]
\centering
\begin{tikzpicture}[scale=1.55]
\foreach \p/\r/\s in {0/1/5,1/7/10}{
 \begin{scope}[xshift=\p*3.2cm]
  \foreach \v in {0,...,10}{\coordinate (v\v) at ({90-360/11*\v}:1);}
  \foreach \a in {0,...,8}{
   \pgfmathtruncatemacro{\aa}{\a+2}
   \foreach \b in {\aa,...,10}{
    \pgfmathtruncatemacro{\c}{mod(\a+\b,11)}
    \pgfmathtruncatemacro{\d}{(\a==0 && \b==10) || (\a==6 && \b==8)}
    \ifnum\d=0\ifnum\c<\r\else\ifnum\c>\s\else\draw[gray!70,line width=.35pt] (v\a)--(v\b);\fi\fi\fi
   }}
  \ifnum\p=0
   \foreach \a/\b in {1/10,4/7,2/4,7/10}{\draw[line width=1.1pt] (v\a)--(v\b);}
  \else
   \foreach \a/\b in {2/9,3/8,0/6,1/5}{\draw[line width=1.1pt] (v\a)--(v\b);}
   \draw[line width=1.1pt,densely dashed] (v6)--(v8);
  \fi
  \foreach \v in {0,...,10}{\fill (v\v) circle (1.1pt); \node[font=\scriptsize] at ({90-360/11*\v}:1.17) {\v};}
 \end{scope}}
\end{tikzpicture}
\caption{The two pages of a drawing of $K_{11}$ with $Z_2(11)=100$ crossings, without the sides. Thin lines: the classes $1,\dots,5$ on the first page and the classes $7,\dots,10$ on the second page. Thick lines: the classes $0$ and $6$. On the first page they do not cross. The dashed diagonal $\{6,8\}$ belongs to class $3$. It can lie on the second page because both thick diagonals at the vertex $7$ lie on the first page.}\label{figtwo}
\end{figure}

Figure~\ref{figtwo} shows an example. The proof will show that there is at most one exception in~(iii). For $n=7,9,11,13,15$ there are $4$, $9$, $25$, $58$ and $142$ drawings up to equivalence, and in general about $(3n-11)2^{(n-11)/2}$. The numbers in~(b) agree with those that \'Abrego et al.\ found by computer for all odd $n$ from $7$ to $37$ \cite[Table~1]{AAFRS1}. They form the sequence A226917 in~\cite{OEIS}, where Colin Barker conjectured in 2014 the recurrence $a_m=4a_{m-1}-2a_{m-2}-8a_{m-3}+8a_{m-4}$ for the numbers $a_m$ of drawings for $n=2m+1$. The sequence begins with $a_2=1$ for $n=5$ (see Section~\ref{sec:unique}), and the formula in~(b) gives the same number for $m=2$. It satisfies the recurrence, because it is a linear combination of $m2^m$, $2^m$ and $(\pm\sqrt2)^m$. So Theorem~\ref{twopages}(b), together with the case $n=5$, proves this conjecture. (In \cite{AAFRS1} the drawings are counted up to homeomorphism. This gives the same numbers \cite[Corollary~22]{AAFRS1}.) For odd $n$, the characterization in \cite[Section~4]{AAFRS1} determines the pages of all but $\frac52(n-5)$ diagonals up to equivalence, and it is shown there that there are at least $2^{(n-5)/2}$ drawings \cite[Theorem~23]{AAFRS1}. We prove the theorem at the end of Section~\ref{sec:more}.

\subsection{Graphs with few missing edges}\label{sec:dense}
We now delete some edges of $K_n$. The lower bound of Section~\ref{lower} remains sharp for a while.

\begin{proposition}\label{dense}
Let $k\ge2$ and $n>k$, and let $m=\lfloor\frac{n-1}k\rfloor$ and $s=n-km$. Every graph $G$ with $n$ vertices and $\binom n2-t$ edges satisfies
\[
\nu_k(G)\ \ge\ Z_k(n)-t\binom m2 ,
\]
and for every integer $t$ with $0\le t\le\frac12\,s\,(n-2m+1)$ there is a graph with equality.
\end{proposition}
\begin{proof}
In Section~\ref{lower} we proved $\nu_k(K_n)\ge Z_k(n)$ with this number $m$. If we replace $K_n$ by $G$ in~\eqref{pages}, then the weights $w_m(f)\le\binom m2$ of the $t$ missing edges disappear from the lower bound. This proves the first claim.

For the second claim we take a drawing from Section~\ref{upper} in which $s$ pages with $m+1$ classes are followed by $k-s$ pages with $m$ classes. Let $C$ be the last class of one of the $s$ pages, and let $H$ be the graph formed by the other $m$ classes on this page. For $H$ and for $H\cup C$ there is equality in Theorem~\ref{one}. If we apply this theorem to $H$ together with a single edge $f\in C$, we see that $f$ crosses at least $w_m(f)$ edges of $H$. The edges in $C$ do not cross each other. So by the equality for $H\cup C$, every $f\in C$ has exactly $w_m(f)$ crossings. This number is $\binom m2$ if there are at least $m-1$ vertices on both sides of $f$. We call such an edge deep. If we delete $t$ deep edges from the last classes of the $s$ pages, then exactly $t\binom m2$ crossings disappear, and there is equality.

It remains to count the deep edges. If $n$ is odd, then every class has $\frac12(n-2m+1)$ deep edges. If $n$ is even, then the classes have alternately $\frac12(n-2m)$ and $\frac12(n-2m+2)$ deep edges. We can choose the position of the first block such that its last class has $\frac12(n-2m+2)$ of them. The last classes of the $s$ blocks follow each other at distance $m+1$. So if $m$ is odd, then all of them have $\frac12(n-2m+2)$ deep edges. If $m$ is even, then the numbers alternate, and $s=n-km$ is even. In all cases there are at least $\frac12s(n-2m+1)$ deep edges.
\end{proof}

\subsection{All optimal drawings}\label{sec:more}
We now describe all optimal drawings for $n\ge3k$. If $k$ does not divide~$n$, then the boundary between two pages can cut through a class. But we will see that the pages still follow each other in the same cyclic order at all vertices, up to short diagonals.

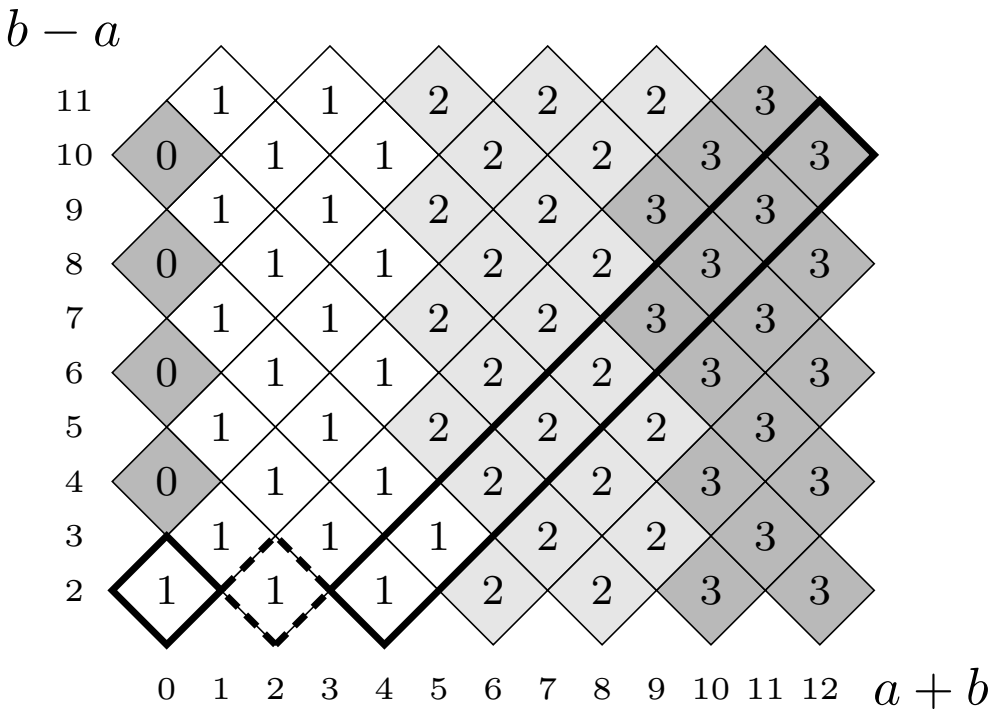
\begin{figure}[t]
\begin{minipage}[c]{.43\textwidth}
\centering
\begin{tikzpicture}[scale=.36]
\newcommand{\cell}[3]{% class, level, number
 \pgfmathtruncatemacro{\page}{mod(#3,3)}%
 \ifcase\page\def\shade{gray!55}\or\def\shade{white}\or\def\shade{gray!20}\fi
 \draw[line width=.3pt,fill=\shade] (#1,#2-1)--(#1+1,#2)--(#1,#2+1)--(#1-1,#2)--cycle;
 \node[font=\scriptsize] at (#1,#2) {$#3$};}
% whole classes
\foreach \c/\i in {1/1,2/1,3/1,4/1,6/2,7/2,8/2,10/3,11/3,12/3}{
 \foreach \l in {2,...,11}{
  \pgfmathtruncatemacro{\odd}{mod(\c+\l,2)}
  \ifnum\odd=0 \cell{\c}{\l}{\i}\fi}}
% divided classes
\foreach \c/\l/\i in {0/2/1,0/4/0,0/6/0,0/8/0,0/10/0,5/3/1,5/5/2,5/7/2,5/9/2,5/11/2,9/3/2,9/5/2,9/7/3,9/9/3,9/11/2}{\cell{\c}{\l}{\i}}
% the diagonals at the vertex 1, and the diagonal (0,2)
\draw[line width=1.3pt] (4,1)--(13,10)--(12,11)--(3,2)--cycle;
\draw[line width=1.3pt] (0,1)--(1,2)--(0,3)--(-1,2)--cycle;
\draw[line width=1.3pt,densely dashed] (2,1)--(3,2)--(2,3)--(1,2)--cycle;
\foreach \c in {0,...,12}{\node[font=\tiny] at (\c,.2) {$\c$};}
\node[font=\small,anchor=west] at (12.6,.2) {$a+b$};
\foreach \l in {2,...,11}{\node[font=\tiny] at (-1.7,\l) {$\l$};}
\node[font=\small] at (-1.9,12.3) {$b-a$};
\end{tikzpicture}
\end{minipage}\hfill
\begin{minipage}[c]{.54\textwidth}
\caption{A sorted drawing of $K_{13}$ on three pages with $Z_3(13)=83$ crossings; here $m=4$. The cell in column $a+b$ and row $b-a$ is the diagonal $(a,b)$ with its number $P(a,b)$, and the colours are the pages. For example, the cell in column~$0$ and row~$2$ is $(-1,1)$, the diagonal between the vertices $12$ and~$1$. The numbers $0$ and~$3$ belong to the same page. The classes $0$, $5$ and~$9$ are divided between two pages, and between them there are $4=m$, $3=m-1$ and $3=m-1$ classes, as in Theorem~\ref{more}(c). The diagonals $(0,5)$ and $(1,8)$ cross. Their classes differ by $4=m$ and their numbers by~$1$, as in Theorem~\ref{more}(a). The vertex~$1$ (thick lines) has three diagonals on the first page (number~$1$) and three on the second one (number~$2$). So we can move the diagonal $(0,2)$ (dashed) from the first to the second page.}\label{figstrip}
\end{minipage}
\end{figure}

The vertices are again the numbers $0,\dots,n-1$ modulo~$n$, but we write a diagonal as a pair $(a,b)$ of integers with $a+2\le b\le a+n-2$. So $(a,b)$, $(b,a+n)$ and $(a+n,b+n)$ are the same diagonal. We also take its class $a+b$ as an integer, and we call $b-a$ its \emph{length}. Two diagonals cross if and only if we can write them as $(a,b)$ and $(a',b')$ with $a<a'<b<b'<a+n$. A \emph{numbering} assigns to every pair $(a,b)$ of this kind an integer $P(a,b)$ such that
\[
P(b,a+n)=P(a,b)+k,\qquad\text{and}\qquad P(a,b)\le P(a',b')\ \text{ if }a\le a'\text{ and }b\le b' .
\]
It defines a $k$-page drawing of $K_n$ in which two diagonals lie on the same page if and only if their numbers are congruent modulo~$k$. We say that a drawing of this kind is \emph{sorted}. At every vertex~$a$, the numbers of the diagonals $(a,a+2),(a,a+3),\dots,(a,a+n-2)$ do not decrease, and in total they increase by at most~$k$. So the pages follow each other in the same cyclic order at all vertices, and at every vertex each page forms one block, except that the first and the last block can belong to the same page. For example, the drawings in Section~\ref{upper} are sorted: we number the blocks of classes consecutively, also beyond the class~$n-1$, and $P(a,b)$ is the number of the block that contains the class $a+b$. Figure~\ref{figstrip} shows another example.

\begin{theorem}[All optimal drawings]\label{more}
Let $k\ge2$, $n>2k$ and $m=\lfloor\frac{n-1}k\rfloor$.
\begin{enumerate}
\item[\textup{(a)}] A sorted $k$-page drawing of $K_n$ with the numbering $P$ has $Z_k(n)$ crossings if and only if for all $a<a'<b<b'<a+n$ and for the difference $d=(a'+b')-(a+b)$ of the classes
\[
P(a',b')\le P(a,b)+1\ \text{ if }d\le m,\qquad\text{and}\qquad P(a',b')\ge P(a,b)+1\ \text{ if }d>m .
\]
\item[\textup{(b)}] Consider a $k$-page drawing of $K_n$ with $Z_k(n)$ crossings. If a vertex $v$ has the same number of diagonals on two pages and $\{v-1,v+1\}$ lies on one of them, then we can move $\{v-1,v+1\}$ to the other page, and the number of crossings does not change. If $n\ge3k$, then at most $n$ such moves, one after the other, lead to a sorted drawing.
\item[\textup{(c)}] Let $k=3$ and $n>6$. The sorted $3$-page drawings of $K_n$ with $Z_3(n)$ crossings are exactly the following ones. We choose three classes such that each of the three intervals between them consists of $m-1$ or $m$ classes. The classes of each interval lie on a page of their own, and each diagonal of a chosen class lies on one of the two pages next to this class. For an interval of $m$ classes, at most one of any two crossing diagonals of the two chosen classes next to it lies on its page. For an interval of $m-1$ classes, at least one of them lies on its page.
\end{enumerate}
\end{theorem}

The first condition in~(a) says that no page is too narrow: if two diagonals cross and there is a whole page between them, then their classes differ by more than~$m$. The second one says that no page is too wide: if two crossing diagonals have the same number, then their classes differ by at most~$m$. The same two diagonals can also be written as $(a',b')$ and $(b,a+n)$, with the difference $n-d$ of the classes, and the conditions hold for this pair, too. Together they say that $P(a',b')-P(a,b)$ is $0$ or~$1$ if $d\le m$, lies between $1$ and $k-1$ if $m<d<n-m$, and is $k-1$ or~$k$ if $d\ge n-m$. By~(b) there are no other optimal drawings for $n\ge3k$, up to moves of diagonals $\{v-1,v+1\}$. For smaller $n$ there can be others, for example for $k=4$ and $n=9$, see Section~\ref{sec:small}. For $k\ge4$ a boundary between two pages can also pass through several classes: for $k=4$ and $n=14$ there are optimal sorted drawings with five divided classes.

For the proof of~(a) we count pairs of crossing diagonals with the same number. For~(b) we use Section~\ref{sec:page}: by Lemma~\ref{next}, every long diagonal lies on the page of one of the two next longer diagonals. So we can number the long diagonals by counting how often the page changes, and we show that every page gets only one number modulo~$k$. Then we deal with the short diagonals. For~(c) we show that for $k=3$ the numbers do not decrease if the class increases.

\begin{proof}[Proof of Theorem~\ref{more}\textup{(a)}]
Let $P$ be the numbering of a sorted drawing~$D$. Let $u,v\ge1$ and $\ell$ be integers with $u<\ell<n-v$. For every integer~$a$ the diagonals $(a,a+\ell)$ and $(a+u,a+\ell+v)$ cross. Let $N(\ell,u,v)$ be the number of $a\in\{0,\dots,n-1\}$ for which they have the same number. We claim that
\[
2\cre(D)=\sum_{\ell,u,v}N(\ell,u,v).
\]
To see this, take two crossing diagonals $(a,b)$ and $(a',b')$ with $a<a'<b<b'<a+n$. Up to multiples of~$n$, they occur in the sum exactly four times, as $(a,b),(a',b')$, as $(a',b'),(b,a+n)$, as $(b,a+n),(b',a'+n)$ and as $(b',a'+n),(a+n,b+n)$. Since $P(a,b)\le P(a',b')\le P(b,a+n)=P(a,b)+k$, the numbers are equal in two of these four cases if the diagonals lie on the same page, and in none of them otherwise.

For $2\le\ell\le n-2$ and every integer~$i$ let $T_i(\ell)$ be the smallest integer $a$ with $P(a,a+\ell)\ge i$. It exists and satisfies $T_{i+2k}(\ell)=T_i(\ell)+n$, because $P(a+n,b+n)=P(a,b)+2k$. Let $\ell'=\ell+v-u$. Since $P(a,a+\ell)\le P(a+u,a+u+\ell')$, both numbers are equal to~$i$ if and only if $P(a,a+\ell)\ge i$ and $P(a+u,a+u+\ell')\le i$, that is, if $T_i(\ell)\le a<T_{i+1}(\ell')-u$. Hence
\[
N(\ell,u,v)=\sum_{i=1}^{2k}\posn{t_i}\qquad\text{with}\qquad t_i=T_{i+1}(\ell')-u-T_i(\ell) .
\]
The sum of the numbers $t_i$ is $S(\ell')-S(\ell)+n-2ku$ with $S(\ell)=\sum_{i=1}^{2k}T_i(\ell)$. The triple $(\ell',v,u)$ satisfies the same conditions as $(\ell,u,v)$, and there $\ell$ and $\ell'$ have changed places. So we get $N(\ell,u,v)+N(\ell',v,u)\ge2(n-kd)$ with $d=u+v$. For every $d$ there are $(d-1)(n-1-d)$ triples. We use this bound for $d\le m$, and $N(\ell,u,v)\ge0$ for $d>m$. By the formula for $Z_k(n)$ in Section~\ref{lower},
\[
2\cre(D)\ \ge\ \sum_{d=2}^m(d-1)(n-1-d)(n-kd)=2Z_k(n).
\]
This also explains the three factors in the formula for $Z_k(n)$. Equality holds if and only if $t_i\ge0$ for all $i$ and all triples with $d\le m$, and $t_i\le0$ for all $i$ and all triples with $d>m$. Now $t_i\ge0$ for all~$i$ means that $P(a+u,a+\ell+v)\ge i+1$ implies $P(a,a+\ell)\ge i$, and $t_i\le0$ for all~$i$ means that $P(a,a+\ell)\ge i$ implies $P(a+u,a+\ell+v)\ge i+1$. These are the two conditions in~(a).

If $k$ divides $n$ and $d=\frac nk$, then the numbers $t_i$ for $(\ell,u,v)$ and for $(\ell',v,u)$ have the sum $2(n-kd)=0$. If none of them is positive, then all of them are~$0$. So in this case both conditions in~(a) hold for $d=\frac nk$, too.
\end{proof}

\begin{proof}[Proof of Theorem~\ref{more}\textup{(b)}]
The diagonal $\{v-1,v+1\}$ crosses exactly the diagonals at~$v$. This proves the first claim. Now let $n\ge3k$, and let $D$ be a drawing with $Z_k(n)$ crossings. If $k=2$ and $n$ is even, then $D$ is unique up to equivalence \cite[Section~4]{AAFRS1}, and so it is sorted. In all other cases let $M=\frac nk$ if $k$ divides $n$, and $M=m$ otherwise. Then $M\ge3$ and $n\ge7$, and we have $n\ge3M$ or $n=2M+1$. By Section~\ref{sec:page}, we can use the results of that section for every page and this number~$M$.

\emph{Numbers for the long diagonals.} Let $(a,b)$ and $(a+1,b+1)$ be long. By Lemma~\ref{next}, each of the diagonals $(a+1,b)$ and $(a,b+1)$ lies on the page of $(a,b)$ or $(a+1,b+1)$ if it is long. So if we go from $(a,b)$ to $(a+1,b+1)$ via one of these diagonals, then the page changes once if $(a,b)$ and $(a+1,b+1)$ lie on different pages, and not at all otherwise. This does not depend on the way we take. It follows that on a path through long diagonals in which every step goes from some $(a,b)$ to $(a+1,b)$ or $(a,b+1)$, the number of changes of the page depends only on the two ends, because any two such paths with the same ends can be transformed into each other by exchanges of this kind. (The pairs $(a,b)$ of long diagonals form the strip $3\le b-a\le n-3$, and a path that stays in the strip can be pushed step by step to any other such path with the same ends.) So we can give an integer $P(a,b)$ to every long diagonal such that this number is always the difference of the numbers of the two ends. The map $(a,b)\mapsto(b,a+n)$ preserves the pages and maps paths to paths. Hence $\kappa=P(b,a+n)-P(a,b)$ does not depend on $(a,b)$. From $(a,b)$ to $(a+1,b+1)$ the number increases by at most~$1$.

Every page contains a long diagonal. Otherwise the pair $0,1$ with $S=\{2,3\}$ has $x,y\le1$, and Lemma~\ref{equal} gives $0\sim2$. But then the pair $0,2$ with $S=\{3,4\}$ has $x=y=z=0$, and this contradicts Lemma~\ref{equal}. If $\kappa$ were~$0$, then all long diagonals would have the same number and would lie on one page. So $\kappa\ge1$, and for every $\ell\in\{3,\dots,n-3\}$ all integers appear as numbers of diagonals $(a,a+\ell)$. Long diagonals with the same number lie on the same page. For diagonals of the form $(a,a+3)$ this holds because the number changes from $(a,a+3)$ to $(a+1,a+4)$ if and only if the page changes. By Lemma~\ref{next}, every other long diagonal $(a,b)$ lies on the page of $(a+1,b)$ or $(a,b-1)$, and so it has the same number as this shorter diagonal.

\emph{Every page appears only once.} We show that numbers of the same page are congruent modulo~$\kappa$. Otherwise there is a page $G$ with two numbers $j<i<j+\kappa$. Let $(v,w)$ be a long diagonal with the number~$i$ that has at least $M-2$ vertices on both sides. If $v\sim t$ and $vt$ is long, then $v$ is adjacent to all vertices between $t$ and~$w$ (on the arc that does not contain~$v$), because otherwise two neighbours of $v$ would contradict Lemma~\ref{gap}. So $(v,t)$ with $v<t<v+n$ has the number~$i$, too. Hence $j$ and $j+\kappa$ are not among the numbers of the diagonals $(v,v+3),\dots,(v,v+n-3)$. These are all integers from $P(v,v+3)$ to $P(v,v+n-3)=P(v-3,v)+\kappa$, and so $P(v-3,v)<j<P(v,v+3)$. The integers $y$ with $P(y,y+3)=j$ form an interval. The number $v$ is larger than all of them, but at most by~$2$ larger than the first one. So for given $j$ there are at most two possible values of~$v$, and they are consecutive. If we apply this to $(w,v+n)$ and the numbers $i+\kappa$ and $j+\kappa$, we see that the same is true for~$w$. So $w-v$ takes at most three values. But the number~$i$ appears for all values of $w-v$ from $\max\{3,M-1\}$ to $n-\max\{3,M-1\}$. These are at least four values if $n\ge3M$ or $M\ge4$, and then we have a contradiction. Only the case $k=2$ and $n=7$ remains. For $k=2$ the page changes whenever the number changes. So the numbers of a page are congruent modulo~$2$, and $\kappa$ is even. From $(0,3)$ to $(n,n+3)$ the number increases by $2\kappa$, in $n$ steps of at most~$1$. So for $n=7$ we have $\kappa=2$, and numbers of the same page are congruent modulo~$\kappa$ in this case, too.

Thus every page belongs to exactly one residue class modulo~$\kappa$. Since every page contains a long diagonal, we have $\kappa=k$.

\emph{Short diagonals.} Let $p$, $q$ and $q'$ be the pages of $\{v-1,v+1\}$, $\{v-2,v+1\}$ and $\{v-1,v+2\}$, and suppose that $p\ne q$ and $p\ne q'$. We show that $v$ has the same number of diagonals on $p$ and on one of the pages $q$ and~$q'$. Then we can move $\{v-1,v+1\}$ to this page. By~\eqref{pole}, $v$ has at most $M-1$ diagonals on~$p$ and at least $M-1$ on all other pages. So it suffices to show that $v$ has at least $M-1$ diagonals on~$p$, and at most $M-1$ on $q$ or on~$q'$. Let $i=P(v-2,v+1)$ and $i'=P(v-1,v+2)$. Then $i\le i'\le i+1$. The numbers of the long diagonals at~$v$ are all integers from $P(v,v+3)\le i'+1$ to $P(v,v+n-3)=P(v-3,v)+k\ge i+k-1$. We use Lemma~\ref{equal} for $v-1,v+1$ with $S=\{v+2,\dots,w-1\}$ and $T=\{w,\dots,v-2+n\}$ for a suitable~$w$.

First consider the page~$p$. Let $j$ be its smallest number with $j>i'$. Since $i$ and $i'$ are not numbers of~$p$, we have $i'<j<i+k$. Let $(v,w)$ be the first long diagonal at~$v$ with the number~$j$. Then $z=0$, and $x=0<|S|$, because the numbers of the diagonals from $v-1$ to $S$ lie between $i'$ and $j-1$. Since $v+1\not\sim v-2$, we get $y\ge M-1$. Every neighbour $t$ of $v+1$ in $T$ is also a neighbour of~$v$: for $w<t\le v+n-3$ we have $j\le P(v,t)\le P(v+1,t)\le P(v+1,v-2+n)=i+k<j+k$, and so $P(v,t)=P(v+1,t)=j$. So $v$ has at least $M-1$ diagonals on~$p$.

Now let $q=q'$. Then $i=i'$. Let $(v,w)$ be the first long diagonal at~$v$ with the number $i+1$, and consider the page~$q$. Then $z=1$, and $v-1$ is adjacent to all vertices in~$S$, because the numbers of these diagonals lie between $P(v-1,v+2)=i$ and~$i$. Since $v+1\sim v-2$, Lemma~\ref{equal} gives $|S|+y\le M-1$. Every neighbour $t\ne v-2$ of $v$ in $T$ comes after~$w$ and satisfies $i+k\le P(v,t)\le P(v+1,t)\le P(v+1,v-2+n)=i+k$, and so it is a neighbour of $v+1$, just like $v-2$. So $v$ has at most $|S|+y\le M-1$ diagonals on~$q$.

Finally, let $q\ne q'$, and suppose that $v$ has at least $M$ diagonals on $q$ and on~$q'$. On the page~$q$ we have $v+1\sim v-2$ and $v+1\not\sim v-1$. So the pair $v,v+1$ with $S=\{v+2,\dots,v-3+n\}$ has $y=1$, and by Lemma~\ref{equal}, $v$ has at most $M-1$ neighbours in~$S$. Hence $\{v,v-2\}$ lies on~$q$. By symmetry, $\{v,v+2\}$ lies on~$q'$. By Lemma~\ref{next}, $\{v-2,v+2\}$ lies on $q$ or $q'$, and by symmetry we may assume that it lies on~$q$. Then on the page~$q$, the pair $v-2,v$ with $S=\{v+1,v+2\}$ has $x=2$ and $y\ge M-1$, since $v\not\sim v+2$. This contradicts Lemma~\ref{equal}.

A move changes neither the long diagonals nor the number of crossings. So after at most $n$ moves, every short diagonal $\{v-1,v+1\}$ lies on the page of $\{v-2,v+1\}$ or $\{v-1,v+2\}$. Then we can extend $P$ to all diagonals: $(v-1,v+1)$ gets the number of $(v-2,v+1)$ or of $(v-1,v+2)$, whichever lies on the same page (if both do, their numbers are equal), and $P(v+1,v-1+n)=P(v-1,v+1)+k$. So the drawing is sorted.
\end{proof}

\begin{proof}[Proof of Theorem~\ref{optimal}\textup{(a)}]
For $k=2$ this was proved in \cite[Section~4]{AAFRS1}; our formal proof contains this case, too. Let $k\ge3$ be a divisor of $n$ with $n>2k$, and let $M=\frac nk$. Then $M\ge3$. The drawings with $M$ consecutive classes on every page have $Z_k(n)$ crossings by Section~\ref{upper}. Now let $D$ be any drawing with $Z_k(n)$ crossings. By Theorem~\ref{more}(b), moves lead from $D$ to a sorted drawing $D'$. Let $P$ be its numbering. By the proof of Theorem~\ref{more}(a), we have $P(a',b')=P(a,b)+1$ if $a<a'<b<b'<a+n$ and the classes of $(a,b)$ and $(a',b')$ differ by exactly~$M$.

Let $(a,b)$ and $(a-1,b+1)$ be two diagonals of the same class. Then $b-a\le n-4$, and so there is an integer $a'$ with $a<a'<b$ and $b+M-n+1<a'<a+M-1$. For $b'=a+b+M-a'$ this means that $b+1<b'<a-1+n$. So the diagonal $(a',b')$ crosses both diagonals, and we get $P(a,b)=P(a',b')-1=P(a-1,b+1)$. Hence all diagonals of a class have the same number. This number does not decrease if the class increases, because consecutive classes contain diagonals of the form $(a,b)$ and $(a,b+1)$. If the class increases by~$M$, then the number increases by exactly~$1$. So the diagonals with a given number form $M$ consecutive classes, and hence every page of $D'$ consists of the diagonals of $M$ consecutive classes.

It remains to show that $D=D'$. Every vertex $v$ has exactly one diagonal in every class, except in the classes $2v-1$, $2v$ and $2v+1$. The page of $\{v-1,v+1\}$ in $D'$ contains the class $2v$ and at least one of the classes $2v-1$ and $2v+1$. So $v$ has at most $M-2$ diagonals on this page, and at least $M-1$ on every other page. Hence no move is possible in~$D'$. Since moves can be reversed, $D=D'$.
\end{proof}

\begin{proof}[Proof of Theorem~\ref{more}\textup{(c)}]
Let $P$ be the numbering of a sorted $3$-page drawing with $Z_3(n)$ crossings. We first show that $P(a,b)\le P(a',b')$ if $a+b<a'+b'$. If $a\le a'$ and $b\le b'$, then this is clear. Otherwise we may assume that $a'<a$ and $b<b'$, because we can replace the two diagonals by $(b,a+n)$ and $(b',a'+n)$. We may also assume that $a'+b'=a+b+1$, because $P(a',b')$ does not increase if $b'$ becomes smaller. If $n=3m+1$, then we go from $(a',b')$ to $(b,a+n)$ in three steps, over two diagonals $(u,w)$ and $(u',w')$, such that the class increases by~$m$ in every step. With $h=b-a'$ we take $u=a'+\min\{m-1,h-2\}$ and $u'=b-\max\{1,h-2m+2\}$, and so $w=a'+b'+m-u$ and $w'=a'+b'+2m-u'$. To check that consecutive diagonals cross, let $s=a-a'$. Then $h\ge s+2$ and $h+s+1=b'-a'\le n-2$, and we look at the cases $h\le m+1$, $m+1\le h\le2m-1$ and $h\ge2m-1$, in which $(u-a',b-u')$ is $(h-2,1)$, $(m-1,1)$ and $(m-1,h-2m+2)$. So~(a) gives $P(a,b)+3=P(b,a+n)\le P(a',b')+3$. If $n\ge3m+2$, then we go from $(a,b)$ to $(b',a'+n)$ in three steps such that the class increases by $m+1$ in the first and in the last step, and by $n-2m-1\ge m+1$ in the second one. With $h=b'-a$ we take $u=a+\max\{1,h-2m\}$ and $u'=b'-\min\{m,h-2\}$, and so $w=a+b+m+1-u$ and $w'=a+b+n-m-u'$. Now $(u-a,b'-u')$ is $(1,h-2)$, $(1,m)$ and $(h-2m,m)$ in the cases $h\le m+2$, $m+2\le h\le2m+1$ and $h\ge2m+1$. Again consecutive diagonals cross, and so~(a) gives $P(a',b')+3=P(b',a'+n)\ge P(a,b)+3$.

For every integer~$i$ let $c_i$ be the first class that contains a diagonal with a number of at least~$i$. Then $c_{i+3}=c_i+n$, and all diagonals of the classes between $c_i$ and $c_{i+1}$ have the number~$i$. We take a diagonal $(a,b)$ of the class $c_i$ with a number of at least~$i$, and a diagonal $(a',b')$ of the class $c_i+m+1$ with $a<a'<b<b'<a+n$. By~(a), its number is at least $i+1$, and so $c_{i+1}\le c_i+m+1$. In the same way we start with a diagonal of the class $c_{i+1}$ with a number of at least $i+1$ and see that $c_i\le c_{i+1}-m$. So there are $m-1$ or $m$ classes between $c_i$ and~$c_{i+1}$, and every diagonal of the class $c_i$ has the number $i-1$ or~$i$. The last two conditions in~(c) are the conditions in~(a) for the classes $c_i$ and~$c_{i+1}$.

Conversely, in a drawing as in~(c) we number the pages consecutively in the order of the classes. Let $c_i$ be the chosen class between the pages with the numbers $i-1$ and~$i$. The numbers do not decrease if the class increases, and so the drawing is sorted. Suppose that two crossing diagonals with the numbers $j\le j'$ do not satisfy the condition in~(a), and let $d$ be the difference of their classes. If $d\le m$, then $j'\ge j+2$. So the first diagonal does not lie behind the class $c_{j+1}$, the second one does not lie before the class $c_{j+2}$, and $c_{j+2}-c_{j+1}\ge m$. Hence they lie in these two classes, and there are $m-1$ classes between them. If $d>m$, then $j'=j$, and both diagonals lie in the classes from $c_j$ to $c_{j+1}$. Since $c_{j+1}-c_j\le m+1$, they lie in the classes $c_j$ and $c_{j+1}$, and there are $m$ classes between them. Both cases contradict~(c).
\end{proof}

\begin{proof}[Proof of Theorem~\ref{twopages}\textup{(a)}]
Let $\lambda(f)$ be the number of vertices on the shorter side of a diagonal $f$. The diagonals of class $2c$ are $\{c-i,c+i\}$ with $1\le i<m$, and they have $2i-1$ vertices on one side and $2(m-i)$ on the other. So for every $l\in\{1,\dots,m-1\}$, every class contains exactly one diagonal $f$ with $\lambda(f)=l$. We first show the following.
\begin{equation}\label{lam}
\begin{minipage}{.85\linewidth}
A diagonal $f$ of class $0$ and a diagonal $g$ of class $m+1$ cross if and only if $\lambda(f)+\lambda(g)\ge m$.
\end{minipage}
\end{equation}
We measure positions on the circle by real numbers modulo~$n$, such that every vertex $v$ has the position $v$. Let $q$ be the vertex with $2q=m+1$. The ends of $f$ have distance $\frac12(\lambda(f)+1)\le\frac m2$ from one of the points $0$ and $\frac n2$, and the ends of $g$ have distance $\frac12(\lambda(g)+1)\le\frac m2$ from one of the points $q$ and $q+\frac n2$. The distance between these two points is $\frac d2$ with $d\in\{m,m+1\}$. Both $\frac12(\lambda(f)+1)$ and $\frac12(\lambda(g)+1)$ are at most~$\frac d2$, so $f$ and $g$ cross if and only if $\lambda(f)+\lambda(g)+2>d$. Since the ends are vertices, $\lambda(f)+\lambda(g)$ and $d$ have the same parity, and~\eqref{lam} follows.

The proof of Theorem~\ref{more}(c) also works for $k=2$ and $n=2m+1$, with two classes and two intervals instead of three. In the first part we now go from $(a',b')$ to $(b,a+n)$ in two steps, over the diagonal $(u,w)$ with $u=\max\{a+1,b'-m\}$ and $w=a'+b'+m-u$. So the sorted drawings with $Z_2(n)$ crossings are exactly the following ones. We choose two classes such that there are $m$ classes between them on one side and $m-1$ on the other. One page, $G$, contains the $m$ classes, the other page, $G'$, contains the $m-1$ classes, and no two crossing diagonals of the two chosen classes both lie on~$G$. (The condition for the interval of $m-1$ classes says the same.) We can choose the vertex $0$ such that $0$ and $m+1$ are the chosen classes and $G$ contains the classes $1,\dots,m$. So these are the drawings with the properties (i), (ii) and~(iii) without an exception in~(iii).

We can choose $G$ and the vertex $0$ such that also the following holds.
\begin{equation}\label{longest}
\begin{minipage}{.85\linewidth}
A diagonal with $\lambda=m-1$ lies on $G$ if and only if it belongs to one of the classes $1,\dots,m$.
\end{minipage}
\end{equation}
Indeed, if $G$ contains the diagonal with $\lambda=m-1$ of one of the two chosen classes, then by~\eqref{lam} it contains no diagonal of the other one. So $G'$ contains $m$ consecutive whole classes, but no diagonal with $\lambda=m-1$ of any other class. Then we exchange the two pages and choose the vertex $0$ again.

Now let $D$ be any drawing with $Z_2(n)$ crossings. By the proof of Theorem~\ref{more}(b) we get a sorted drawing $D'$ if we move all short diagonals $\{v-1,v+1\}$ that lie neither on the page of $\{v-2,v+1\}$ nor on the page of $\{v-1,v+2\}$. We choose $G$ and the vertex $0$ for $D'$ as above. Since long diagonals are not moved, \eqref{longest} holds for~$D$, too, and no two long diagonals of the classes $0$ and $m+1$ in $G$ cross. By~\eqref{lam}, a short diagonal of one of these two classes crosses only the diagonal with $\lambda=m-1$ of the other one, and this diagonal does not lie on~$G$. So~(ii) holds for~$D$. To prove (i) and~(iii), let $\{v-1,v+1\}$ be a diagonal of a class $r\ne0,m+1$ that we move. Then $\{v-2,v+1\}$ and $\{v-1,v+2\}$, which belong to the classes $r-1$ and $r+1$, lie on the other page, $H$ say, and we move $\{v-1,v+1\}$ to~$H$. By~\eqref{pole} with $M=m$, the vertex $v$ has at least $m-1$ diagonals on $H$ in the drawing~$D$. They also lie on $H$ in~$D'$. Indeed, among them only $\{v-2,v\}$ and $\{v,v+2\}$ are short, and we do not move them, because they lie on the page of $\{v-2,v+1\}$ and $\{v-1,v+2\}$. The vertex $v$ has one diagonal in every class, except in the classes $r-1$, $r$ and $r+1$.

If $r\in\{m+2,\dots,2m\}$, then $H=G'$. In $D'$, the vertex $v$ has at most $m-2$ diagonals on~$G'$: for $r=m+2$ and $r=2m$ it has $m-3$ diagonals of the classes $m+2,\dots,2m$ and only one of the classes $0$ and $m+1$, and otherwise it has $m-4$ diagonals of the classes $m+2,\dots,2m$. If $r=1$ or $r=m$, then $H=G$, and $v$ has $m-2$ diagonals of the classes $1,\dots,m$ and only one of the classes $0$ and $m+1$. This one has $\lambda=m-1$ and does not lie on~$G$. (For $r=1$ it is $\{v,0\}$ with $v=m+1$, and for $r=m$ it is $\{v,-v\}$ with $2v\equiv m$ modulo~$n$.) So these cases are impossible. In the remaining case $2\le r\le m-1$ we have $H=G$, and $v$ has $m-3$ diagonals of the classes $1,\dots,m$. So both diagonals of the classes $0$ and $m+1$ at $v$ lie on $G$ in the drawing~$D$. This proves (i) and~(iii).

Conversely, consider a drawing with the properties (i), (ii) and~(iii). There is at most one exception in~(iii): if there were two, with the classes $r<r'$, then $G$ would contain the diagonals with $\lambda=r'-1$ in class $0$ and $\lambda=m-r$ in class $m+1$, and by~\eqref{lam} they cross. If there is no exception, then the drawing is sorted and has $Z_2(n)$ crossings. If there is an exception $\{v-1,v+1\}$, then we first put it on~$G$ and get such a sorted drawing, in which $v$ has $m-3+2=m-1$ diagonals on $G$ and so also $m-1$ on~$G'$. So we can move $\{v-1,v+1\}$ back to $G'$ without changing the number of crossings.
\end{proof}

\begin{proof}[Proof of Theorem~\ref{twopages}\textup{(b)}]
We use the notation from the proof of~(a). For every drawing with $Z_2(n)$ crossings there is exactly one choice of $G$ and the vertex $0$ with~\eqref{longest}. Indeed, by~\eqref{longest} the page $G$ contains exactly $m$ of the $n$ diagonals with $\lambda=m-1$, and the other page contains $m+1$ of them. So~\eqref{longest} determines~$G$, then the classes $1,\dots,m$, and hence the vertex~$0$. Let $X$ be the set of the diagonals of the classes $0$ and $m+1$ in $G$, and let $W$ be the set of the exceptions in~(iii). Then the number of drawings for fixed vertices is $n$ times the number of pairs $(X,W)$ such that no two diagonals in $X$ cross, no diagonal in $X$ has $\lambda=m-1$, and for every $\{v-1,v+1\}\in W$ both diagonals of the classes $0$ and $m+1$ at $v$ belong to~$X$. Let $i$ be the largest number $\lambda(f)$ of a diagonal $f\in X$ of class $0$, or $i=0$ if there is no such diagonal, and let $j$ be the same number for class $m+1$. Then $i,j\le m-2$, and by~\eqref{lam}, no two diagonals in $X$ cross if and only if $i+j\le m-1$. For $i=0$ there are $2^{m-2}$ such sets $X$, and for every $i\in\{1,\dots,m-2\}$ there are $2^{i-1}\cdot2^{m-1-i}=2^{m-2}$. So there are $(m-1)2^{m-2}$ possible sets $X$. For all of them, $W$ can be empty. Otherwise $W$ consists of one diagonal of a class $r\in\{2,\dots,m-1\}$, and this is possible if and only if $X$ contains the diagonals with $\lambda=r-1$ in class $0$ and $\lambda=m-r$ in class $m+1$. This means that $i+j=m-1$ and $r=i+1$. For every $i\in\{1,\dots,m-2\}$ there are $2^{i-1}\cdot2^{j-1}=2^{m-3}$ such sets $X$. In total we have $(m-1)2^{m-2}+(m-2)2^{m-3}=(3m-4)2^{m-3}$ pairs $(X,W)$.

Up to equivalence we can fix the vertex $0$ by a rotation. Then we only have to consider one more symmetry, the reflection $v\mapsto q-v$. It is the only reflection that maps the classes $1,\dots,m$ to themselves. It exchanges the classes $0$ and $m+1$ and does not change $\lambda$. So up to equivalence there are $\frac12\bigl((3m-4)2^{m-3}+R\bigr)$ drawings, where $R$ is the number of pairs $(X,W)$ that this reflection maps to themselves. For such a pair, $X$ contains diagonals with the same numbers $\lambda$ in both classes. So $i=j\le\frac{m-1}2$, and there is one such set $X$ for $i=0$ and there are $2^{i-1}$ for every $i\ge1$. For $i=\frac{m-1}2$ there are two choices for $W$, because the reflection maps the class $r=\frac{m+1}2$ to itself. Otherwise there is one choice. With $h=\lfloor\frac{m-1}2\rfloor$ we get $R=1+\sum_{i=1}^h2^{i-1}=2^h$ if $m$ is even, and $R=2^h+2^{h-1}$ if $m$ is odd.
\end{proof}

\subsection{The case \texorpdfstring{$n\le3k$}{n <= 3k}}\label{sec:small}
If $n\le2k$, then $Z_k(n)=0$, and the optimal drawings are the drawings without crossings. For $2k<n\le3k$ the optimal drawings are easy to describe, too.

\begin{proposition}\label{small}
Let $k\ge2$ and $2k<n\le3k$. A $k$-page drawing of $K_n$ has $Z_k(n)$ crossings if and only if every page contains $n-3$ diagonals that do not cross each other, and every other diagonal on this page crosses exactly one diagonal on this page.
\end{proposition}
\begin{proof}
Let $G$ be the graph formed by the $e$ diagonals on one page, and let $T$ be a largest set of diagonals in $G$ that do not cross each other. Every other diagonal in $G$ crosses at least one diagonal in~$T$. So $\cre(G)\ge e-|T|\ge e-(n-3)$, and there is equality if and only if $|T|=n-3$ and every other diagonal in $G$ crosses exactly one diagonal in~$G$. The sum of the numbers $e-(n-3)$ over all pages is $\frac12n(n-3)-k(n-3)=\frac12(n-3)(n-2k)$. This is $Z_k(n)$, because in the sum for $Z_k(n)$ in Section~\ref{lower} only the summand for $j=2$ is not~$0$.
\end{proof}

The $n-3$ diagonals form a triangulation of the polygon, and it can look different on every page. For $k=4$ and $n=9$ there are $885$ optimal drawings if we fix the vertices and count as in Theorem~\ref{twopages}(b), and $51$ up to equivalence.

\subsection{The number of drawings on three pages}\label{sec:three}
For three pages we can also count the optimal drawings. If $3$ divides $n\ge9$, then there are only $\frac n3$ of them, and they are all equivalent, see Section~\ref{sec:unique}. For the other $n\ge7$ there are many more.

\begin{theorem}[Three pages]\label{threepages}
Let $n=3m+s\ge7$ with $s\in\{1,2\}$. Let $N=a_n-(2m+13)2^{m-2}$ if $s=1$ and $N=a_n-(5m+17)2^{m-2}$ if $s=2$, where $a_n=3\cdot2^{(n-1)/2}$ if $n$ is odd and $a_n=17\cdot2^{(n-6)/2}$ if $n$ is even.
\begin{enumerate}
\item[\textup{(a)}] If we fix the vertices and count as in Theorem~\ref{twopages}(b), then there are exactly $nN$ $3$-page drawings of $K_n$ with $Z_3(n)$ crossings.
\item[\textup{(b)}] Up to equivalence there are exactly $\frac12(N+N')$, where $N'=2^{\lfloor(m-1)/2\rfloor}$ if $n$ is odd and $N'=\frac12\bigl(3\cdot2^{\lfloor n/4\rfloor}+4\cdot2^{\lfloor(n-2)/4\rfloor}-(9-s)2^{\lfloor m/2\rfloor}\bigr)$ if $n$ is even.
\end{enumerate}
\end{theorem}

For small $n$ we get the following numbers.
\begin{center}\small\renewcommand{\arraystretch}{1.15}
\begin{tabular}{l|rrrrrrrrrr}
$n$&7&8&10&11&13&14&16&17&19&20\\\hline
number of drawings&49&56&300&352&1404&1736&5760&7344&21\,584&28\,480\\
up to equivalence&4&5&18&17&55&69&192&218&570&738
\end{tabular}
\end{center}
Theorem~\ref{more}(b) only covers $n\ge9$ here. For $n=7$ and $n=8$ we have found all drawings with $Z_3(7)=2$ and $Z_3(8)=5$ crossings by a complete computer search, which is part of the formal proof, and their numbers are those in the table. So in the following proof we assume that $n\ge10$.

\begin{proof}[Proof of \textup{(a)}]
The proof has three parts. First we describe the sorted optimal drawings by triples of sets of diagonals and count these triples. Then we show that for $s=2$ there are no other optimal drawings. Finally we show that for $s=1$ every other optimal drawing comes from exactly one sorted drawing by one move, and that there are $nm2^{m-2}$ of them.

Let $\delta=m+s-1$. First we count the \emph{sorted drawings}. As in the proof of Theorem~\ref{more}(c), we choose for each page the first class with a diagonal on it. So the drawing determines these classes. They are $c-\delta$, $c$ and $c+\delta$ for some~$c$, since two of the three intervals have $\delta-1$ classes. Let $A$, $B$ and $C$ be the pages that begin with these classes, and let $E_j$ be the set of diagonals of class~$j$. Let $X=A\cap E_c$, and let $Y=C\cap E_{c+\delta}$, $W=C\cap E_{c-\delta}$ if $s=1$, and $Y=A\cap E_{c-\delta}$, $W=B\cap E_{c+\delta}$ if $s=2$. By Theorem~\ref{more}(c), no diagonal in $Y$ crosses one in $X\cup W$, no diagonal in $W$ crosses one in $E_c\setminus X$, and $Y\ne\emptyset$. Conversely, all such triples $(X,Y,W)$ occur, because every diagonal in $Y$ crosses diagonals of both other classes.

We write the diagonals as pairs $(a,b)$ with $a+b\in\{c-\delta,c,c+\delta\}$. Diagonals of the classes $c$ and $c\pm\delta$ with the lengths $x$ and $y$ cross if and only if $|x-y|<\delta<x+y<2n-\delta$. If the lengths of diagonals of the classes $c-\delta$ and $c+\delta$ differ by less than~$2\delta$, then they cross each other or a common diagonal of class~$c$. (If they do not cross each other, then the sum of the two lengths is at most $2\delta$ or at least $2n-2\delta$. In the first case, both of them cross the diagonal of class $c$ with the length $\delta+y-2$, where $y$ is the smaller one of the two lengths. The second case is symmetric.) So lengths in $Y$ and in $W$ differ by at least~$2\delta$. A diagonal is \emph{low} if its length is at most $\delta$, \emph{high} if it is at least $n-\delta$, and \emph{middle} otherwise. All three classes have the same numbers $\alpha$ of low and $\beta$ of high diagonals, and $\alpha+\beta=\delta-1$. The $i$th shortest low diagonal of class $c\pm\delta$ crosses the $i$ longest low ones of class~$c$ and no high ones, and similarly for high diagonals. Middle diagonals of different classes cross.

Suppose first that $Y\cup W$ contains no middle diagonals. Let its longest low diagonal be the $i$th shortest one of its class, with $i=0$ if there is none, let its shortest high diagonal be the $j$th longest one, and let $t_{ij}$ be the number of middle diagonals of class $c$ that cross neither of them. For $i\ge1$ there are $2^{i-1}$ such sets of low diagonals, and $X$ can contain any of the $\alpha-i$ low diagonals of class $c$ that they do not cross. So for given $i$ and~$j$ there are $\varepsilon_i\varepsilon_j2^{\delta-3+t_{ij}}$ triples with $W=\emptyset$, where $\varepsilon_0=2$ and $\varepsilon_i=1$ for $i\ge1$. (For $i=j=0$ this includes the triples with $Y=\emptyset$, which we subtract below.) If $W\ne\emptyset$, then one of the sets $Y$ and $W$ contains the low diagonals and the other one the high ones. So there are twice as many triples with $W\ne\emptyset$ if $i,j,t_{ij}\ge1$, and otherwise none, because $t_{ij}\ge1$ if and only if the lengths in $Y$ and in $W$ differ by at least~$2\delta$. If $Y\cup W$ contains a middle diagonal, then $W=\emptyset$ and $X$ contains none, and we can exchange $X$ and~$Y$. With the corresponding numbers $t'_{ij}$ we get
\[
2^{\delta-3}\Bigl(\,\sum_{i=0}^\alpha\sum_{j=0}^\beta\varepsilon_i\varepsilon_j\bigl(2^{t_{ij}}+2^{t'_{ij}}-1\bigr)-4\cdot2^{t_{00}}+2\!\sum_{i,j,t_{ij}\ge1}\!2^{t_{ij}}\Bigr)
\]
triples for the class~$c$, because $Y\ne\emptyset$ and the pairs without middle diagonals in $X$ and $Y$ are counted twice. Here $t_{ij}=\max\{0,t_{00}-\mu_i-\nu_j\}$, where $\mu_0=0$ and, for $i\ge1$, $\mu_i$ is $i-1$ or $i$ if the shortest low length in the classes $c\pm\delta$ is $2$ or~$3$, and similarly for $\nu_j$ and~$t'_{ij}$.

To evaluate this number, let $h=\lfloor\frac\delta2\rfloor$. If $n$ is odd, then $\delta=2h$, and we may assume that $c$ is even, because we can replace $c$ by~$c+n$. Then $\alpha=h$, $\beta=h-1$ and $t'_{ij}=t_{ij}$ with $t_{00}=h+1-s$, and for $i,j\ge1$ we have $\mu_i=i-1$ and $\nu_j=j$. If $n$ is even, then $\delta=2h+1$ and $\alpha=\beta=h$. If $c$ is even, too, then $t_{00}=h+2-s$, $\mu_i=i$ and $\nu_j=j$, and the corresponding numbers for $t'_{ij}$ are $h+1-s$, $i-1$ and~$j-1$. If $c$ is odd, then $t_{ij}$ and $t'_{ij}$ change places. So we only have to add geometric series, and we get the following values, for even $n$ on average over all~$c$.
\begin{center}\small\renewcommand{\arraystretch}{1.15}
\begin{tabular}{l|cccc}
&$n$ odd, $s=1$&$n$ odd, $s=2$&$n$ even, $s=1$&$n$ even, $s=2$\\\hline
first double sum&$24\cdot2^h-8h-22$&$12\cdot2^h-6h-12$&$34\cdot2^h-8h-26$&$17\cdot2^h-6h-15$\\
the other two terms&$-4h-4$&$-4h$&$-4h-6$&$-4h-2$
\end{tabular}
\end{center}
So on average over all $c$ there are $a_n-(3m+13)2^{m-2}$ triples if $s=1$ and $a_n-(5m+17)2^{m-2}$ if $s=2$. The number of sorted drawings is $n$ times this average.

Now we count the \emph{other drawings}. By the proof of Theorem~\ref{more}(b), they become sorted if we move all short diagonals $\{v-1,v+1\}$ that lie neither on the page of $\{v-2,v+1\}$ nor on that of $\{v-1,v+2\}$. Let $\{v-1,v+1\}$ be the last one, and $H$ its page before the move. Then the classes $2v-1$, $2v$ and $2v+1$ do not lie between the two chosen classes next to~$H$. The vertex $v$ has one diagonal in every other class, and by~\eqref{pole} at most $m-1$ diagonals on $H$ and at least $m-1$ on both other pages. So there are only $m-1$ classes between these two, and the diagonals $g$, $z$, $g'$ of the classes $c+\delta$, $c$, $c-\delta$ at $v$ do not lie on~$H$.

If $s=2$, then $H=C$, $g\in W$ and $g'\in Y$. Since the classes $2v-1$, $2v$ and $2v+1$ do not lie between $c+\delta$ and $c-\delta+n$, we have $2v\equiv c+u$ modulo~$n$ with $|u|\le\delta-1$. So $g$ and $g'$ have the lengths $\delta-u$ and $\delta+u$, or $n-\delta+u$ and $n-\delta-u$. They differ by $2|u|<2\delta$, which is impossible. (If $g$ or $g'$ does not exist, then $|u|=\delta-1$, and we take $\{v-1,v+2\}$ or $\{v-2,v+1\}$ instead. It has the length $3$ or $n-3$, and the difference is $2\delta-4$.) So all optimal drawings are sorted. 

If $s=1$, then $H$ is $A$ or~$B$. We choose the integer $c$ such that $2v=c+m+y$ with $0\le y<n$. For $y\le m+1$, the diagonals $g$, $z$, $g'$ have the lengths $y$, $m+y$, $2m+y$, as far as they exist. Modulo~$n$, the diagonals on $A$, $B$ and $C$ belong to the $m+1$ classes from $c-m$ to~$c$, the $m+1$ classes from $c$ to $c+m$ and the $m+2$ classes from $c+m$ to $c+2m+1$, and $v$ has no diagonals in the classes $2v-1$, $2v$ and~$2v+1$. If $y\ge m+2$, then these three classes belong to $A$ or~$B$, and since none of them lies between the two chosen classes next to~$H$, $v$ has at most $m-2$ diagonals on the other one of these two pages, which is impossible. If $1\le y\le m$, then $v$ has at most $m-1$ diagonals in the $m+2$ classes that belong to~$C$, and so all of them lie on~$C$. This means that $g\in Y$ if $y\ge2$, and $g'\in W$ if $y\le m-1$. If $y=0$, then $2v-1$ lies between $c$ and $c+m$, and so $H=A$ and $g'\in W$. If $y=m+1$, then $2v+1$ lies between $c-m$ and $c$ modulo~$n$, and so $H=B$ and $g\in Y$. The cases $y\le1$ are impossible, because $Y\ne\emptyset$, but no length differs from the length $2m+y$ of $g'$ by at least~$2m$. If $y=m$, then $H=B$, because for $H=A$ the set $W$ would contain $\{v-1,v+2\}$, and this diagonal has the length $3m-2$, but $g\in Y$ has the length~$m$. Finally, $z$ does not lie on~$H$. So we have $2\le y\le m+1$, $g\in Y$, $g'\in W$ if $y\le m-1$, $z\in X$ if $y\ge m$, and $H=B$ if and only if $z\in X$.

Conversely, in a sorted drawing with these properties, $v$ has $m-1$ diagonals on $H$ and on the page of $\{v-1,v+1\}$, and we can move this diagonal to~$H$. For given $v$ and $y$ there are $2^{m-2}$ such drawings: $g$ is the longest diagonal in~$Y$. For $y\le m-1$, $g'$ is the shortest one in~$W$ and $t_{ij}=1$. For $y\ge m$, $W=\emptyset$ and $z$ is the shortest one in~$X$, and together there are $m$ diagonals of class $c+m$ that are not longer than $g$ and of class $c$ that are not shorter than~$z$. So we get $nm2^{m-2}$ drawings, different ones for the same~$v$, since only two pages have $m-1$ diagonals at~$v$.

Finally, we never move another diagonal $\{w-1,w+1\}$ directly before $\{v-1,v+1\}$. For $w\ne v\pm1$, both vertices would have these properties for the same sorted drawing, but the longest diagonal in $Y$ determines~$v$. (If we had to take $c+n$ instead of $c$ for~$w$, then the diagonal in $Y$ at $w$ would have at least the length $n-(m+1)=2m$ with respect to~$c$, but all lengths in $Y$ are at most $y\le m+1$.) For $w=v\pm1$, a page other than~$H$ has at most $m-2$ diagonals at $w$ as long as $\{v-1,v+1\}$ lies on~$H$: this page is $A$ if $w=v+1$ and $y\ge m$, and otherwise~$C$. To see this, note that every class contains at most one diagonal at~$w$, and the classes $2w-1$, $2w$ and $2w+1$ contain none. If $w=v+1$ and $y\ge m$, then these three classes are among the $m+1$ classes of~$A$, and $m-2$ classes are left. Otherwise at least two of them are among the $m+2$ classes of~$C$. The class $2v$ belongs to $C$, too, but its diagonal at $w$ is $\{v-1,v+1\}$, which lies on~$H$. So at most $m-1$ classes are left, and exactly $m-1$ only if $y=2$ and $w=v-1$, or $y=m-1$ and $w=v+1$. In the first case the diagonal of class $c-m$ at $w$ does not lie on~$C$, because it is shorter than~$g'$. In the second case the diagonal of class $c+m$ at $w$ does not lie on~$C$, because it is longer than~$g$. By~\eqref{pole}, $\{w-1,w+1\}$ has to stay on this page.
\end{proof}

\begin{proof}[Proof of \textup{(b)}]
By Burnside's lemma, it is enough to show that there are exactly $nN'$ pairs of a drawing in~(a) and a rotation or reflection, but not the identity, that maps it to itself. A drawing that is not sorted determines $v$ and~$H$, so only the reflection that fixes~$v$ could map it to itself. It would map every page to itself, because the other two pages have $m-1$ and $m$ diagonals at~$v$, but it reverses the cyclic order of the pages at~$v$. So we only consider sorted drawings.

A rotation has to map class~$c$ to itself. So $n$ is even and it is the half turn, which replaces the length $l$ by $n-l$ in every class. Hence $W=\emptyset$, because otherwise $Y$ and $W$ would both contain lengths of at most $\frac n2<2\delta$. We choose the lengths up to~$\frac n2$ in $X$ and~$Y$. Only these diagonals must not cross each other, because for $x,y\le\frac n2$ the diagonals with the lengths $n-x$ and $y$ can only cross if the ones with the lengths $x$ and $y$ cross, too. So we count as in~(a), now without high diagonals and with $\lfloor\frac n4\rfloor-h$ and $\lfloor\frac{n-2}4\rfloor-h$ middle diagonals in two consecutive classes. For two consecutive classes~$c$ we get $2\cdot2^{\lfloor n/4\rfloor}+3\cdot2^{\lfloor(n-2)/4\rfloor}-(7-s)2^h$ drawings.

The reflection $x\mapsto r-x$ reverses the cyclic order of the pages. So if it maps a divided class to itself, then it exchanges the two pages of this class. In particular, class~$r$ is not divided, because each of its diagonals is mapped to itself. If $W\ne\emptyset$, then the classes $c-\delta$, $c$ and $c+\delta$ are divided, and otherwise at most class~$c$ and the class of~$Y$.

If $n$ is odd, then only class~$r$ is mapped to itself, so zero or two classes are divided. In the first case there is one drawing for every~$c$. In the second case $W=\emptyset$, and since $\delta=2h$, we can take $r=c\pm h$. Then the reflection exchanges the classes $c$ and $c\pm\delta$ without changing the lengths, and so $X$ and~$Y$ contain the same lengths. This is possible if and only if all of them are at most~$h$ or at least~$n-h$, and there are $h-1$ such lengths in each class. So for every~$c$ we have $1+(2^{h-1}-1)=N'$ drawings, each with one reflection.

If $n$ is even, then $\delta$ is odd, but the reflection does not change the parity of a class. So it cannot exchange class~$c$ and the class of~$Y$, and it cannot map $n-2\delta$ consecutive classes to themselves. Hence one or three classes are divided, and the middle one is class $r+\frac n2$, where the length $l$ is replaced by $n-l$. So this class does not contain the length~$\frac n2$, and each of its two pages contains one length of each of the $\lfloor\frac{n-2}4\rfloor$ pairs $l$,~$n-l$. If no other class is divided, this gives $2^{\lfloor(n-2)/4\rfloor}$ drawings. Otherwise the middle class is~$c$, and $W$ consists of the lengths $n-l$ with $l$ in~$Y$. So all lengths in~$Y$ are at most $\frac n2-\delta$, or all are at least $\frac n2+\delta$. In the first case, let the longest one be~$y$ and the $i$th shortest one of its class. Then $X$ does not contain the $y-1$ lengths between $\delta-y$ and $\delta+y$, and there are $2^{i-1}\cdot2^{\lfloor(n-2)/4\rfloor-y+1}$ drawings. Both cases together give $2^{\lfloor n/4\rfloor}-2^{h+1}$. Together with the half turn we have $3\cdot2^{\lfloor n/4\rfloor}+4\cdot2^{\lfloor(n-2)/4\rfloor}-(9-s)2^h=2N'$ pairs for two consecutive classes~$c$.
\end{proof}

\subsection{The number of drawings on \texorpdfstring{$k$}{k} pages}\label{sec:growth}
For $k\ge4$ we do not know a formula for the number of optimal drawings, but for fixed~$k$ we can determine its order of magnitude.

\begin{theorem}[Growth]\label{growth}
For every $k\ge3$ there are numbers $c,C>0$ such that the following holds for all $n>2k$. Let $r$ be the distance from $n$ to the nearest multiple of~$k$, and let $N$ be the number of $k$-page drawings of $K_n$ with $Z_k(n)$ crossings, if we fix the vertices and count as in Theorem~\ref{twopages}(b). Then
\[
c\,n\,2^{rn/2}\le N\le C\,n\,2^{rn/2}.
\]
\end{theorem}

The factor $n$ comes from the rotations: up to equivalence, the order of magnitude is $2^{rn/2}$, because for $n\ge3k$ at most $4k$ rotations and reflections map an optimal drawing to itself up to the order of the pages. To see this, let $P$ be the numbering of a sorted drawing that we reach by the moves in Theorem~\ref{more}(b). By Theorem~\ref{more}(a), $P(a,a+3)$ increases by $0$ or~$1$ from $a$ to $a+1$, and it increases by $2k$ in one turn. So there are exactly $2k$ vertices $a$ for which $\{a,a+3\}$ and $\{a+1,a+4\}$ lie on different pages. The moves do not change the pages of these diagonals. A rotation that maps the drawing to itself permutes these $2k$ vertices, and it has no fixed point if it is not the identity. So there are at most $2k$ such rotations. The product of two such reflections is such a rotation, and hence there are also at most $2k$ such reflections.

For $k=2$ and odd~$n$, the number of drawings with fixed vertices in Theorem~\ref{twopages}(b) has the order of magnitude $n^2\,2^{n/2}$. For $k=4$ and $n=13,14,15$ there are $3367$, $73\,990$ and $4530$ drawings, and $135$, $2684$ and $152$ up to equivalence (computer search, \file{checks/check\_four\_pages.py}).

\begin{proof}
If $k$ divides $n$, then $r=0$ and $N=\frac nk$ by Theorem~\ref{optimal}(a). Otherwise let $n=km+s$ with $1\le s\le k-1$. So $m=\lfloor\frac{n-1}k\rfloor$ and $r=\min\{s,k-s\}$. We may assume that $n$ is large. The constants in $O(\cdot)$ depend only on~$k$.

\emph{Lower bound.} We order the blocks in Section~\ref{upper} such that each of $r$ pages with $m+1$ classes is directly followed by a page with $m$ classes, and we begin with any of the $n$ classes. By the proof of Theorem~\ref{optimal}(b) we can divide the last class of each of these $r$ pages arbitrarily between this page and the next one. Every class has at least $\frac{n-4}2$ diagonals. So there are at least $(2^{(n-4)/2}-2)^r$ ways to divide all $r$ classes into non-empty parts. These drawings are different, even up to the order of the pages, because every page keeps a whole class. A drawing determines its $r$ divided classes, so we get it for at most $r$ choices of the first class. Hence $N\ge\frac nr(2^{(n-4)/2}-2)^r$.

\emph{Upper bound, long diagonals.} We start with any drawing with $Z_k(n)$ crossings. The moves in Theorem~\ref{more}(b) lead to a sorted drawing and do not change the pages of the long diagonals. Let $P$ be its numbering, with $P(0,3)=0$. Since $P(b,a+n)=P(a,b)+k$, we only need the numbers for the lengths $3,\dots,\lfloor\frac n2\rfloor$. Let $x$ and $y$ be diagonals of the classes $c$ and $c+d$ with $d\in\{m,m+1\}$. If their lengths differ by less than~$m$ and have a sum between $m+2$ and~$n$, then $x$ and $y$ cross, and by Theorem~\ref{more}(a) we get
\begin{equation}\label{shift}
P(y)\le P(x)+1\ \text{ if }d=m,\qquad\text{and}\qquad P(y)\ge P(x)+1\ \text{ if }d=m+1 .
\end{equation}

Let $\lambda\ge m-1$, and let $J$ be an interval of lengths that satisfy these conditions together with $\lambda$ and~$\lambda+1$. Suppose that we know the numbers for the lengths $\lambda$ and~$\lambda+1$. Let $c_i$ be the first class in which one of these diagonals has at least the number~$i$, and let $e_i=c_{i+1}-m-1$. The numbers do not decrease if the class increases. So \eqref{shift} with a diagonal $y$ of length $\lambda$ or $\lambda+1$ shows that a diagonal of class~$c$ with a length in~$J$ satisfies $P<i$ if $c<e_i$, and $P\ge i$ if $c>e_i$. In the same way we get $c_{i+1}-c_i\in\{m,m+1\}$. Now let $A_i$ be the set of the diagonals of class $e_i$ with a length in $J$ and with $P\ge i$. For $2k$ consecutive~$i$, these sets determine the numbers of all diagonals with lengths in~$J$. We call $i$ \emph{free} if $A_i$ contains some, but not all diagonals of class $e_i$ with lengths in~$J$. Then \eqref{shift} with one of them in $A_i$ and one outside shows that $c_{i-1}=e_i-m$, and so exactly one of the differences $c_i-c_{i-1}$ and $c_{i+1}-c_i$ is $m+1$. Since $c_{i+2k}=c_i+2n$, exactly $2s$ of $2k$ consecutive differences are $m+1$, and $2(k-s)$ are~$m$. Hence there are $2r$ pairs $\{i,i+1\}$ such that every free $i$ belongs to one of them. We show that for every pair there are $O(2^{|J|/2})$ possibilities for $(A_i,A_{i+1})$. Then there are $O(2^{r|J|})$ possibilities for the numbers of the diagonals with lengths in~$J$.

If $A_i$ contains exactly one of two diagonals of the lengths $l$ and $l+2$, and $A_{i+1}$ exactly one of two diagonals of the lengths $l'$ and $l'+2$, then by~\eqref{shift} not all four pairs of them cross. So
\begin{equation}\label{change}
l+l'\le m+1\qquad\text{or}\qquad|l-l'|\ge m-2 .
\end{equation}
First let $\lambda=m-1$ and $J=\{3,\dots,\beta\}$ with $\beta=\min\{2m-4,\lfloor\frac n2\rfloor\}$. Here $\lambda$ and $\lambda+1$ belong to~$J$, so we do not know their numbers in advance. But we only used the classes~$c_i$, and there are $O(n)$ possibilities for them, because $P(0,3)=0$ and $c_{i+1}-c_i\in\{m,m+1\}$. If $i$ or $i+1$ is not free, then there are $O(2^{\beta/2})$ possibilities for $(A_i,A_{i+1})$. Otherwise let $t$ be the smaller one of the largest numbers $l$ and $l'$ as above. Then $t\le m$ by~\eqref{change}, and one of the two sets is determined by its diagonals of lengths up to $t+2$, and the other one by its diagonals of lengths up to $m+3-t$ and from $m+t$ on. These are at most $\frac{\beta-t}2+O(1)$ diagonals if $t\le\beta-m$, and $\frac m2+O(1)$ otherwise. Since $\beta\ge\frac32m$ for $k\ge3$ and $m\ge8$, summation over $t$ gives $O(2^{\beta/2}+m\,2^{m/2})=O(2^{\beta/2})$ possibilities. Now we take the next $m-2$ lengths for~$J$, or fewer at the end, and the two largest lengths before them for $\lambda$ and $\lambda+1$. Then \eqref{change} is impossible, so $i$ and $i+1$ are not both free, and there are $O(2^{|J|/2})$ possibilities for $(A_i,A_{i+1})$. After $O(1)$ steps of this kind we reach the length $\lfloor\frac n2\rfloor$. In total, there are $O(n\,2^{rn/2})$ possibilities for the numbers of the long diagonals.

\emph{Upper bound, short diagonals.} It remains to show that for given numbers of the long diagonals there are only $O(1)$ drawings. If $\{v-1,v+1\}$ does not lie on the page of $\{v-2,v+1\}$, then $P(v-2,v+1)\ne P(v-1,v+2)$, or by the proof of Theorem~\ref{more}(b) there is a number~$j$ that belongs to exactly $m-1$ long diagonals at~$v$, namely to $(v,w),\dots,(v,w+m-2)$ for some~$w$. The first case occurs for at most $2k$ vertices, because $P(v-2,v+1)$ increases by $2k$ in one turn. In the second case let $v'>v$ be another such vertex with the same $j$ and with the diagonals $(v',w'),\dots,(v',w'+m-2)$, and suppose that the lengths $w-v$ and $w'-v'$ differ by at most $m-4$. Then $(v',w'-1)$ or $(v,w+m-1)$ is long. Hence $w'\le w$, because otherwise $P(v,w)\le P(v',w'-1)<j$ or $j<P(v,w+m-1)\le P(v',w'+m-2)$. So $v'<w-1$ and $w<w'+m-2$, and we can use Theorem~\ref{more}(a) for two pairs of crossing diagonals: $(v,w)$ and $(v',w'+m-2)$ have the same number, and this gives $v'+w'\le v+w+2$. The numbers of the long diagonals $(v,w-1)$ and $(v',w'+m-1)$ are smaller and larger than~$j$, and this gives $v'+w'>v+w$. So for every $j$ there are at most three such vertices with $w-v$ in an interval of $m-3$ integers. There are $O(1)$ such intervals and, for one turn, $O(1)$ numbers~$j$.
\end{proof}

\subsection{Few crossings on every edge}\label{sec:local}
So far we have counted all crossings of a drawing. Now we consider the crossings on every single edge: how many pages are necessary for $K_n$ if every edge may be crossed at most $q$ times? For $q=0$ this number is the book thickness of~$K_n$, which is $\lceil\frac n2\rceil$ for $n\ge4$~\cite{BeK}. For $q\ge1$ it was studied by Aichholzer et al.~\cite{AOO}, in the language of geometric graphs: the edges of a complete graph with vertices in convex position are partitioned into $q$-planar subgraphs. For $q=1$ they showed that the number is $\lceil\frac n3\rceil$ if $n\ge5$ \cite[Proposition~19]{AOO}. Bekos et al.~\cite{Bek} call it the \emph{$q$-defective stack number} of~$K_n$. They ask the same question for nested edges (see Theorem~\ref{degree}(d)) instead of crossing edges: the vertices lie on a line, the edges are divided into $k$ sets, and every edge may be nested with at most $q$ edges of its own set. The smallest possible $k$ is the \emph{$q$-defective queue number} of~$K_n$.

There are simple examples in both cases. Let $\ell$ be the largest integer with $\ell(\ell+1)\le2q$. If a page consists of at most $\ell+2$ consecutive classes as in Section~\ref{upper}, then every edge is crossed at most $0+1+\dots+\ell=\frac12\ell(\ell+1)$ times. So $\lceil n/(\ell+2)\rceil$ pages are enough \cite[Theorem~20]{AOO}, \cite[Theorem~26 in the arXiv version]{Bek}. If a set consists of all edges $ab$ for at most $\ell+2$ consecutive values of $b-a>0$, then every edge is nested with at most $\frac12\ell(\ell+1)$ edges of this set. So $\lceil(n-1)/(\ell+2)\rceil$ sets are enough \cite[Theorem~21 in the arXiv version]{Bek}. If $q$ is large, but small compared with~$n^2$, then both numbers are about $n/\sqrt{2q}$.

In the other direction, let $q\ge1$. Then at least $(n-1)/(4.93\sqrt q)$ pages \cite[Theorem~20]{AOO}, at least $\lceil n/(2q+2)\rceil$ pages \cite[Theorem~26 in the arXiv version]{Bek}, and at least $\lceil(n-1)/(q+2)\rceil$ sets \cite[Theorem~20 in the arXiv version]{Bek} are necessary. For $q=1$ the last bound is the exact number \cite[Corollary~22 in the arXiv version]{Bek}. For pages and large~$q$, a better bound follows from a theorem of Pfister: every page has at most $(\sqrt2+o(1))\sqrt q\,n$ diagonals for $q\to\infty$ \cite[Theorem~10]{Pf}, and so at least about $\frac12n/\sqrt{2q}$ pages are necessary, half of the upper bound. Aichholzer et al.\ asked whether the upper bound is best possible up to lower-order terms \cite[Question~22]{AOO}, and to close the gaps for $q\ge2$ is one of the open problems in~\cite{Bek}. The following theorem shows that the examples are asymptotically optimal if $q$ is one of the numbers $\frac12\ell(\ell+1)$, that is, $q\in\{0,1,3,6,10,\dots\}$, and also if $q$ is large, but small compared with~$n^2$.

\begin{theorem}[Few crossings on every edge]\label{local}
Let $n\ge3$, and let $K_n$ be drawn on $k$ pages such that every edge is crossed at most $q$ times.
\begin{enumerate}
\item[\textup{(a)}] We have $4Z_k(n)\le q\,n(n-3)$.
\item[\textup{(b)}] For all positive integers $s$, $t$ and $L$ with $2s^2L\le n$ we have
\[
\bigl(s^2+(s-1)^2\bigr)L^2\ \le\ k\,\bigl(c\,(L+1)+2q\bigr)\qquad\text{with}\quad c=\frac{t+3}2+\frac qt .
\]
\item[\textup{(c)}] The inequality in~\textup{(b)} also holds if, instead of this, the vertices of $K_n$ lie on a line and its edges are divided into $k$ sets such that every edge is nested with at most $q$ edges of its own set.
\item[\textup{(d)}] Let $q=\frac12\ell(\ell+1)$ with an integer $\ell\ge0$, and let $\varepsilon>0$. If $n$ is large enough, then $k\ge(1-\varepsilon)\,\frac n{\ell+2}$, in the situation of~\textup{(b)} and in that of~\textup{(c)}.
\end{enumerate}
\end{theorem}

Together with the examples, (d) says that for every fixed $\ell$ the smallest possible $k$ is $\bigl(\frac1{\ell+2}+o(1)\bigr)\,n$, for pages on which every edge is crossed at most $\frac12\ell(\ell+1)$ times, and for sets in which every edge is nested with at most $\frac12\ell(\ell+1)$ others. For pages, this answers the question of Aichholzer et al.\ for these numbers of crossings.

Part~(d) follows from (b) and~(c), and these also give lower bounds for all other numbers~$q$. Let $s\ge1$, and let $L=\lfloor n/(2s^2)\rfloor\ge1$. Since $2s^2(L+1)>n$, we get
\begin{equation}\label{limit}
k\ \ge\ \frac{2(s-1)^2L^2}{c\,(L+1)+2q}\ \ge\ \Bigl(1-\frac1s\Bigr)^2\Bigl(1-\frac1{L+1}\Bigr)^2\,\frac n{c+2q/(L+1)} .
\end{equation}
Let $n\to\infty$ and $q/n^2\to0$. For $s=\lceil(n/\sqrt{q+1})^{1/4}\rceil$ we have $s\to\infty$, $L\to\infty$ and $\sqrt q/L\to0$, and since $c>\sqrt{2q}$, the right-hand side of~\eqref{limit} is $(1-o(1))\,\frac nc$. Now let $\ell$ again be the largest integer with $\ell(\ell+1)\le2q$, and let $t=\ell+1$. Then $\ell+2\le c<\ell+3$, as after Proposition~\ref{layer}, and about $\frac n{\ell+2}$ pages or sets are enough. For $q\to\infty$ it follows that the smallest possible $k$ is $(1+o(1))\,n/\sqrt{2q}$ in both cases. In other words, if $k\to\infty$ and $\frac nk\to\infty$, then in every drawing of $K_n$ on $k$ pages some edge is crossed at least $(\frac12-o(1))\,n^2/k^2$ times, and this is best possible. (The smallest possible value of the largest number of crossings on an edge is called the \emph{local $k$-page crossing number}. It was first formally introduced by Sripimonwan~\cite{Sri}; for earlier work on such drawings see~\cite{Sch}.) In a drawing with only $Z_k(n)$ crossings, the average number of crossings on an edge is about $\frac13n^2/k^2$.

If $q$ is fixed and not of the form $\frac12\ell(\ell+1)$, then the upper bound is asymptotically at most $\frac c{\ell+2}\le1+\frac\ell{(\ell+1)(\ell+2)}$ times the lower bound. For $q=2$, $4$ and~$5$ there are better lower bounds, because the largest numbers of edges of two-layer $q$-planar graphs with $n$ vertices are known. Up to additive constants they are $\frac53n$, $2n$ and $\frac94n$ \cite[Theorems~2 and~5 to~8 in the arXiv version]{ADFS}. If we use these numbers in the following proof instead of Proposition~\ref{layer}(b), we get $k\ge(1-o(1))\,\gamma n$ with $\gamma=\frac3{10}$, $\frac14$ and $\frac29$, respectively, in both cases. So for every fixed~$q$ the upper bound is asymptotically at most $\frac{23}{20}$ times the lower bound, and for $q=4$ the smallest possible $k$ is $(\frac14+o(1))\,n$, as for $q=3$. Aichholzer et al.\ also asked whether one can do better than $\lceil\frac n{\ell+2}\rceil$ pages if $\frac12\ell(\ell+1)<q<\frac12(\ell+1)(\ell+2)$ \cite[after Question~22]{AOO}. For $q=4$ the answer is no, up to lower-order terms, and for the other fixed $q$ of this kind it is not known whether one can save more than lower-order terms. For pages and $q=2$, a lower bound of about $\frac3{10}n$ is already mentioned in \cite[footnote~5]{AOO}, as the result of a computation and without proof. The largest numbers of edges on a page, which are known for $q\le4$ \cite[Theorem~4 in version~3 on arXiv]{AKFLS}, only give $\gamma=\frac14$, $\frac29$ and $\frac15$ for $q=2,3,4$.

For fixed $q\ge1$ and large~$n$, part~(a) is weaker. For $q=3$ and $q=10$, for example, it only gives $k\ge(\frac9{40}-o(1))\,n$ and $k\ge(\frac17-o(1))\,n$. But it has no error terms, and so it is useful for small~$n$: for $n=36$ it shows that at least $9$ pages are necessary for $q=3$ and at least $6$ pages for $q=10$. By the examples, these numbers of pages are enough.

\begin{proof}
(a) An edge between two consecutive vertices of the circle is not crossed. There are $\frac12n(n-3)$ other edges, and every crossing lies on two of them. So there are at most $\frac14q\,n(n-3)$ crossings, and by Theorem~\ref{main} there are at least~$Z_k(n)$.

(b) Let $M=s^2L$. Let $a_1,\dots,a_M$ be the first $M$ vertices on the spine, and let $b_1,\dots,b_M$ be the next $M$ vertices, both in the order on the spine. We divide them into blocks of $L$ consecutive vertices: for $1\le i\le s^2$, the block $A_i$ contains the vertices $a_x$ and the block $B_i$ the vertices $b_x$ with $(i-1)L<x\le iL$. We only consider the edges between $A_i$ and $B_j$ for all pairs $(i,j)$ with $|i-j|<s$. There are $s^2(2s-1)-s(s-1)=s\,(s^2+(s-1)^2)$ such pairs and $L^2$ edges for each of them. So it is enough to show that every page contains at most $s\,\bigl(c\,(L+1)+2q\bigr)$ of these edges.

Let one page be given. Two of its edges $a_xb_y$ and $a_{x'}b_{y'}$ cross if and only if $(x-x')(y-y')>0$. For $0\le j\le s^2$ and $1\le p\le M$ let $E_j(p)$ be the number of edges of the page between the vertices $a_x$ with $x<p$ and the blocks $B_1,\dots,B_j$, and let $p_j$ be the largest~$p$ with $E_j(p)\le q$. Since $E_j(1)=0$, $E_0(p)=0$ and $E_j(p)\le E_{j+1}(p)$, we have $M=p_0\ge p_1\ge\dots\ge p_{s^2}\ge1$. Now let $1\le j\le s^2$. An edge between $B_j$ and a vertex $a_x$ with $x>p_{j-1}$ would cross all edges that are counted in $E_{j-1}(x)$, and these are more than~$q$. So there is no such edge. Moreover, at most $q$ edges between $B_j$ and vertices $a_x$ satisfy $x<p_j$, because $E_j(p_j)\le q$. Let $I_j$ be the set of all integers~$x$ with
\[
p_j\le x\le p_{j-1}\qquad\text{and}\qquad(j-s)L<x\le(j+s-1)L .
\]
The second condition means that $a_x$ belongs to a block $A_i$ with $|i-j|<s$.

If $I_j$ is empty, then either $p_{j-1}\le(j-s)L$, and we count no edges at~$B_j$, or $p_j>(j+s-1)L$. Let $r$ be the largest number~$j$ of the second kind, if there is one. All edges that we count at the blocks $B_1,\dots,B_r$ have an end $a_x$ with $x\le(r+s-1)L<p_r$. So there are at most $E_r(p_r)\le q$ of them.

Now let $J$ be the set of all $j$ for which $I_j$ is not empty. We may assume that $J$ is not empty. If $h<j$ are two numbers in~$J$, then $(j-s)L<p_{j-1}\le p_h\le(h+s-1)L$, and so $j-h\le2s-2$. Hence $J$ has at most $2s-1$ elements. Let $h$ be the smallest and $j$ the largest of them. Then $(j-s)L<x\le(h+s-1)L$ for all $x\in I_i$ with $i\in J$. For $i=j$ the first inequality is part of the definition of~$I_j$, and for $i<j$ we have $x\ge p_i\ge p_{j-1}>(j-s)L$. The second inequality follows in the same way. For larger $i$ the elements of $I_i$ are smaller, except that the smallest element of one set can be the largest element of the next one. So these sets have together at most $(2s-1-(j-h))L+(j-h)$ elements, and
\[
\sum_{i\in J}\bigl(|I_i|+L\bigr)\ \le\ 2sL+(j-h)\ \le\ 2sL+2s-2 .
\]
For $i\in J$, all but at most $q$ of the edges that we count at $B_i$ join $B_i$ and the vertices $a_x$ with $x\in I_i$. If we reverse the order of the vertices in~$B_i$, these edges form a two-layer drawing with the same crossings. The mean value of the two bounds in Proposition~\ref{layer}(b) shows that there are at most $\frac12c\,(|I_i|+L)-c+1<\frac12c\,(|I_i|+L)$ such edges. All together, we count at most $q+(2s-1)\,q+c\,(sL+s-1)$ edges on the page, and this is less than we claimed.

(c) Now let $b_1,\dots,b_M$ be the next $M$ vertices after $a_M$ in the opposite order. So the order on the line is $a_1,\dots,a_M,b_M,\dots,b_1$. Then two edges $a_xb_y$ and $a_{x'}b_{y'}$ are nested if and only if $(x-x')(y-y')>0$, and the proof of (b) works for every set of edges instead of a page. For Proposition~\ref{layer}(b), we draw the edges between $B_i$ and the vertices $a_x$ with $x\in I_i$ on two layers such that two of them cross if and only if they are nested.

(d) For $t=\ell+1$ we have $c=\ell+2$. So (d) follows from (b), (c) and~\eqref{limit}, with the choice of $s$ after~\eqref{limit}.
\end{proof}

The proof of (b) and~(c) only uses the edges $a_xb_y$, so it also works for complete bipartite graphs. For nested edges, Proposition~\ref{layer}(b) even gives a bound for all graphs.

\begin{proposition}[Other graphs]\label{others}
\begin{enumerate}
\item[\textup{(a)}] Let the vertices of $K_{m,m}$ lie on a line such that the vertices of one class come first, followed by those of the other class. Let $\ell\ge0$ be an integer, and let the edges be divided into $k$ sets such that every edge crosses at most $\frac12\ell(\ell+1)$ edges of its own set, or such that every edge is nested with at most $\frac12\ell(\ell+1)$ edges of its own set. Let $\varepsilon>0$. If $m$ is large enough, then $k\ge(1-\varepsilon)\,\frac{2m}{\ell+2}$.
\item[\textup{(b)}] Let $G$ be a graph whose $n\ge2$ vertices lie on a line, and let its edges be divided into $k$ sets such that every edge is nested with at most $q$ edges of its own set. Then for every integer $t\ge1$ the graph $G$ has at most
\[
k\,\bigl(c\,(n-2)+1\bigr)\qquad\text{with}\quad c=\frac{t+3}2+\frac qt
\]
edges.
\item[\textup{(c)}] Let $\ell\ge1$ be an integer and $q=\frac12\ell(\ell+3)$. If the vertices of $K_{m,m}$ lie on a line as in~\textup{(a)}, then its edges can be divided into
\[
\Bigl\lfloor\frac{(2\ell+1)(m-1)}{2q+1}\Bigr\rfloor+1
\]
sets such that every edge crosses at most $q$ edges of its own set.
\end{enumerate}
\end{proposition}

\begin{proof}
(a) Let $M=s^2L\le m$. In the proof of Theorem~\ref{local}(b) and~(c) we now take the last $M$ vertices of the first class as $a_1,\dots,a_M$, and the first $M$ vertices of the second class as $b_1,\dots,b_M$ or, for nested edges, as $b_M,\dots,b_1$. This gives the same inequality for all positive integers $s$, $t$ and $L$ with $2s^2L\le2m$, and (a) follows as in the proof of Theorem~\ref{local}(d), with $2m$ instead of~$n$.

(b) Let one of the $k$ sets be given. We put a copy of every vertex on each of two parallel lines, in the same order, and join the left end of every edge on the first line with its right end on the second line. Then two edges cross if and only if they were nested before. The last vertex is not the left end of an edge, and the first vertex is not a right end. So we can remove one vertex on each line, and by Proposition~\ref{layer}(b) with $a=b=n-1$ there are at most $n-1+(n-2)\bigl(\frac qt+\frac{t+1}2\bigr)=c\,(n-2)+1$ edges in this set.

(c) Let $a_0,\dots,a_{m-1},b_0,\dots,b_{m-1}$ be the order on the line, and let $f(x,y)=\ell x+(\ell+1)y$. We put the edge $a_xb_y$ into the set with the number $\lfloor f(x,y)/(2q+1)\rfloor$. Since $0\le f(x,y)\le(2\ell+1)(m-1)$, this gives the claimed number of sets. Now let $a_xb_y$ be an edge, and let $r$ be the remainder of $f(x,y)$ modulo~$2q+1$. An edge that crosses it is of the form $a_{x+i}b_{y+j}$ or $a_{x-i}b_{y-j}$ with integers $i,j\ge1$, and it is in the same set if and only if $\ell i+(\ell+1)j\le2q-r$ in the first case and $\ell i+(\ell+1)j\le r$ in the second case. Let $j$ be fixed. If $j>\ell$, then there is no such edge, because $\ell+(\ell+1)^2=2q+1$. If $j\le\ell$, then there are at most $\frac1\ell\bigl(2q-(\ell+1)j\bigr)=\ell+3-j-\frac j\ell$ such edges in both cases together. This is clear if at most one of the two cases occurs, since $r$ and $2q-r$ are at most~$2q$. If both occur, we add the two inequalities for the largest values of~$i$. So there are at most $\ell+2-j$ such edges, since $0<\frac j\ell\le1$. So $a_xb_y$ is crossed at most $\sum_{j=1}^\ell(\ell+2-j)=\frac12\ell(\ell+3)=q$ times.
\end{proof}

If we reverse the order of the second class in~(a), then crossing edges become nested edges and vice versa. So the two cases are equivalent, and (c) also holds for nested edges. Bekos et al.\ showed for nested edges that $\lceil\frac{2m-1}{\ell+2}\rceil$ sets are enough if $\frac12\ell(\ell+1)\le q\le\frac12\ell(\ell+3)$ with $\ell\ge1$, and that this is the exact number for $q=1$ \cite[Corollary~23 in the arXiv version]{Bek}. So both statements are also true for crossing edges. For $q=0$, $m$ sets are enough, one for each vertex of the first class. So (a) is asymptotically best possible. But for $q=\frac12\ell(\ell+3)$ with $\ell\ge1$, that is, for $q=2,5,9,14,\dots$, the bound of Bekos et al.\ is not asymptotically best possible, since $\frac{2\ell+1}{2q+1}<\frac2{\ell+2}$ in~(c). For $q=2$, (c) gives about $\frac35m$ sets instead of $\frac23m$, and this is asymptotically best possible: if we use the bound for two-layer $2$-planar graphs from~\cite{ADFS} in the proof of~(a), we see that at least $(\frac35-o(1))\,m$ sets are necessary. (Apart from their ends, the sets in the proof of~(c) are for $q=2$ chains of copies of~$K_{2,3}$, like the graphs with the largest number of edges in \cite[Theorem~2 in the arXiv version]{ADFS}.)

If the vertices of $K_{n,n}$ lie on a line in an arbitrary order, then there is a $K_{m,m}$ as in~(a) with $m=\lceil\frac n2\rceil$ \cite[proof of Theorem~30 in the arXiv version]{Bek}: we go along the line until we have $m$ vertices of one class, and take these and the last $m$ vertices of the other class. So at least $(1-o(1))\,\frac nc$ pages or sets are necessary for $K_{n,n}$ if $n\to\infty$ and $q/n^2\to0$, with the same number $c$ as for~$K_n$.

For $q=\frac12\ell(\ell+1)$ and $t=\ell+1$, the bound in~(b) is $k\,\bigl((\ell+2)(n-2)+1\bigr)$. This is best possible up to a number that depends only on $k$ and~$\ell$. Indeed, the graph with all edges $ab$ for $1\le b-a\le k(\ell+2)$ has $k(\ell+2)\,n-\frac12k(\ell+2)\bigl(k(\ell+2)+1\bigr)$ edges if $n>k(\ell+2)$, and we can divide them into $k$ sets with $\ell+2$ consecutive values of $b-a$ in each set. Bekos et al.\ proved that there are at most $k(q+2)\,n-\frac12k(q+2)\bigl(k(q+2)+1\bigr)$ edges for $n>k(q+2)$, and that this is best possible for $q=1$ \cite[Theorems~4 and~5 in the arXiv version]{Bek}. For fixed $k$ and $q\ge2$, (b) with $t=\ell+1$ is better if $n$ is large. To find the largest number of edges for $k,q>1$ is one of the open problems in~\cite{Bek}. For $q=2$, $4$ and~$5$, the numbers from~\cite{ADFS} that we used above show that there are at most $\frac{10}3kn$, $4kn$ and $\frac92kn$ edges. For $q=2$ this also follows from \cite[Theorem~6 in the arXiv version]{Bek}, where the largest number of edges for $k=1$ is determined. These bounds, too, are best possible up to a number that depends only on~$k$. For $q=4$ this follows from the graph above with $\ell=2$. For $q=2$ and $q=5$ we use two-layer drawings similar to those in~\cite{ADFS}: the $x$-th vertex of the first class and the $y$-th vertex of the second class are joined if $-2\le y-x\le1$ for $q=2$, and if $|y-x|\le2$ for $q=5$, except that we require $y-x\in\{-1,0\}$ if $q=2$ and $x$ is divisible by~$3$, and $|y-x|\le1$ if $q=5$ and $x$ is divisible by~$4$. Then every edge is crossed at most $q$ times. In the $i$-th set, $1\le i\le k$, we now join the $x$-th and the $(y+5i-2)$-th vertex on the line for all these pairs $x,y$ with $y+5i-2\le n$. Two of these edges are nested if and only if the corresponding edges of the two-layer drawing cross. The difference of the two numbers lies between $5i-4$ and~$5i$, so the $k$ sets are disjoint.

\section{Formal proof and further checks}\label{sec:formal}
All theorems and propositions are proved in Lean~4. The lemmas are steps of the written proofs. Several of them have direct counterparts in the formal proof, and some of these are named below; the others need not appear there in the same form. The following parts are not part of the formal proof: the remarks, the paragraph on the limit of the method in Section~\ref{sec:all}, the consequences that are mentioned between the theorems (for example the asymptotic ones and the recurrence in Section~\ref{sec:two}), the constants $\frac{15}8$ and $\frac{15}4$ at the end of the proofs of Theorem~\ref{degree}(b) and~(d), the other statements about equivalent drawings in Section~\ref{sec:optimal}, the numbers for $k=4$ in Sections~\ref{sec:more}, \ref{sec:small} and~\ref{sec:growth}, which come from a computer search, the arguments in Section~\ref{sec:questions}, and the comparisons with earlier work. The formal proof and all programs are available at
\begin{center}
\url{https://github.com/philipphungerlaender-coder/k-page-crossing-number}
\end{center}
and archived at \url{https://doi.org/10.5281/zenodo.25621739}, together with earlier versions of this paper. The project has about 28\,000 lines and does not depend on a library such as Mathlib. The file \file{Challenge.lean} contains only the definitions and the statements of all theorems and propositions. In Theorem~\ref{local}(d) and Proposition~\ref{others}(a) it has the numbers $\frac N{N+1}$ with positive integers $N$ instead of $1-\varepsilon$. It also contains the statement that the minimum $\nu_k(K_n)$ exists, the case $k=2$ of Theorem~\ref{main}, the formula for $\nu_k(K_n)$ as a sum, the statement that Theorem~\ref{one} is sharp for $m$ or $m+1$ consecutive classes of parallel segments, the statement that Theorem~\ref{degree}(a) is sharp up to a number that depends only on $w$, and the following version of the conclusion after Theorem~\ref{optimal}: if $n>2k$, but not $n=5$ and $k=2$, then $k$ divides $n$ if and only if in every $k$-page drawing of $K_n$ with $Z_k(n)$ crossings, parallel diagonals lie on the same page. The tool \texttt{lake comparator} confirms that the project proves exactly these statements and uses only the three standard axioms \texttt{propext}, \texttt{Classical.choice} and \texttt{Quot.sound}. So a reader who trusts Lean only has to compare \file{Challenge.lean} with this paper. The proofs are also accepted by the independent checkers lean4lean, nanoda, con-leche and con-ron. Lemma~\ref{identity} is \texttt{crossing\_identity} in \file{Identity.lean}, the two parts of Lemma~\ref{levels} are \texttt{first\_bound} and \texttt{second\_bound} in \file{Levels.lean}, and Lemma~\ref{tab} is \texttt{hyperbola\_page} in \file{Hyperbola.lean}, for sets $B$ that have the form of a staircase as in Table~\ref{tabstairs}. The inequalities~\eqref{steep} and~\eqref{steepk} are \texttt{Steep.one\_page} and \texttt{Steep.pages} in \file{Steep.lean}, where the steps of~$3$ are replaced by steps of any length. The formal proofs of Theorems~\ref{optimal}(a) and~\ref{twopages}(a) do not use Theorem~\ref{more}, so they are different from the proofs in Section~\ref{sec:more}. In the formal proofs of Theorem~\ref{degree}(b) and~(d), finite sums and a sum of squares replace the integrals and the Fourier series of Section~\ref{sec:interval}. In the formal version of~(b), the ends of the intervals are natural numbers. This is no restriction, because for finitely many intervals only the order of the ends matters. The formal proof of Theorem~\ref{degree}(c) contains a proof of Dirac's theorem.

A Python program, independent of Lean, checks all steps of Section~\ref{sec:one} for every graph with $3$ to $6$ vertices and compares $Z_k(n)$ with an exhaustive search for small $n$ and with the values computed in~\cite{KPS}. It also tests the other theorems, propositions and drawings on small and random examples, and it checks Tables~\ref{tabvalues} and~\ref{tabstairs} and the numbers in the remark on~\cite{AF}. A second program checks Section~\ref{sec:optimal}. For small $n$ and $k$ it lists all optimal drawings of $K_n$, by combining all pages with equality in Theorem~\ref{one}. It compares them with the drawings in Theorem~\ref{twopages} for odd $n\le13$, and for three pages with the drawings in Theorem~\ref{more} and in the proof of Theorem~\ref{threepages} for $n\le14$. It also checks the steps of the proofs. A third, short program checks the steps of the proof of Proposition~\ref{outer}(b), a fourth one checks Theorems~\ref{degree}(d) and~\ref{local}(a)--(c), Proposition~\ref{others}(b) and the main steps of their proofs on small and random examples, and the drawings in Proposition~\ref{others}(c) and in the rest of Section~\ref{sec:local} for small parameters, and a fifth one computes the numbers for $k=4$ in Section~\ref{sec:growth}.

\section{Questions}\label{sec:questions}
\begin{enumerate}
\item Is there a formula for the number of $k$-page drawings of $K_n$ with $Z_k(n)$ crossings if $k\ge4$, $n>2k$ and $k$ does not divide~$n$? For $k=2$ and $k=3$ see Theorems~\ref{twopages}(b) and~\ref{threepages}, and for its order of magnitude see Theorem~\ref{growth}.
\item What is the best constant $c_k$ in the crossing lemma for $k$ pages? For $k=1$ we know that $0.24\le c_1\le0.25$. Is $c_1=\frac14$? By Theorem~\ref{degree}, this is the right constant for almost regular graphs, for interval graphs and for $d$-trees. We conjecture that it is the right constant for all chordal graphs. These are exactly the graphs with a numbering as in Section~\ref{sec:interval}, see the beginning of the proof of Theorem~\ref{degree}(c). For them there is also a question without drawings: if a chordal graph~$G$ has $\kappa$ complete subgraphs with four vertices, then~\eqref{largest} with $Q=Q_i$ gives $\nu_1(G)\ge\kappa+\sum_{uv}\lfloor\frac14(\mu_{uv}-1)^2\rfloor$, where the sum is over all pairs of vertices $u,v$ that are not adjacent, and $\mu_{uv}$ is the number of their common neighbours. Is this lower bound always at least $(\frac14-o(1))\,e^3/n^2$ for $e/n\to\infty$? This would prove the conjecture. For $k=2$ we know that $0.08\le c_2\le\frac5{54}\approx0.0926$. For $k\ge2$ the upper bound in Proposition~\ref{ladder} can probably be improved. There the page of a short edge $ab$ depends on $b-a$. If it depends on $a+b$ instead, numerical experiments for two pages (\file{checks/short\_edges.cpp}) give about $0.091$ instead of~$\frac5{54}$.
\item Do outer $q$-planar graphs with $n$ vertices have at most $(\frac2{\sqrt3}+o(1))\sqrt q\,n$ edges for $q\to\infty$? A heuristic search (\file{checks/outer\_search.cpp}) for $q=8$, $n\in\{24,30\}$ and $q=21$, $n=36$ found at most one edge more than Proposition~\ref{outer}(a). A positive answer would imply $c_1=1/4$: delete the edges of a drawing one by one, always an edge with the largest number of crossings. As long as $e'\ge\sqrt{en}$ edges are left, this number is at least $(\frac34-o(1))\,e'^2/n^2$ for $e/n\to\infty$, and the sum over these $e'$ is $(\frac14-o(1))\,e^3/n^2$. In the same way, an upper bound $(\gamma+o(1))\sqrt q\,n$ gives $c_1\ge1/(3\gamma^2)$. With $\gamma=\frac75$ from Proposition~\ref{outer}(b) we get $c_1\ge0.17$, which is less than the bound in Theorem~\ref{allgraphs}.
\item For $k\ge2$, what is the best constant $\beta_k$ in $\nu_k(K_{a,b})\ge(\beta_k-o(1))\,a^2b^2$ for $a,b\to\infty$? By \cite[Theorem~8(c)]{H} and~\cite{KPS2}, it lies between $\frac{8k+3}{48k^3}$ and $\frac1{4k^2}$. For large $k$ this lower bound is not best possible: there is a number $\delta>0$ such that $\beta_k\ge\frac{1+\delta}{6k^2}$ for all $k\ge2$ \cite[Theorem~8(d)]{H}. For $k=2$ and $k=3$ it is $\frac1{4k^2}$, see~\cite{OAI} and \cite[Theorem~1]{H}, and for $k=4,5,6,7,8$ it is at least $0.0153$, $0.00934$, $0.0061$, $0.00422$ and~$0.00307$, respectively \cite[Theorem~7]{H}. Is $\beta_k=\frac1{4k^2}$ for all $k\ge2$?
\item Let $q$ be fixed. How many pages are necessary for $K_n$ if every edge may be crossed at most $q$ times and $n\to\infty$? For $q=1$ the answer is $\lceil\frac n3\rceil$ if $n\ge5$ \cite[Proposition~19]{AOO}, for $q=\frac12\ell(\ell+1)$ it is $(\frac1{\ell+2}+o(1))\,n$ by Theorem~\ref{local}, and for $q=4$ it is $(\frac14+o(1))\,n$, see Section~\ref{sec:local}. What is the answer for other~$q$? This was also asked in~\cite{AOO,Bek}. For $q=2$ it lies between about $\frac3{10}n$ and about~$\frac13n$. For $K_{m,m}$ with vertices as in Proposition~\ref{others}, it is about $\frac35m$ for $q=2$, and not~$\frac23m$. There is a similar question for $K_{n,n}$, where we now let $q\to\infty$ and $q/n^2\to0$. Then about $n/\sqrt q$ pages are enough \cite[Theorem~30 in the arXiv version]{Bek}, and at least about $n/\sqrt{2q}$ are necessary, see the end of Section~\ref{sec:local}. What is the right constant?
\end{enumerate}

\section*{Acknowledgments}
The author thanks Gabriel F.~Lipnik for a list of comments on version~12 of this paper. He prepared this list with Claude Opus~5.6 in a separate session, and it led to several corrections and improvements.

\section*{Tool and computational resource disclosure}
This section follows the recommendation of the Leiden Declaration on Artificial Intelligence and Mathematics~\cite{LD}. The main tool was the large language model Claude Opus~5.6 (Anthropic), called the model below.

\paragraph{Role of the author.} The author initiated and directed this work. He chose the research direction, set the goals, and decided which questions were pursued and which results are in the paper. He also designed the checks: nothing is stated as a theorem or proposition unless it is proved in Lean, and models from three companies checked earlier versions and drafts. With reading guides written by the model, he has personally read all definitions, all formal statements and all written proofs, and has checked the written proofs step by step. He has compiled the Lean files on his own computer and checked that the theorems depend only on the three standard axioms. The author assumes responsibility for all content.

\paragraph{Use of AI.} The model developed most of the mathematical arguments, wrote the programs and the Lean proof, searched the literature and drafted the text. The other arguments come mainly from earlier work, which is cited where it is used. Claude Fable~5.2 (Anthropic), GPT-6.3 Astra (OpenAI), Gemini~4 Neon (Google) and the model itself checked earlier versions and drafts in separate sessions. They found no error in the theorems and propositions; their corrections to proofs, explanations and comparisons with earlier work have been taken into account. One check led to a stronger result: when GPT-6.3 Astra checked two e-mails about version~13 of this paper, it found the bound $\frac12(\ell+2)\,n-\ell-1$ for two-layer drawings with $q=\frac12\ell(\ell+1)$ (after Proposition~\ref{layer}) and noticed that it gives the smallest number of pages of $K_n$ for these~$q$, up to lower-order terms. In version~13 we only had this for $q\le4$, except $q=2$, and for $q\to\infty$. The proof given here is different and was found by the model. In a later check GPT-6.3 Astra also noticed that the bounds for $q=2$ and $q=5$ at the end of Section~\ref{sec:local} are best possible up to a number that depends only on~$k$.

\paragraph{Status of verification.} All theorems and propositions are proved formally in Lean~4; the parts of the paper that are not formalized are listed at the beginning of Section~\ref{sec:formal}. The formal proof does not check the written proofs in this paper, which in some places take a different route. They were checked by the author and by the models named above. Lean also cannot check whether the definitions and statements in the file \file{Challenge.lean} describe the intended objects. The author has read them, with the reading guides, and confirmed that they do. The model has compared the statements about earlier work with the sources or, for a few papers that were not accessible, with later papers that cite them. The author has looked up all references that are available online. The proofs in the preprints that are cited for comparison were not checked for this paper.

\paragraph{Software and resources.} Lean~4.37.1, Python (with SciPy and the solver HiGHS for numerical experiments) and two search programs in C++, on a virtual machine with two processor cores and 8~GB of memory. Compiling the Lean proofs takes about eight minutes.

\end{document}